\documentclass[11pt,reqno]{amsart}
\usepackage[a4paper,vmargin=22mm,hmargin=25mm]{geometry}
\usepackage{amsmath,amsthm,amssymb,mathtools,microtype}
\usepackage{xcolor,needspace}
\definecolor{nodalblue}{HTML}{185682}
\definecolor{nodalteal}{HTML}{157468}
\usepackage[colorlinks=true,linkcolor=nodalblue!78!black,
            urlcolor=nodalblue,citecolor=nodalteal!75!black]{hyperref}
\usepackage[capitalize,nameinlink,noabbrev]{cleveref}
\usepackage[open,openlevel=1,numbered]{bookmark}
\makeatletter
\newcommand{\resultbookmark}[2]{%
  \bookmark[level=\ifnum\value{subsubsection}>0 4\else 3\fi,dest=\@currentHref]{#1 \thetheorem. #2}}
\makeatother
\hypersetup{pdftitle={Nodal sets of Laplace eigenfunctions: sharp exponents in polynomial upper bounds for the Hausdorff measure},
pdfauthor={Lingda Xu, Shing-Tung Yau and Cheng Zhang},
pdfkeywords={Nodal sets, Schrodinger operators, doubling index, Carleman estimates},
pdfsubject={An upper bound for Lipschitz metrics and examples on fixed smooth metrics}}
\numberwithin{equation}{section}
\newtheorem{theorem}{Theorem}[section]
\newtheorem{lemma}[theorem]{Lemma}
\newtheorem{proposition}[theorem]{Proposition}
\crefname{lemma}{Lemma}{Lemmas}
\crefname{proposition}{Proposition}{Propositions}
\crefname{theorem}{Theorem}{Theorems}
\newcommand{\R}{\mathbb{R}}
\newcommand{\HH}{\mathcal{H}}
\DeclareMathOperator{\tr}{tr}
\DeclareMathOperator{\dist}{dist}
\newcommand{\Man}{\mathcal{M}}
\newcommand{\Jmax}{\mathcal{J}}
\allowdisplaybreaks[2]
\makeatletter
\def\section{\@startsection{section}{1}\z@
  {6pt plus 1pt minus 1pt}{3pt plus 1pt minus 1pt}%
  {\normalfont\scshape\centering}}
\def\subsection{\@startsection{subsection}{2}\z@
  {3pt plus 1pt minus 1pt}{-.5em}{\normalfont\bfseries}}
\def\subsubsection{\@startsection{subsubsection}{3}\z@
  {3pt plus 1pt minus 1pt}{-.5em}{\normalfont\itshape}}
\makeatother
\usepackage[bottom]{footmisc}
\DeclareMathOperator{\supp}{supp}
\DeclareMathOperator{\Div}{div}

\DeclareMathOperator{\Real}{Re}
\DeclareMathOperator{\Imag}{Im}

\newcommand{\Cyl}{\mathcal C}
\newcommand{\ind}{\mathbf 1}
\newcommand{\dd}{\,\mathrm d}
\newcommand{\op}{\mathrm{op}}
\newcommand{\topic}[1]{\par\smallskip\noindent\textit{#1.}\enspace}
\title[Nodal sets of Laplace eigenfunctions]{Nodal sets of Laplace eigenfunctions: sharp exponents\\
in polynomial upper bounds for the Hausdorff measure}

\author{Lingda Xu}
\address[Lingda Xu]{Hetao Institute of Mathematics and Interdisciplinary
Sciences,\newline
\hspace*{\parindent}Shenzhen, China}
\email{\href{mailto:xulingda@himis-sz.cn}{xulingda@himis-sz.cn}}

\author{Shing-Tung Yau}
\address[Shing-Tung Yau]{Yau Mathematical Sciences Center,
Tsinghua University,\newline
\hspace*{\parindent}Beijing 100084, P.R. China}
\email{\href{mailto:styau@tsinghua.edu.cn}{styau@tsinghua.edu.cn}}

\author{Cheng Zhang}
\address[Cheng Zhang]{Yau Mathematical Sciences Center,
Tsinghua University,\newline
\hspace*{\parindent}Beijing 100084, P.R. China}
\email{\href{mailto:czhang98@tsinghua.edu.cn}{czhang98@tsinghua.edu.cn}}

\subjclass[2020]{Primary 35P20, 58J50. Secondary 35J10, 35B60, 42B37}

\keywords{Nodal sets, eigenfunctions, Schr\"odinger equations, doubling index, Carleman estimates}
\begin{document}
\begin{abstract}
For real Laplace eigenfunctions on smooth closed connected $d$-manifolds,
we study upper bounds for the nodal measure that are polynomial in the
frequency. Allowing the constant to depend on the metric and the exponent,
we prove that the infimum of the admissible exponents is of order
$(d/\log d)^{2/3}$. The upper bound extends to Lipschitz metrics
and potentials in $\mathcal{K}_d\cap L^{d/2}$, where $\mathcal{K}_d$ is the Kato class.
For each sufficiently large $d$, a single smooth metric on $S^{d-1}\times S^1$ gives the
matching lower bound along a sequence of eigenfunctions.
\end{abstract}
\maketitle
\vspace{-0.6\baselineskip}

\section{Introduction}

Let $(\Man,g)$ be a smooth closed connected Riemannian manifold of
dimension $d\ge2$. For a nonzero real eigenfunction $u$ of
$-\Delta_g=-\Div_g\nabla_g$, let $\lambda$ be its frequency,
the square root of its eigenvalue. Write $Z_u=u^{-1}(0)$
and let $\HH_g^s$ denote Hausdorff measure in the metric $g$.
Yau \cite[Problem~74]{Yau} asked for an upper bound on the nodal
length of surface eigenfunctions. His conjecture in dimension $d$ reads
(see \cite[p.~162]{DF} and \cite{LM})
\begin{equation}\label{yau}
 -\Delta_g u=\lambda^2u,\quad \lambda>0
 \quad\Longrightarrow\quad
 c_g\lambda\le \HH_g^{d-1}(Z_u)\le C_g\lambda .
\end{equation}

Donnelly and Fefferman \cite{DF} proved \eqref{yau} for real analytic
metrics. Lin \cite{Lin} reproved the upper bound. See \cite{He,Li}
for upper bounds in Gevrey and certain quasianalytic classes.

On smooth surfaces, Br\"uning \cite{Br} and Yau \cite[p.~19]{YauSurvey}
independently proved the lower bound. Nadirashvili \cite{Na}
obtained the upper bound $C_g\lambda^2\log(1+\lambda^2)$.
Donnelly and Fefferman \cite{DFs} and Dong \cite{Do} improved it to
$C_g\lambda^{3/2}$ by different methods. Logunov and Malinnikova
\cite{LMs} reduced the exponent to $3/2-\varepsilon$ for some absolute
$\varepsilon>0$. OpenAI \cite{surface} proved the linear upper bound.

For smooth metrics in dimensions $d\ge3$, Hardt and Simon \cite{HS}
obtained the upper bound $C_g\lambda^{C_g\lambda}$. Logunov proved
a polynomial upper bound \cite{Logunov} and the sharp lower bound
\cite{LoLower}. For earlier lower bounds, see
\cite{SZ,CM,HeW,HeS,SZ2,Stb} and, in dimension three, \cite[(1.2)]{LMs}.

OpenAI \cite{threefour} constructed smooth metrics in dimensions
$3$ and $4$ for which $\HH_g^{d-1}(Z_u)/\lambda$ is unbounded.
For every $d\ge5$, this ratio can grow faster than a fixed positive
power of $\lambda$ \cite{power}.

To measure the necessary power loss, let $p_d$ be the infimum of all
$p$ such that on every fixed smooth $(\Man,g)$ as above,
\begin{equation}\label{global}
 \HH_g^{d-1}(Z_u)\le C_{g,p}(1+\lambda)^p
 \qquad(-\Delta_g u=\lambda^2 u).
\end{equation}
We determine the order of $p_d$ as $d\to\infty$. With absolute
constants $c,C>0$ we have
\begin{equation}\label{bounds}
 \Phi(d)=\Big(\frac{d}{\log d}\Big)^{2/3},\qquad
 c\Phi(d)\le p_d\le C\Phi(d)\qquad(d\ \text{sufficiently large}).
\end{equation}

\subsection*{Main results}
For the upper bound let $g$ be a Lipschitz Riemannian metric.
Write $\dd V_g$, $\dist_g$ and $B_g(x,R)$ for its volume measure,
distance and balls. We measure the local size of a potential $V$ by
the singularity of the Green function. For $0<t\le R$ let
\begin{equation}\label{kato}
 \Gamma_R(t)=
 \begin{cases}
 t^{2-d},&d\ge3,\\
 \log(eR/t),&d=2,
 \end{cases}
 \qquad
 \kappa_V(R)=\sup_{x\in\Man}
 \int_{B_g(x,R)}\Gamma_R(\dist_g(x,y))|V(y)|\dd V_g(y).
\end{equation}
The Kato class $\mathcal{K}_d=\mathcal{K}_d(\Man)$ consists of potentials for which
$\kappa_V(R)\to0$ as $R\downarrow0$. See Simon \cite{Simon} and
Blair, Sire and Sogge \cite[Definition~1.2]{BSS}.
In $\R^d$, both $\mathcal{K}_d$ and $L^{d/2}$ are critical under the
scaling $V(x)\mapsto r^2V(rx)$, $r>0$.
On a closed surface $\mathcal{K}_2\subset L^1$.
For every $q>d/2$ we have $L^q(\Man)\subset \mathcal{K}_d\cap L^{d/2}(\Man)$.

Consider the equation with real coefficients
\begin{equation}\label{rs:spec}
 (-\Delta_g+V)u=Fu,\qquad V\in \mathcal{K}_d\cap L^{d/2}(\Man),\qquad
 F\in L^\infty(\Man).
\end{equation}
By a solution we mean a nonzero real $u\in H^1(\Man)$ satisfying
\[
 \int_{\Man}\langle\nabla_g u,\nabla_g\varphi\rangle_g\dd V_g
 =\int_{\Man}(F-V)u\varphi\dd V_g\qquad(\varphi\in C^\infty(\Man)).
\]
For the frequency scale associated with $F$ let
\begin{equation}\label{lambda:def}
 \Lambda=1+\|F\|_\infty^{1/2}.
\end{equation}

\begin{theorem}\label{rs:main}
\resultbookmark{Theorem}{Upper bound}
On a closed connected $d$-manifold with Lipschitz metric $g$,
$d\ge2$, every solution of \eqref{rs:spec} has a unique continuous
representative. For an absolute constant $C$,
\begin{equation}\label{rs:upper}
 \HH_g^{d-1}(Z_u)\le C_{g,V}\Lambda^{C\Phi(d)} .
\end{equation}
\end{theorem}

For $F=\lambda^2 W$ with
$\lambda\ge0$ and fixed real $W\in L^\infty$, the bound is
$C_{g,V,W}(1+\lambda)^{C\Phi(d)}$ even if $W$ changes sign or vanishes.

Since $C_{g,p}$ in \eqref{global} may depend on the metric,
a lower bound for $p_d$ requires arbitrarily high frequencies
on a single metric.

\begin{theorem}\label{main}
\resultbookmark{Theorem}{Lower bound on one smooth metric}
There is an absolute $c>0$ such that for every sufficiently
large $d$ some smooth metric $G$ on $S^{d-1}\times S^1$ admits
nonzero real eigenfunctions $u_j$ with $\lambda_j\to\infty$ and
\begin{equation}\label{lowergoal}
 -\Delta_G u_j=\lambda_j^2u_j,\qquad
 \HH_G^{d-1}(Z_{u_j})\ge\lambda_j^{\,1+c\Phi(d)} .
\end{equation}
\end{theorem}
Combining \eqref{global} and \eqref{lowergoal} and letting
$j\to\infty$ gives $p_d\ge1+c\Phi(d)$. Together with
\eqref{rs:upper} this proves \eqref{bounds}.

\subsection*{Organization}
Section~\ref{sec:reduction} reduces the two theorems to four propositions.
Sections~\ref{sec:prelim}--\ref{proof:growth} bound the doubling index.
Section~\ref{proof:geom} estimates the nodal measure in terms of this index.
Section~\ref{proof:transfer} derives the lower bound from the height
function constructed in Section~\ref{proof:height}.

\subsection*{Notation}
We write $B_r(x)$ for a Euclidean ball, $B_r=B_r(0)$ and $aU$ for
a concentric dilate of $U$. On spheres we use chord distance for separation. We compare symmetric
matrices as quadratic forms, with $A[v,w]=v^TAw$ and $A[v]=A[v,v]$.
The metric identifies vectors and covectors. We use $\Delta=\Div\nabla$,
$H^j=W^{j,2}$ and $H^{-1}=(H^1_0)^*$.

We write $A\lesssim B$ for $A\le CB$ and $A\approx B$ for
$A\lesssim B\lesssim A$. Constants may vary. Subscripts indicate
dependence, with $g$ including the manifold. We take $\log=\log_e$
and $\mathbb N=\{1,2,\ldots\}$.

\subsection*{Acknowledgments}
The authors are partially supported by National Key R\&D Program of
China 2024YFA1015300 and NSFC Grant~12371097.

\subsection*{Use of AI}
For a long time we sought a dimension-independent bound for $p_d$.
Through extensive discussions and analysis of examples, we ruled out
such a bound and conjectured that $2/3$ was the correct power of $d$.
Repeated exchanges with ChatGPT (OpenAI) helped us refine this conjecture
and derive or check individual steps in the proofs. We also used ChatGPT
to draft and revise the manuscript. We take full responsibility for its contents.

\section{Reduction to four propositions}\label{sec:reduction}

\subsection{Proof of the upper bound}
Motivated by \cite{DFs,Logunov}, we first bound the doubling
index and then estimate the nodal measure in terms of it. For a nonzero continuous
function $u$ on $\Man$ let
\begin{equation}\label{cap:def}
 \mathcal N(u)=\sup_{y\in\Man,\ t>0}\log_2
 \frac{\sup_{B_g(y,2t)}|u|}{\sup_{B_g(y,t)}|u|}.
\end{equation}
Here $\mathcal N(u)$ is the doubling index, taken to be $+\infty$
if any denominator vanishes.

\begin{proposition}\label[proposition]{lin:main}
\resultbookmark{Proposition}{Continuity and a bound on the doubling index}
Every solution in \Cref{rs:main} has a continuous representative
$u$ satisfying
\begin{equation}\label{lin:geodouble}
 \mathcal N(u)\le C_{g,V}\Lambda^{4/3}.
\end{equation}
\end{proposition}

\Needspace*{3\baselineskip}
\begin{proposition}\label[proposition]{geom:main}
\resultbookmark{Proposition}{Nodal measure in terms of the doubling index}
For $u$ as in \Cref{lin:main} and an absolute constant $C$,
\begin{equation}\label{geom:bound}
 \HH_g^{d-1}(Z_u)\le C_{g,V}\Lambda\,(1+\mathcal N(u))^{C\Phi(d)} .
\end{equation}
\end{proposition}

\begin{proof}[Proof of \Cref{rs:main}]
The representative in \Cref{lin:main} is unique by continuity.
Since $\Lambda\ge1$ by \eqref{lambda:def} and $\Phi(d)\ge1$ by
\eqref{bounds}, \eqref{geom:bound} and \eqref{lin:geodouble} give
\[
 \HH_g^{d-1}(Z_u)
 \le C_{g,V}\Lambda(1+C_{g,V}\Lambda^{4/3})^{C\Phi(d)}
 \lesssim_{g,V}\Lambda^{(1+4C/3)\Phi(d)} .
\]
This proves \eqref{rs:upper}.
\end{proof}

\subsection{Proof of the lower bound}
Let $n=d-1\ge3$. For $k>0$ and $x,p,v\in\R^n$ we have
\begin{equation}\label{tr:plane}
 (\Delta+k^2)e^{k(p+iv)^Tx}=0
 \quad\text{if}\quad p^Tv=0,\qquad |v|^2=1+|p|^2 .
\end{equation}
Thus a logarithmic amplitude $kh$ with $\nabla h=p$ permits
oscillation at rate $k\sqrt{1+|p|^2}$ in a direction orthogonal
to $p$. Inspired by \cite{threefour,power}, we seek a height $h$
for which the integral of the local oscillation rate grows faster than $k$.

Varying the slope produces errors in the equation. A change of
density contributes a multiple of the solution and so cannot correct
an error at a zero. To use the gradient there we also vary the
coefficient in the divergence term on the round sphere $(S^n,g_0)$.
The subscript $0$ refers to $g_0$.
For smooth $a,\rho>0$ and $N\in\mathbb N$ let
\begin{equation}\label{tr:operator}
 \mathcal L=\rho^{-1}\Div_0(a\nabla_0),\qquad
 g=(\rho/a)g_0,\qquad k=\sqrt{N(N+n-1)} .
\end{equation}
We realize $\mathcal L$ as a Laplacian by choosing the length of
a circle fiber to give volume density $\rho$. With angular
coordinate $\theta$ on $S^1$ let
\begin{equation}\label{tr:lift}
 G=g+\rho^2(a/\rho)^n\,d\theta^2
 \quad\text{on }S^n\times S^1 .
\end{equation}
Indeed, \eqref{tr:operator}--\eqref{tr:lift} give
\begin{equation}\label{tr:liftid}
 \dd V_G=\rho\,\dd V_0\,\dd\theta,\qquad
 \Delta_Gu=\rho^{-1}\Div_0(a\nabla_0u)=\mathcal L u
 \quad(\partial_\theta u=0).
\end{equation}

In ambient coordinates $X=(X_1,\ldots,X_{n+1})$ on $S^n$, keep
the base metric round near the great circle $X_3=\cdots=X_{n+1}=0$
so we can use exact spherical harmonics of degree $N$.
Restrict $(a,\rho)$ to a small open $C^1$ neighborhood of $(1,1)$
and impose
\begin{equation}\label{tr:collar}
 t=1-X_1^2-X_2^2,\qquad (a,\rho)=(1,1)\quad(t\le2/3).
\end{equation}
To join the local solutions to these harmonics, we require a Lipschitz height $h:S^n\to\R$
with $\operatorname{Lip}(h)\le k^C$ and, for a fixed $0<\alpha<1/4$,
\begin{equation}\label{tr:collarh}
 h=-\alpha t+\text{constant}\qquad(t\le3/4).
\end{equation}
Where $t(z)\ge2/3$, we use a $C^3$ lower support $h_z$ so that
a bound by $e^{kh_z}$ gives a bound by $e^{kh}$ with equality of
the weights at $z$. Take $2r_z>0$ below a fixed normal coordinate
radius for $g$. Let $\exp_z$ denote the exponential map of $g$ in an
orthonormal frame at $z$. As in \eqref{tr:plane}, the slope
multiplies the frequency by a factor $Q_z$. Write $K_z$ for
the rescaled frequency and $H_z$ for the change in logarithmic
amplitude divided by $K_z$. For $y\in B_2$ let
\begin{equation}\label{tr:scales}
 \begin{gathered}
 h_z(z)=h(z),\qquad h_z\le h\quad\text{on }B_g(z,2r_z),\\
 Q_z=(1+|dh_z(z)|_g^2)^{1/2},\qquad K_z=kr_z Q_z,\qquad
 H_z(y)=\frac{h_z(\exp_z(r_z y))-h(z)}{r_z Q_z}.
 \end{gathered}
\end{equation}
For $0<\delta<1$ require
\begin{equation}\label{tr:scalecond}
 r_z\gtrsim k^{-1/(2\delta)},\qquad
 Q_z\approx r_z^{\delta-1},\qquad
 \|H_z\|_{C^3(B_2)}\lesssim1.
\end{equation}
Even on the smallest balls, \eqref{tr:scales}--\eqref{tr:scalecond} give
\begin{equation}\label{tr:localfreq}
 K_z\approx kr_z^\delta\gtrsim\sqrt k .
\end{equation}
To cut off the local solution we need quadratic decay relative to
$e^{kh_z}$. In Section~\ref{proof:transfer} the real part of the
phase has rescaled Hessian bounded above by $L(2vv^T-I)$, where
$v$ is the unit direction of oscillation. To leave a positive gap,
we require such a $v$ and $L\approx1$ at each $z$ with
\begin{equation}\label{tr:matrix}
 dH_z(0)[v]=0,\qquad
 D^2H_z(0)\ge L(2vv^T-I)+cI .
\end{equation}
The local oscillation rate in \eqref{tr:plane} is now
$kQ_z\approx kr_z^{\delta-1}$ by \eqref{tr:scales}--\eqref{tr:scalecond}.
We require its integral to be large away from the collar
\eqref{tr:collar}. Fix concentric coordinate balls and an exponent
\begin{equation}\label{tr:gamma}
 \Omega\Subset\Omega'\Subset\{t>7/8\},\qquad \gamma=\frac1{8\delta}.
\end{equation}
To compare nearby radii and sum the local contributions, assume
\begin{equation}\label{tr:mass}
 \operatorname{Lip}_{\Omega'}(z\mapsto r_z)\lesssim1,\qquad
 \int_\Omega r_x^{\delta-1}\dd x\gtrsim k^{2\gamma},
\end{equation}
where $\dd x$ is coordinate volume. Constants in
\eqref{tr:collarh}--\eqref{tr:mass} may depend on the pair and
the dimension but are independent of $N,z$.

\begin{proposition}\label[proposition]{tr:main}
\resultbookmark{Proposition}{From heights to one metric}
Suppose every such pair equal to $(1,1)$ near $\{t\le2/3\}$
admits heights satisfying
\eqref{tr:collarh}--\eqref{tr:mass} for arbitrarily large $N$.
Then some metric $G$ of the form \eqref{tr:lift} admits real
eigenfunctions $u_j$ of frequencies $\lambda_j\to\infty$ with
\begin{equation}\label{tr:conclusion}
 \HH_G^n(Z_{u_j})\gtrsim_G\lambda_j^{1+\gamma}.
\end{equation}
\end{proposition}

\begin{proposition}\label[proposition]{p:height}
\resultbookmark{Proposition}{Existence of the heights}
For all sufficiently large $d$ the balls and the $C^1$ neighborhood
can be chosen so that \Cref{tr:main} applies with
$\delta\approx\Phi(d)^{-1}$ and absolute comparison constants.
\end{proposition}

\begin{proof}[Proof of \Cref{main}]
By \Cref{p:height} and \eqref{tr:gamma},
$\gamma=1/(8\delta)\ge2c\Phi(d)$ for an absolute $c>0$.
The metric in \Cref{tr:main} is fixed, so \eqref{tr:conclusion} gives
\[
 \lambda_j^{-1-c\Phi(d)}\HH_G^n(Z_{u_j})
 \gtrsim_G \lambda_j^{c\Phi(d)}\longrightarrow\infty .
\]
Dropping finitely many terms proves \eqref{lowergoal}.
\end{proof}

\section{Local elliptic and Carleman estimates}\label{sec:prelim}

\subsection{Local elliptic estimates}
In a smooth chart \eqref{rs:spec} takes the form
\begin{equation}\label{rs:local}
 b=\sqrt{\det g},\qquad A=bg^{-1},\quad B=b(V-F),\qquad
 P=\Div(A\nabla),\qquad Pu=Bu .
\end{equation}
Allow any real symmetric elliptic Lipschitz $A$, with constants
depending on $d$, ellipticity and the Lipschitz bound.
We use \eqref{kato} with Euclidean distance and measure, restricting
centers and integrals to the domain. We choose a length $1/L$ on
which the bounded part of $B$ rescales to size at most one and the
singular part is small in the Kato integral. More precisely, for
$L\ge1$ and small $\delta_0>0$ assume
\begin{equation}\label{local:split}
 B=B_0+B_*,\qquad \|B_0\|_\infty\le L^2,\qquad B_*\in \mathcal{K}_d,\qquad
 \|B_*\|_{d/2}+\kappa_{B_*}(1/L)\le\delta_0 .
\end{equation}
Take $B_*=bV$ and $B_0=-bF$ in \eqref{rs:local}.
Absolute continuity of $\int |V|^{d/2}\dd V_g$ makes
$\|B_*\|_{d/2}\le\delta_0/2$ on sufficiently small fixed charts.
Comparing distances in \eqref{kato} gives
$\kappa_{B_*}(t)\le C_g\kappa_V(C_gt)$ there. Thus by \eqref{lambda:def}
a finite atlas satisfies \eqref{local:split} with $L=C_{g,V,\delta_0}\Lambda$.

Under $x=x_0+ry$ the new coefficients are $A_r(y)=A(x_0+ry)$ and
$\widehat B_r(y)=r^2B(x_0+ry)$. On any rescaled subdomain,
\begin{equation}\label{rec:inherit}
 \|\widehat B_r\|_{d/2}\le\|B\|_{d/2},\qquad
 \kappa_{\widehat B_r}(t)\le\kappa_B(rt),
\end{equation}
since $\Gamma_{rt}(ra)=r^{2-d}\Gamma_t(a)$.

To absorb $B_*$ in the energy estimate we need a form bound. On a ball of diameter $R$
let $G$ denote the Dirichlet inverse of $-P$ and $G(x,y)$ its kernel.
Extend $A$ by $I$ and enlarge the ball to $B_{2R}(y)$ for an upper
bound by the maximum principle. After scaling to $R=1$, apply
\cite[Theorem~7.1, (7.5)]{LSW} on $\overline B_1\subset B_2$ to
compare with the Green function of $-\Delta$ with pole at the
center. Scaling back gives
\begin{equation}\label{green:kernel}
 0\le G(x,y)\le C\int_{|x-y|}^{2R}t^{1-d}\dd t
 \le C'\Gamma_R(|x-y|).
\end{equation}
First take $|B|$ bounded. By \eqref{green:kernel} the integral of
$G(x,y)$ against $|B(y)|\dd y$ is at most $C\kappa_B(R)$ uniformly
in $x$. Schur's test on $L^2(|B|\dd x)$ and positivity of $G$ give
\[
 \||B|^{1/2}G^{1/2}\|_{2\to2}^2
 =\||B|^{1/2}G|B|^{1/2}\|_{2\to2}\le C\kappa_B(R).
\]
Apply the first operator to $G^{-1/2}w$ for $w\in H^1_0$ of the
ball. Truncation and monotone convergence then give for general $B$
\[
 \int |B||w|^2\le C\kappa_B(R)\|G^{-1/2}w\|_2^2
 \lesssim\kappa_B(R)\int|\nabla w|^2 .
\]
Apply this estimate with $A=I$ to a
partition of $w$ on balls of diameter $R$ with bounded overlap,
cutoffs whose squares sum to one and gradients $O(R^{-1})$.
Extending $B,w$ by zero gives, on any domain $\Omega$,
\begin{equation}\label{green:form}
 \int_\Omega |B||w|^2\le C\kappa_B(R)
  \big(\|\nabla w\|_2^2+R^{-2}\|w\|_2^2\big),
 \qquad w\in H^1_0(\Omega).
\end{equation}
Only centers in $\Omega$ enter Schur's test.
By \eqref{green:form} and density the weak equation extends to
compactly supported $H^1$ test functions.
Testing \eqref{rs:local} against $\zeta^2u$ and applying
\eqref{green:form} to $B_*$ and $\zeta u$ with $R=1/L$,
we absorb the gradient term by \eqref{local:split} and obtain
\begin{equation}\label{rs:cacc}
 \int \zeta^2|\nabla u|^2\le C\int (|\nabla\zeta|^2+L^2\zeta^2)u^2
 \qquad(\zeta\in C_c^\infty(\Omega)).
\end{equation}

For a $P$-harmonic approximation $H$, a bound on $\|u-H\|_\infty$
alone gives no control of $|H(x)-H(y)|/|x-y|$ at nearby zeros of $u$.
A small quotient will let us locate the zeros using a directional
derivative of $H$ in Section~\ref{proof:geom}.
\begin{lemma}\label[lemma]{local:green}
\resultbookmark{Lemma}{Harmonic approximation at the zeros}
Let $u\in H^1(B_2)$ solve \eqref{rs:local} with $B\in\mathcal{K}_d$
and $k=\kappa_B(4)$ small. On $B_{3/2}$, $u$ has a continuous
representative and a $P$-harmonic approximation $H$ satisfying
\begin{equation}\label{rs:regular}
 \begin{aligned}
 \|u\|_{L^\infty(B_{3/2})}&\le C\|u\|_{L^2(B_2)},\\
 \|u-H\|_{L^\infty(B_{3/2})}
  +\operatorname{Lip}_{Z_u\cap B_1}H&\le Ck\|u\|_{L^2(B_2)} .
 \end{aligned}
\end{equation}
\end{lemma}
\begin{proof}
Normalize $\|u\|_{L^2(B_2)}=1$. At each $x\in B_{3/2}$ rescale
$B_{1/4}(x)$ to $B_4$. By \eqref{rec:inherit} the rescaled Kato
integral on $B_2$ is at most $k$. Thus \cite[Lemma~1.5 with $p=2$
and Theorem~3.1]{CFG} give the first bound in \eqref{rs:regular}
and continuity. For $d=2$ apply the same results in dimension three
as in \cite[p.~416]{CFG}. Extend $u,B$ constantly in the third
variable and replace $A$ by $A\oplus 1$. The Kato integral at radius
$t$ is then at most $C\kappa_B(t)$ by \eqref{kato}, since
\[
 \int_{-t}^t\frac{\dd s}{\sqrt{a^2+s^2}}
 \lesssim \log(et/a)\qquad(0<a\le t).
\]

Let $G$ be the Dirichlet inverse of $-P$ on $B_{3/2}$ and let
$H=u+G(Bu)$. By \eqref{rs:local} and \eqref{green:kernel}--\eqref{green:form},
\begin{equation}\label{green:bounded}
 PH=0,\qquad \|u-H\|_\infty=\|G(Bu)\|_\infty\le Ck .
\end{equation}
Indeed, truncations of $Bu$ converge in $H^{-1}$ by Cauchy--Schwarz
and \eqref{green:form}. The Green integral is continuous by cutting
off the diagonal. The part with $|x-z|<t$ is $O(\kappa_B(\sqrt t))$
by \eqref{kato}, since $\Gamma_4(a)\le3\Gamma_{\sqrt t}(a)$ for
$0<a<t<1$ when $d=2$.

Fix $x\in Z_u\cap B_1$. We use $u(x)=0$ to offset the
singularity of the Green function difference quotient.
Write $\Gamma(x,y)=\Gamma_4(|x-y|)$. For $y,z\in B_{3/2}$ with $z\ne x,y$,
\begin{equation}\label{green:diff}
 |x-z|\,|G(y,z)-G(x,z)|
 \le C|x-y|\big(\Gamma(x,z)+\Gamma(y,z)\big).
\end{equation}
For $|x-y|\ge |x-z|/8$ use \eqref{green:kernel}. Otherwise
apply the interior gradient estimate \cite[Corollary~8.36, (8.91)]{GT}
to $G(\cdot,z)$ on $B_{|x-z|/6}(x)$ after scaling to the unit ball.

Linear growth of $u$ away from $x$ would supply the factor
$|x-z|$ in \eqref{green:diff}. To prove this growth from the same
estimate, first regularize the quotient. For $\epsilon>0$ let
\begin{equation}\label{green:slope}
 M_\epsilon=\sup_{y\in B_{3/2}}\frac{|u(y)|}{|y-x|+\epsilon}.
\end{equation}
Subtract $G(Bu)(x)$ from $G(Bu)(y)$. Bounding $|u(z)|$ by
$M_\epsilon(|z-x|+\epsilon)$, use \eqref{green:diff} for $|z-x|$
and \eqref{green:kernel} for $\epsilon$. Since $u(x)=0$,
\begin{equation}\label{green:at-zero}
 |u(y)-H(y)+H(x)|
 \le Ck M_\epsilon(|y-x|+\epsilon).
\end{equation}
By \eqref{green:bounded} and the same interior estimate,
$\|H\|_\infty+\|\nabla H\|_{L^\infty(B_{5/4})}\le C$. Hence
$|H(y)-H(x)|\le C|y-x|$ since $|y-x|\ge1/4$ outside $B_{5/4}$. Now
\eqref{green:slope}--\eqref{green:at-zero} give
\[
 M_\epsilon\le C+CkM_\epsilon\le C+M_\epsilon/2 .
\]
At a second zero $y$, let $\epsilon\downarrow0$ in
\eqref{green:at-zero} to obtain \eqref{rs:regular}.
\end{proof}

By \eqref{local:split} and \eqref{rec:inherit},
$\kappa_{\widehat B_{cR}}(4)\le Cc^2+\delta_0$ for $R\le1/L$
and $0<c\le1/4$. Applying \Cref{local:green} at scale $cR$ with
$c$ small gives continuity and, on interior balls,
\begin{equation}\label{rs:point}
 |u(y)|\le C R^{-d/2}\|u\|_{L^2(B_R(y))}\qquad(0<R\le1/L).
\end{equation}

Continuity can fail for $V\in L^{d/2}$ alone.
On a flat torus let $r$ denote distance to a fixed point. Near
it let $t=\log(1/r)$ and $u=t^{1/4}$. Extend $u$ smoothly and
positively away from the point. Then
\[
 u\in H^1,\qquad V=\frac{\Delta u}{u}
 =-\frac{d-2}{4r^2t}-\frac{3}{16r^2t^2}\quad\text{near the point}.
\]
Thus $V\in L^{d/2}\setminus \mathcal{K}_d$, also for $d=2$ where the first
term vanishes. Since $r^{d-1}u'(r)\to0$, the equation holds weakly
with $F=0$, yet $u$ is unbounded.

\subsection{A weighted estimate on the cylinder}\label{sec:mult}
To compare growth on concentric balls, turn dilations into
translations by setting
\begin{equation}\label{cyl:coords}
 r=|x|,\qquad s=-\log r,\qquad \theta=x/r,\qquad
 \beta=(d-2)/2,\qquad \Cyl=\R\times S^{d-1}.
\end{equation}
On $\Cyl$ use the product metric, its connection $\nabla$ and
the measure $\dd\mu_c=\dd s\,\dd\theta=r^{-d}\dd x$, where
$\dd\theta$ is surface measure. The isometry $J_\theta$ sends a pair
$(a,z)\in\R\times T_\theta S^{d-1}$ to $-a\theta+z$.
Write $\mathsf A=J_\theta^{T} A(r\theta)J_\theta$,
$e_s=\partial_s$ and $P_c=\Div_{\Cyl}(\mathsf A\nabla_{\Cyl})$.
In the flat case $r^2\Delta=\partial_s^2-2\beta\partial_s+
\Delta_{S^{d-1}}$. Passing from $w$ to $r^\beta w$ removes the first
derivative and leaves the constant term $-\beta^2$. For general
$A$ and $w$ supported away from the pole,
$r\nabla_x=J_\theta\nabla_{\Cyl}$ gives
\begin{equation}\label{cyl:pull}
 \begin{aligned}
 D&:=\beta\Div_{\Cyl}(\mathsf A e_s)
    -\beta^2\langle(\mathsf A-I)e_s,e_s\rangle-r^2B,\\
 r^{\beta+2}(P-B)w
 &=(P_c-\beta^2+D)(r^\beta w).
 \end{aligned}
\end{equation}
Indeed, let $v=r^\beta w$ and test $Pw$ against
$r^{-\beta}\psi$ for $\psi\in C_c^\infty(\Cyl)$. Since $2\beta+2=d$, the
result is
\[
 -\int_{\Cyl}\langle \mathsf A(\nabla v+\beta v e_s),
                          \nabla\psi+\beta\psi e_s\rangle\dd\mu_c .
\]
The mixed terms combine into the derivative of $v\psi$ along
$\mathsf A e_s$. Integrating them by parts gives \eqref{cyl:pull}.

Powers of $r$ are exponentials in $s$. For a smooth real weight
$f$ and $T\in\R$ set
\begin{equation}\label{cyl:operator}
 Y=\mathsf A\nabla f,\qquad Q=\langle Y,\nabla f\rangle,\qquad
 P_T=e^{Tf}(P_c-\beta^2)e^{-Tf}.
\end{equation}
All cylinder integrals use $\dd\mu_c$.
Squaring the first order term of $P_Tv$ controls
$Yv=\langle Y,\nabla v\rangle$. For the transverse derivatives
we use the cross term with $P_cv$. To avoid differentiating $\Div Y$,
which is only bounded, take the multiplier $Yv+\alpha v/2$ with
$\alpha$ real and $C^1$. Let $\mathsf A[\zeta]=\langle\mathsf A\zeta,\zeta\rangle$ and
\begin{equation}\label{cyl:quant}
 \sigma=\tfrac12(\alpha-\Div Y),\qquad
 \mathcal H_Y(\zeta)=\langle\nabla_{\mathsf A\zeta}Y,\zeta\rangle
       -\tfrac12\langle(\nabla_Y\mathsf A)\zeta,\zeta\rangle .
\end{equation}
For $\mathsf A=I$ we have $\mathcal H_Y=\nabla^2 f$ and
$YQ=2\nabla^2 f[Y,Y]$.

Work on an open set $\Omega\subset\Cyl$, with fixed ellipticity and
Lipschitz bounds for $\mathsf A$, $|df|\approx1$ and bounded $\nabla^2 f$.
Let $\omega=1$ for local comparisons. To compare powers of $r$,
add a small convex correction to $s$ and keep $T$ away from the
spherical frequencies $k+\beta$, $k=0,1,\ldots$. In this radial case
choose $0<\eta<1/100$ and impose
\begin{equation}\label{mix:radial}
 \begin{gathered}
 r<1/2,\qquad f=s+\eta r,\qquad \omega=\eta r,\\
 |\mathsf A-I|+|\nabla\mathsf A|\le\omega,\qquad
 T-\beta\in\tfrac12+\mathbb N .
 \end{gathered}
\end{equation}
The half-integer gap gives a gain of $T$ even as $f''=\omega$
tends to zero. To combine this with the gain $T^{3/2}\sqrt\omega$
from curvature, for $T>0$ let
\begin{equation}\label{mix:weights}
 h=(1+T\omega)^{1/2},\qquad a=(Th)^{1/2}.
\end{equation}

\begin{lemma}\label[lemma]{cyl:lemma}
\resultbookmark{Lemma}{Weighted estimate}
Suppose that for some $c,C>0$ and all tangent vectors $\zeta$, almost everywhere,
\begin{equation}\label{cyl:positive}
 \begin{aligned}
 |\Div Y|+|\alpha|+|\nabla \alpha|&\le C\omega,\\
 \mathcal H_Y(\zeta)+\sigma\mathsf A[\zeta]
     &\ge c\omega|\zeta|^2-C\langle Y,\zeta\rangle^2,\\
 YQ-2\sigma Q&\ge c\omega .
 \end{aligned}
\end{equation}
For $T$ sufficiently large and $v\in C_c^\infty(\Omega)$,
\begin{equation}\label{mix:free}
 \|a^2v\|_2\lesssim\|P_Tv\|_2 .
\end{equation}
\end{lemma}

\begin{proof}
Take $v$ real. By \eqref{cyl:operator}--\eqref{cyl:quant},
\begin{equation}\label{cyl:decomp}
 R=P_cv+(T^2Q-\beta^2)v,\qquad Z=Yv+\tfrac12\alpha v,\qquad
 P_Tv=R-2TZ+2T\sigma v.
\end{equation}
To compute the cross term, use
\[
 2\nabla^2v(Y,\mathsf A\nabla v)
 =Y(\mathsf A[\nabla v])-\langle(\nabla_Y\mathsf A)\nabla v,\nabla v\rangle .
\]
Integrating by parts gives
\begin{equation}\label{cyl:identity}
 \begin{aligned}
 -\int RZ
 &=\int \big(\mathcal H_Y(\nabla v)+\sigma\mathsf A[\nabla v]\big)
      +\tfrac12\int v\langle\mathsf A\nabla\alpha,\nabla v\rangle\\
 &\quad+\int\big(\tfrac12T^2(YQ-2\sigma Q)+\beta^2\sigma\big)v^2 .
 \end{aligned}
\end{equation}
Expand $\|R-2TZ\|_2^2$ using \eqref{cyl:identity} and \eqref{cyl:positive}.
The term $4T^2\|Z\|_2^2$ absorbs $4CT\|Yv\|_2^2$ up to an error
$O(T^2\int\omega v^2)$, which is absorbed by $cT^3\int\omega v^2$.
Cauchy--Schwarz for $\nabla\alpha$ and \eqref{cyl:decomp} then give
\begin{equation}\label{cyl:car}
 \|R\|_2^2+T^2\|Yv\|_2^2+T\int\omega(|\nabla v|^2+T^2v^2)
 \lesssim\|P_Tv\|_2^2 .
\end{equation}
This proves \eqref{mix:free} for $\omega=1$.

For \eqref{mix:radial} it remains to control $T\|v\|_2$.
Extend $v$ by zero. In degree $k$ the angular operator
$\Delta_{S^{d-1}}+T^2-\beta^2$ has eigenvalue $T^2-(k+\beta)^2$.
To prevent cancellation across the gap, let $J$ multiply spherical
harmonics of degree $k$ by $\operatorname{sgn}(T-k-\beta)$. This
preserves the $L^2$ and $H^1$ norms on each sphere and commutes
with $\partial_s$. Since $|T^2-(k+\beta)^2|\ge T/2$, we have
\begin{equation}\label{cyl:gap}
 \begin{aligned}
 \tfrac T2\|v\|_2^2
 &\le\langle(\Delta_{S^{d-1}}+T^2-\beta^2)v,Jv\rangle\\
 &\le\|R\|_2\|v\|_2+\|\partial_s v\|_2^2+
 C\int\omega(|\nabla v|^2+T^2 v^2).
 \end{aligned}
\end{equation}
Indeed \eqref{mix:radial} gives $|1-Q|+|\mathsf A-I|\lesssim\omega$
in \eqref{cyl:decomp}, and
$|\partial_s v|\lesssim |Yv|+\omega|\nabla v|$.
Multiply \eqref{cyl:gap} by $T$ and apply \eqref{cyl:car} and
Young's inequality. This bounds $T\|v\|_2$ by $C\|P_Tv\|_2$ and
completes \eqref{mix:free} by \eqref{mix:weights}.
\end{proof}

\subsection{The critical potential}
The factor $r^2$ in \eqref{cyl:pull} exactly cancels the change
of measure in $L^{d/2}$. But $r^2Bv$ need not lie in $L^2$.
For a potential $W$ on the cylinder, pairing with a solution $w$
of the adjoint equation lets us use
$|\int Wvw|\le\|\sqrt{|W|}\,v\|_2\|\sqrt{|W|}\,w\|_2$.
Since $P_{-T}$ is the formal adjoint of $P_T$ by \eqref{cyl:operator},
we need a quadratic form estimate for both signs of $T$.
For related Carleman estimates see \cite{KT,MZ}.

Use \eqref{kato} with the product metric and measure. Retain the
hypotheses of \Cref{cyl:lemma}. For sufficiently large $T$ and
small $\delta>0$ assume the real potential $W$ satisfies
\begin{equation}\label{mix:small}
 \|W\|_{d/2}+\kappa_W(1/T)\le\delta .
\end{equation}

\begin{lemma}\label[lemma]{mix:twosigns}
\resultbookmark{Lemma}{Local estimate for both signs}
Fix a point in $\Omega$ and denote the values of $h,a$ in
\eqref{mix:weights} there by $h_0,a_0$. For small $c>0$ let $U$ be the ball of radius
$c/h_0$ about this point and assume $2U\subset\Omega$.
If $w\in H^1(2U)$ and either $(P_T+W)w=H$ or $P_{-T}w=H$
with $H\in L^2(2U)$, then
\begin{equation}\label{mix:local}
 \|\sqrt{|W|}\,w\|_{L^2(U)}
 \lesssim_c\sqrt\delta\big(a_0\|w\|_{L^2(2U)}
                  +a_0^{-1}\|H\|_{L^2(2U)}\big).
\end{equation}
\end{lemma}

\begin{proof}
\topic{Choice of pole}
To diagonalize the frozen operator in spherical harmonics, we need
a logarithmic weight. We choose its pole to match $df$ at the center,
so the weight error is quadratic. In the Euclidean
coordinates of \eqref{cyl:coords} write $x_0$ for the center, $r_0=|x_0|$,
$A_0=A(x_0)$ and $p=\nabla_x f(x_0)$. Let
\begin{equation}\label{mix:pole}
 q=x_0+\frac{A_0p}{p^TA_0p},\qquad
 y=A_0^{-1/2}(x-q),\qquad \tilde r=|y|,\qquad \tilde s=-\log\tilde r.
\end{equation}
Indeed, $\nabla_x\tilde s=-A_0^{-1}(x-q)/\tilde r^2$, which equals
$p$ at $x_0$. Since $|p|\approx r_0^{-1}$, we have
$\tilde r\approx r\approx r_0$ on $2U$. Write $\omega_0$ for the
value of $\omega$ at the center. Since $h_0^2=1+T\omega_0$, the
radius $c/h_0$ keeps the following error bounded in the exponent,
\begin{equation}\label{mix:freeze}
 |D_x^2(f-\tilde s)|\lesssim\omega_0/r_0^2,\qquad
 T\operatorname{osc}_{2U}(f-\tilde s)\lesssim T\omega_0/h_0^2\le1.
\end{equation}
For $\omega=1$ the derivative bound follows
from the cylinder bounds on $f$. In \eqref{mix:radial} we have
$|A_0-I|+|q|/r_0\lesssim\omega_0$ by \eqref{mix:pole}.
In units of $r_0$ the logarithm in \eqref{mix:pole} then differs
from $s$ by $O(\omega_0)$ in $C^2$, as does $f$.
Integrate the derivative bound twice along radial geodesics of
$2U$, of Euclidean length $O(r_0/h_0)$, and use \eqref{mix:weights}.

The matrix in $y$ is $\tilde A=A_0^{-1/2}AA_0^{-1/2}$. On $2U$,
differentiating $A-I=J_\theta(\mathsf A-I)J_\theta^T$ gives
\[
 r_0|\nabla_x A|\lesssim |\nabla\mathsf A|+|\mathsf A-I|
 \lesssim\omega_0 .
\]
Since $\tilde A=I$ at the center, the new cylinder matrix
$I+E=J_{y/\tilde r}^T\tilde A J_{y/\tilde r}$ satisfies
\begin{equation}\label{mix:matrix}
 |E|\lesssim \omega_0/h_0\le h_0/T,\qquad |\nabla E|\lesssim1 .
\end{equation}
The two cylinder metrics and volume elements are comparable.
Use the upper sign for $(P_T+W)w=H$ and the lower sign for
$P_{-T}w=H$, so $W_+=W$ and $W_-=0$. Define $\tilde P_{\pm T}$ by
\eqref{cyl:operator} with matrix $I+E$ and weight $\tilde s$,
shifted by a constant so that $\tilde s=f$ at the center. To
compare the conjugations in the two coordinates let
\begin{equation}\label{mix:transform}
 u=r^{-\beta}e^{\mp Tf}w,\qquad
 \tilde w=\tilde r^\beta e^{\pm T\tilde s}u .
\end{equation}
Then $|\tilde w|\approx|w|$ by \eqref{mix:freeze}.
In \eqref{cyl:pull} with $B=0$ the term $D$ is bounded in both
coordinate systems by \eqref{mix:matrix} and the coefficient bounds.
Thus
\[
 r^{\beta+2}e^{\pm Tf}Pu=H-W_\pm w+O(|w|).
\]
Expressing $Pu$ in the new coordinates gives
\begin{equation}\label{mix:changed}
 \big|\tilde P_{\pm T}\tilde w+(\tilde r/r)^2W_\pm\tilde w\big|
 \lesssim |H|+|w|.
\end{equation}

\topic{Quadratic form}
Use $(s,\theta)$ for the new cylinder coordinates and keep $r$
for the original Euclidean radius in the ratio $\tilde r/r$.
Let $\widehat v_k(\zeta)$ be the projection onto spherical harmonics
of degree $k$ of the unitary Fourier transform of $v$ in $s$
at frequency $\zeta$ (so $\partial_s$ acts by $i\zeta$).
The constant coefficient operator and its symbol are
\begin{equation}\label{mix:symbol}
 \begin{aligned}
 P^0_{\pm T}&=(\partial_s\mp T)^2+\Delta_{S^{d-1}}-\beta^2,\\
 p_{\pm T}(\zeta,k)&=(i\zeta\mp T)^2-(k+\beta)^2,\\
 |p_{\pm T}|&=\sqrt{\zeta^2+(T+k+\beta)^2}\sqrt{\zeta^2+(T-k-\beta)^2}.
 \end{aligned}
\end{equation}
Near $\zeta=0$, $k+\beta=T$ the symbol in \eqref{mix:symbol}
can be small. To retain the $L^2$ term of \eqref{mix:local}, give
$X=H^1(\Cyl)$ the norm
\begin{equation}\label{mix:energy}
 \|v\|_X^2=\sum_{k\ge0}\int_\R
 (|p_T(\zeta,k)|+a_0^2)\|\widehat v_k(\zeta)\|_{L^2(S^{d-1})}^2\dd\zeta .
\end{equation}
Extend $W$ from the image of $2U$ by zero. We claim that
\begin{equation}\label{mix:form}
 \int |W||v|^2\lesssim\delta\|v\|_X^2\qquad(v\in H^1(\Cyl)).
\end{equation}
On
$|\zeta|+k>C T$ with $C$ large, \eqref{mix:symbol} gives
$T^2+\zeta^2+k^2\lesssim |p_T|$. For this part $v_{\rm hi}$,
apply \eqref{green:form} in a fixed chart containing the patch,
with a cutoff equal to one on the patch and $R=c'/T$.
For $c'$ small the preimages of such balls have diameter at most
$1/T$. By metric comparability, \eqref{kato} and \eqref{mix:small},
\begin{equation}\label{mix:hi}
 \int|W||v_{\rm hi}|^2
 \lesssim\delta(\|\nabla v_{\rm hi}\|_2^2+T^2\|v_{\rm hi}\|_2^2)
 \lesssim\delta\|v_{\rm hi}\|_X^2.
\end{equation}

Near the characteristic set, H\"older with $W\in L^{d/2}$ requires
$L^{q_*}$ control with $1/q_*=1/2-1/d$, including $q_*=\infty$
for $d=2$. In the remaining range the first factor of $|p_T|$
in \eqref{mix:symbol} is comparable to $T$. The second measures
distance to the characteristic set. Distances below $h_0$ are
already covered by $a_0^2=Th_0$ in \eqref{mix:energy}. Accordingly,
split $v-v_{\rm hi}$ into bands $v_b$ given by
\begin{equation}\label{mix:bands}
 b\le h_0+|\zeta|+|k+\beta-T|<2b,\qquad b=2^jh_0,\quad j\ge0.
\end{equation}
By \eqref{mix:weights} and \eqref{mix:symbol}, on each band the weight
in \eqref{mix:energy} is comparable to $Tb$. For $d\ge3$ the
critical exponent in \cite[Sec.~5.1, pp.~138--150]{Sogge} on $S^{d-1}$
is $q_*=2d/(d-2)$. Thus for a spherical harmonic $Y_k$ of degree
$k\le CT$,
\[
 \|Y_k\|_{q_*}\lesssim (1+k)^{1/2-1/d}\|Y_k\|_2
 \lesssim T^{1/2-1/d}\|Y_k\|_2 .
\]
For $d=2$ the same bound holds since each degree on $S^1$ has at most
two Fourier modes.
At each $s$, summing over the $O(b)$ degrees in \eqref{mix:bands}
by Cauchy--Schwarz costs a factor $b^{1/2}$. Since $|\zeta|<2b$,
Bernstein's inequality in $s$ with values in $L^2(S^{d-1})$
costs a further $b^{1/d}$. Thus
\begin{equation}\label{mix:band}
 \|v_b\|_{q_*}\lesssim T^{1/2-1/d}b^{1/2+1/d}\|v_b\|_2
 \lesssim(b/T)^{1/d}\|v_b\|_X.
\end{equation}
Since $\sum_{b\lesssim T}(b/T)^{2/d}\lesssim_d1$, Cauchy--Schwarz in
\eqref{mix:band} gives $\|v-v_{\rm hi}\|_{q_*}\lesssim\|v\|_X$.
Applying H\"older's inequality and adding \eqref{mix:hi}
proves \eqref{mix:form} by \eqref{mix:small}.

\topic{Absorption}
By \eqref{mix:form}, $W$ maps $X$ to its $L^2$ dual $X^*$
with norm $O(\delta)$. For $v\in X$,
a scalar $F\in L^2$ and an $L^2$ tangent field $G$, Plancherel and
\eqref{mix:symbol}--\eqref{mix:energy} give
\begin{equation}\label{mix:dualnorm}
 \begin{aligned}
 \|v\|_X&\le \|P^0_{\pm T}v\|_{X^*}+a_0\|v\|_2,\\
 \|F+\Div G\|_{X^*}&\lesssim a_0^{-1}(\|F\|_2+T\|G\|_2).
 \end{aligned}
\end{equation}
Indeed, divide $|p_T|+a_0^2$ by its square root and use the
triangle inequality for the first bound. For the second use
$\|\nabla v\|_2\lesssim\|v\|_X+T\|v\|_2$ and $a_0\lesssim T$.
Take $v=\chi\tilde w$ with $\chi$ supported in the image of $2U$,
equal to one on that of $U$, with derivatives of order $j=1,2$
bounded by $Ch_0^j$. By \eqref{mix:matrix} and \eqref{mix:dualnorm},
\begin{equation}\label{mix:pert}
 \begin{aligned}
 \|(\tilde P_{\pm T}-P^0_{\pm T})v\|_{X^*}
 &=\|(\Div\mp T\langle e_s,\cdot\rangle)E(\nabla\mp Te_s)v\|_{X^*}\\
 &\lesssim (h_0/a_0)\|v\|_X+a_0\|v\|_2 .
 \end{aligned}
\end{equation}
The cutoff error contains $\nabla\tilde w$ where $\chi$ may be
small, so the norm of $v$ need not control it. To use the
divergence bound in \eqref{mix:dualnorm}, write
\[
 \tilde P_{\pm T}v-\chi\tilde P_{\pm T}\tilde w
 =2\Div(\tilde w(I+E)\nabla\chi)+O(Th_0|\tilde w|).
\]
By \eqref{mix:dualnorm}, $a_0^2=Th_0$ and \eqref{mix:form},
\[
 \|\tilde P_{\pm T}v-\chi\tilde P_{\pm T}\tilde w\|_{X^*}
 \lesssim a_0\|w\|_{L^2(2U)},\qquad
 \|(\tilde r/r)^2W_\pm v\|_{X^*}\lesssim\delta\|v\|_X .
\]
Inserting \eqref{mix:changed} and \eqref{mix:pert} in
\eqref{mix:dualnorm}, and absorbing $C(\delta+h_0/a_0)\|v\|_X$
since $h_0/a_0\lesssim T^{-1/4}$, gives
\begin{equation}\label{mix:xbound}
 \|v\|_X\lesssim a_0\|w\|_{L^2(2U)}+a_0^{-1}\|H\|_{L^2(2U)} .
\end{equation}
By \eqref{mix:freeze} and \eqref{mix:transform}, $|\tilde w|\approx |w|$.
Thus \eqref{mix:form} and \eqref{mix:xbound} give
\eqref{mix:local}.
\end{proof}

\begin{lemma}\label[lemma]{mix:main}
\resultbookmark{Lemma}{Carleman estimate with a critical potential}
Fix $\rho>0$ and assume \eqref{mix:small} with $T$ sufficiently
large and $\delta$ sufficiently small depending also on $\rho$.
Let $v\in H^1(\Omega)$ have compact support at distance at least
$\rho$ from $\partial\Omega$.
If $(P_T+W)v\in L^2$, then
\begin{equation}\label{mix:goal}
 \|a^2v\|_2\lesssim_\rho\|(P_T+W)v\|_2 .
\end{equation}
\end{lemma}

\begin{proof}
To use \eqref{mix:local} on both factors of the potential term,
we solve the adjoint equation without $W$. For $\psi\in L^2(\Omega)$,
\eqref{mix:free} bounds the functional
$P_T\varphi\mapsto\int a^2\psi\varphi$ on $P_T(C_c^\infty(\Omega))$.
By Hahn--Banach and $L^2$ duality there is $w$ such that
\begin{equation}\label{mix:dual}
 P_{-T}w=a^2\psi,\qquad \|w\|_2\lesssim\|\psi\|_2 .
\end{equation}
To apply \eqref{mix:local} we need $w\in H^1_{\rm loc}$. Let
$z=e^{Tf}w$. By \eqref{cyl:operator} and \eqref{mix:dual},
$P_cz=\beta^2z+e^{Tf}a^2\psi\in L^2_{\rm loc}$. In a chart,
including the volume density in the coefficients, write this as
$\Div(M\nabla z)=g$, with $M$ elliptic and Lipschitz. For concentric
balls $U\Subset U'$ in the chart and mollifiers $J_\epsilon$,
Friedrichs' lemma \cite[Lemma~17.1.5, (17.1.11)]{Hormander} gives
\begin{equation}\label{mix:localdual}
 \begin{aligned}
 \Div(M\nabla J_\epsilon z)
 &=J_\epsilon g+\Div\big([M,J_\epsilon]\nabla z\big),\\
 \|[M,J_\epsilon]\nabla z\|_{L^2(U)}
 &\lesssim \|\nabla M\|_{L^\infty(U')}\|z\|_{L^2(U')}.
 \end{aligned}
\end{equation}
Indeed, if $j_\epsilon$ is the mollifier kernel, integration by
parts moves the derivative from $z(y)$ to
$(M(x)-M(y))j_\epsilon(x-y)$. The bound follows by Young's
inequality since $|j_\epsilon(x)|+|x|\,|\nabla j_\epsilon(x)|$
has uniformly bounded $L^1$ norm by scaling.
Testing \eqref{mix:localdual} with $\chi^2 J_\epsilon z$ for
$\chi\in C_c^\infty(U)$ bounds $\|\chi\nabla J_\epsilon z\|_2$
independently of $\epsilon$. Hence $z,w\in H^1_{\rm loc}$.

Let $H=(P_T+W)v$. Cover $\supp v$ by the balls in \Cref{mix:twosigns}
with bounded overlap of their doubles. This follows by taking disjoint
smaller balls since $h$ in \eqref{mix:weights} is comparable on fivefold
dilates and we may take $c<\rho/10$. Apply \eqref{mix:local}
to $v$ and to $w$ in \eqref{mix:dual}.
To pair $v$ and $w$, multiply by $a_0$ for $v$ and by $a_0^{-1}$
for $w$. Since $a\approx a_0$ on each doubled ball by
\eqref{mix:weights}, summing squares gives
\begin{equation}\label{mix:paired}
 \begin{aligned}
 \|a\sqrt{|W|}\,v\|_2&\lesssim\sqrt\delta(\|a^2v\|_2+\|H\|_2),\\
 \|a^{-1}\sqrt{|W|}\,w\|_{L^2(\supp v)}&\lesssim\sqrt\delta\|\psi\|_2 .
 \end{aligned}
\end{equation}
Test \eqref{mix:dual} against $v$ and the equation for $v$ against
a cutoff of $w$ equal to $w$ near $\supp v$. By \eqref{mix:paired},
\begin{equation}\label{mix:absorb}
 \left|\int a^2\psi v\right|=\left|\int w(H-Wv)\right|
 \lesssim\|\psi\|_2\big(\|H\|_2+\delta\|a^2v\|_2\big).
\end{equation}
Take the supremum over $\|\psi\|_2=1$ in \eqref{mix:absorb} and absorb the last
term to obtain \eqref{mix:goal}.
\end{proof}

By the triangle inequality \eqref{mix:goal} also holds for $D$
in \eqref{cyl:pull} whenever $|D-W|\le\delta a^2$ and $\delta$ is
small enough in terms of $\rho$ and the coefficient and weight bounds.

\section{Proof of Proposition~\ref*{lin:main}. The doubling index}\label{proof:growth}

\subsection{Comparison of growth rates}
Let $u$ solve \eqref{rs:local}--\eqref{local:split} on $B_1$.
By \eqref{rs:point} we may work with its continuous representative.
To bound growth on an interval by its endpoint values, compare the
maximum of $|u|$ with $t^m$. For $m>0$ let
\begin{equation}\label{q:def}
 S(t)=\max_{\overline B_t}|u|,\qquad
 Q_m(t)=\log S(t)-m\log t\quad(0<t<1),\qquad \log0=-\infty .
\end{equation}

\begin{lemma}\label[lemma]{rs:3ball}
\resultbookmark{Lemma}{Comparison of growth rates}
For $0<\varepsilon<1$, suppose that
$\|A-I\|_{W^{1,\infty}(B_1)}$ and $\delta_0$ in
\eqref{local:split} are at most $c_{d,\varepsilon}$. If
$m\in\mathbb N+1/2$ and $m\ge C_{d,\varepsilon}L^{4/3}$, then
\begin{equation}\label{rs:3}
 \max_{a\le b\le c}Q_m(b)\le\max\{Q_m(a),Q_m(c)\}+\varepsilon m
 \qquad(0<a<c\le1/8).
\end{equation}
\end{lemma}

\begin{proof}
We seek a Carleman weight close to $r^{-m}$ so that the two
cutoff errors involve only the endpoints in \eqref{rs:3}.
To make the principal matrix equal to $I$ at the pole,
let $y=A(0)^{-1/2}x$ and use \eqref{cyl:coords} with $r=|y|$.
The new principal matrix is $A(0)^{-1/2}A(x)A(0)^{-1/2}$, with
$B_0,B_*$ evaluated at $x=A(0)^{1/2}y$. To obtain
$r^\beta e^{Tf}=r^{-m}e^{T\eta r}$ let $0<\eta<1/100$ depend on
$d,\varepsilon$ and take
\begin{equation}\label{rs:weight}
 T=m+\beta,\qquad f=s+\eta r,\qquad \omega=\eta r,\qquad
 \alpha=2\omega\qquad(0<r<1/2).
\end{equation}
For $\mathsf A=I$, \eqref{cyl:quant} gives $\sigma=\omega/2$
and the last two left sides of \eqref{cyl:positive} are
\begin{equation}\label{growth:curv}
 \omega\langle e_s,\zeta\rangle^2+\tfrac12\omega|\zeta|^2,
 \qquad \omega(f')^2 .
\end{equation}
Since the transformed matrix is $I$ at zero,
\[
 |\mathsf A-I|+|\nabla_{\Cyl}\mathsf A|\le C_d r\|\nabla A\|_\infty.
\]
By \eqref{cyl:quant} the errors in \eqref{growth:curv} are of
the same order. Taking $c_{d,\varepsilon}$ small compared with $\eta$
gives \eqref{cyl:positive} and \eqref{mix:radial}.

To apply \Cref{mix:main}, let $W=-r^2B_*$ in the new coordinates.
By \eqref{cyl:pull}, \eqref{local:split} and \eqref{rs:weight},
\begin{equation}\label{growth:pot}
 |D-W|\le C_d(r+r^2L^2)\le C_{d,\eta}L^2\sqrt\omega,\qquad
 \|W\|_{L^{d/2}(\dd\mu_c)}+\kappa_W(1/T)
 \le C_d c_{d,\varepsilon}.
\end{equation}
Indeed $\dd\mu_c=r^{-d}\dd y$. On a cylinder ball of radius $1/T$
centered at radius $r_0$, distances in $x$ are comparable to
$r_0$ times cylinder distances. The ball maps inside a ball
of radius $C_d r_0/T\le1/L$. Thus \eqref{kato} gives the second
bound in \eqref{growth:pot}, also for the logarithmic kernel.
The cost of absorbing $B_0$ determines the exponent $4/3$.
Indeed, by \eqref{mix:weights} and \eqref{growth:pot},
\[
 \frac{|D-W|}{a^2}
 \le \frac{C_{d,\eta}L^2\sqrt\omega}{T^{3/2}\sqrt\omega}
 =C_{d,\eta}\Big(\frac{L^{4/3}}{T}\Big)^{3/2}.
\]
Thus \eqref{mix:small} and $|D-W|\le\delta a^2$ hold for
$c_{d,\varepsilon}$ small and $C_{d,\varepsilon}$ large.
For $w\in H^1$ compactly supported in
$0<r<1/4$ with $(P-B)w\in L^2$, the support is at cylinder
distance at least $\log2$ from $r=1/2$. Apply \Cref{mix:main}
to $r^\beta e^{Tf}w$. By \eqref{cyl:pull}, \eqref{mix:goal} and $Th\ge T$,
\begin{equation}\label{rs:carineq}
 T\|r^\beta e^{Tf}w\|_{L^2(\dd\mu_c)}
 \le C_d\|r^{\beta+2}e^{Tf}(P-B)w\|_{L^2(\dd\mu_c)} .
\end{equation}

To recover the endpoint values in \eqref{q:def}, return to the
original balls. We have
$r/|x|=1+O(\eta)$ and $\dd\mu_c\approx_d |x|^{-d}\dd x$.
By \eqref{rs:weight}, for $0<j\le1/8$ and $\big||x|/j-1\big|\le2\eta$,
\begin{equation}\label{growth:cost}
 e^{-C_d\eta T}\le j^m r^\beta e^{Tf}\le e^{C_d\eta T}.
\end{equation}
Fix $a<b<c$ with $S(b)>0$. If $b>(1-3\eta)c$, then
$Q_m(b)\le Q_m(c)+4\eta m$ by monotonicity of $S$. Otherwise
place the transition layers inside $B_a$ and $B_c$ to use
$S(a)$ and $S(c)$. Take $\chi$ radial in $x$, rising from zero to one on
$[(1-2\eta)a,(1-\eta)a]$ and falling to zero on
$[(1-2\eta)c,(1-\eta)c]$. For $w=\chi u$, \eqref{rs:local} gives
\begin{equation}\label{loc:Pcomm}
 (P-B)w=2\langle A\nabla\chi,\nabla u\rangle+(P\chi)u .
\end{equation}
On the layer at $j=a,c$ take $|D^k\chi|\le C_\eta j^{-k}$
for $k=1,2$. By \eqref{rs:cacc} on enlarged layers inside $B_j$,
the $L^2(j^{-d}\dd x)$ norm of $j\nabla u$ there is at most
$C_{d,\eta}(1+jL)S(j)$. By \eqref{growth:cost} and
\eqref{loc:Pcomm}, the right side of \eqref{rs:carineq} is at most
\begin{equation}\label{growth:rhs}
 C_{d,\eta}(1+L)e^{C_d\eta T}\big(e^{Q_m(a)}+e^{Q_m(c)}\big).
\end{equation}

For the left side, take $z$ attaining $S(b)$ and let
$l=|z|$. If $l\le a$, then $Q_m(b)\le Q_m(a)$. Otherwise the ball
$B_{\eta l/(10(1+lL))}(z)$ lies where $\chi=1$ and has radius
at most $1/L$. By \eqref{rs:point} and
\eqref{growth:cost}, the left side of \eqref{rs:carineq} is at least
\begin{equation}\label{growth:lhs}
 c_{d,\eta}T(1+L)^{-d/2}e^{-C_d\eta T}l^{-m}S(b)
 \ge c_{d,\eta}T(1+L)^{-d/2}e^{-C_d\eta T}e^{Q_m(b)}.
\end{equation}
Taking logarithms in \eqref{growth:rhs}--\eqref{growth:lhs} gives
\eqref{rs:3} with error
$C_d\eta T+C_{d,\eta}\log(2L)$. Choose $\eta$ small and then
$C_{d,\varepsilon}$ large, with $c_{d,\varepsilon}$ small enough for \eqref{growth:pot}.
\end{proof}

\Needspace*{3\baselineskip}
\subsection{Propagation and the doubling index}
\begin{proof}[Proof of \Cref{lin:main}]
The continuous local representatives from \eqref{rs:point} agree
on overlaps since they agree almost everywhere.

Normalize $\|u\|_\infty=1$. We first bound growth at each center
in terms of the size of $u$ on a fixed ball. Use coordinates centered
at $y$ with $g(y)=I$, so $A(0)=I$ in \eqref{rs:local}.
On a finite atlas choose a common dilation factor $\kappa>0$
small enough for the matrix bound in \Cref{rs:3ball} with
$\varepsilon=(\log2)/20$. Shrinking the charts and $\kappa$ if
necessary, \eqref{lambda:def}, \eqref{local:split} and
\eqref{rec:inherit} give the required potential bounds with
$L=C_{g,V}\Lambda$.
Fix $r_*=1/32$. Let $B_y(r)$ be the preimage of $B_r$ under
the rescaled chart. For $\kappa$ small,
\begin{equation}\label{growth:balls}
 B_g(y,0.9\kappa r)\subset B_y(r)\subset B_g(y,1.1\kappa r)
 \qquad(0<r\le4r_*).
\end{equation}
Use \eqref{q:def} in this chart with $S_y(t)=\sup_{B_y(t)}|u|$.
Suppose $S_y(2r_*)>0$. From $2r_*$ to $4r_*$ the increase in
$\log S_y$ is at most $-\log S_y(2r_*)$. To exclude the outer
endpoint in \eqref{rs:3}, we want $m\log2$ to exceed this increase
by more than $\varepsilon m$. Choose the least $m\in\mathbb N+1/2$
satisfying
\begin{equation}\label{growth:degree}
 m>C_{g,V}\big(\Lambda^{4/3}-\log S_y(2r_*)\big).
\end{equation}
This meets the threshold in \Cref{rs:3ball} for $C_{g,V}$ large.
As $S_y(4r_*)\le1$, \eqref{q:def} and \eqref{growth:degree} give
\[
 Q_m(2r_*)-Q_m(4r_*)\ge m\log2+\log S_y(2r_*)>\varepsilon m .
\]
Thus $4r_*$ cannot give the larger endpoint value in \eqref{rs:3}
on $[t,4r_*]$ for $0<t\le r_*$. By \eqref{q:def},
\begin{equation}\label{growth:small}
 S_y(s)\le e^{\varepsilon m}(s/t)^m S_y(t)
 \qquad(0<t\le r_*,\ t\le s\le4r_*).
\end{equation}

It remains to bound $m$ independently of $y$. Taking
$(t,s)=(r_*,2r_*)$ in \eqref{growth:small} and using minimality
of $m$ in \eqref{growth:degree} gives
\begin{equation}\label{growth:chain}
 -\log S_y(r_*)\le C_{g,V}'\big(\Lambda^{4/3}-\log S_y(2r_*)\big).
\end{equation}
By \eqref{growth:balls}, $B_y(r_*)\subset B_{y'}(2r_*)$ when
$\dist_g(y,y')\le\kappa r_*/2$. By compactness and connectedness, a chain
of bounded length with this spacing joins a maximum point of $|u|$
to $y$. At the initial center the maximum is one. At each step
$S_{y'}(2r_*)\ge S_y(r_*)>0$, so the next application of
\eqref{growth:chain} is justified. Iteration gives
\begin{equation}\label{growth:propagate}
 S_y(r_*)\ge e^{-C_{g,V}\Lambda^{4/3}}\qquad(y\in\Man).
\end{equation}
Thus \eqref{growth:degree} gives $m\lesssim_{g,V}\Lambda^{4/3}$
at every center. By \eqref{growth:balls} and \eqref{growth:small},
\[
 \frac{\sup_{B_g(y,2.2\kappa t)}|u|}{\sup_{B_g(y,1.1\kappa t)}|u|}
 \le \frac{S_y(4t)}{S_y(t)}
 \le e^{\varepsilon m}4^m\qquad(0<t\le r_*).
\]
For larger radii the ratio in \eqref{cap:def} is at most
$1/S_y(r_*)$ by \eqref{growth:balls}. Now \eqref{growth:propagate}
gives \eqref{lin:geodouble}.
\end{proof}

\section{Proof of Proposition~\ref*{geom:main}. Nodal measure and the doubling index}\label{proof:geom}

\subsection{Volume and projection estimates}\label{proof:list}

Let $K\subset\R^n$ be finite and nonempty, $n\ge2$. For
$Y\subset\R^n$ let $Y_r$ denote its open $r$-neighborhood and
let $A=K_1$. We want to count directions along which translation
moves a point away from $K$. At $x\in K$ consider a family
$\mathcal D(x)\subset S^{n-1}$ satisfying, for fixed $a\ge1$ and
$\eta,b\ge0$,
\begin{equation}\label{heat:support}
 v^T(x'-x)\le a+\eta\rho+b\rho^{3/2},
 \qquad v\in\mathcal D(x),\quad x'\in K,\quad \rho=|x'-x|.
\end{equation}
Expanding $|x+tv-x'|^2$ and using \eqref{heat:support} gives
$\dist(x+tv,K)\ge t/2$ when $t>0$ and $a/t,\eta,b^2t$ are small.
Since $v$ can vary with $x$, we must also control the volume
lost when the translates overlap. All constants here are independent of $n$.

\subsubsection{Volume near the translates}

Taking midpoints halves the translation length and lets us use
Brunn--Minkowski to bound the volume at the new scale. To add
these bounds we need disjoint midpoint sets, so we partition both
sets using the same targets. To control their spread, we use the
second moment about $x\in\R^n$.
For compact $F$ of positive volume let $M(F,x)\ge0$ satisfy
\begin{equation}\label{heat:rms}
 M(F,x)^2=|F|^{-1}\int_F|y-x|^2\dd y,\qquad M(\{x\},x)=0.
\end{equation}
Partitions and disjointness are understood up to null sets.

\begin{lemma}\label[lemma]{heat:midpoint}
\resultbookmark{Lemma}{Volume and second moments at midpoints}
Let $m_i>0$ be a finite list, $x_i,z_i\in\R^n$ and $q\ge0$.
For compact $F,G$ with $|F|=\sum_i m_i$ and $|G|=q|F|$,
choose compact partitions $F_i,G_i$ of volumes $m_i,qm_i$
minimizing the respective costs
\begin{equation}\label{heat:cost}
 \sum_i\int_{F_i}|y-z_i|^2\dd y,\qquad
 \sum_i\int_{G_i}|y-z_i|^2\dd y.
\end{equation}
For $q=0$ ignore $G$ and take $G_i=\{z_i\}$. The partitions
can be chosen to admit disjoint compact sets $L_i\subset(F_i+G_i)/2$ with
\begin{equation}\label{heat:mid}
 |L_i|=\Big(\frac{1+q^{1/n}}2\Big)^n m_i,\qquad
 2M\Big(L_i,\frac{x_i+z_i}{2}\Big)
 \le M(F_i,x_i)+M(G_i,z_i).
\end{equation}
\end{lemma}

\begin{proof}
For distinct $z_i$, we adjust the volumes of the nearest-point
cells by moving their separating hyperplanes parallel to themselves.
Use weights $\lambda=(\lambda_i)$ and assign $y\in F$ to the index
minimizing $|y-z_i|^2-\lambda_i$.
To prescribe the volumes, minimize
\begin{equation}\label{heat:partition}
 \int_F\max_i\{\lambda_i-|y-z_i|^2\}\dd y-\sum_i m_i\lambda_i .
\end{equation}
A common shift of the $\lambda_i$ leaves \eqref{heat:partition}
unchanged. Under $\max_i\lambda_i=0$ the integral is bounded and
$-\sum_i m_i\lambda_i\to\infty$ as $|\lambda|\to\infty$.
Ties lie on hyperplanes, so at a minimum the $i$th derivative is
$|F_i|-m_i=0$ for the closed cell $F_i$ where $i$ attains the maximum.
Integrating the pointwise minimum proves optimality in \eqref{heat:cost}.

Repeat for $G$. For $i\ne j$, projection onto $z_i-z_j$ orders
$F_i,F_j$ and $G_i,G_j$ in the same way. Hence the sets
$(F_i+G_i)/2$ are disjoint up to null sets. For repeated targets,
merge their cells first, then split by parallel slabs in the same
order in both partitions. The same separation holds for $q=0$
with $G_i=\{z_i\}$.

By Brunn--Minkowski, $(F_i+G_i)/2$ has at least the volume
in \eqref{heat:mid}. Intersect it with a closed ball about
$(x_i+z_i)/2$ to obtain exactly that volume. Call the result $L_i$.
For $0<p<1$ let $r_F(p),r_G(p),r_L(p)$ be the least radii enclosing
a fraction $p$ of $F_i,G_i,L_i$ about $x_i,z_i,(x_i+z_i)/2$,
respectively. Take $r_G=0$ for a singleton. The midpoints from the
first two balls have volume at least $p|L_i|$ by Brunn--Minkowski.
Since truncation keeps the nearest points, we get
\begin{equation}\label{heat:radii}
 2r_L(p)\le r_F(p)+r_G(p),\qquad
 \int_0^1 r_F(p)^2\dd p=M(F_i,x_i)^2.
\end{equation}
The identity follows from \eqref{heat:rms} by integration in level
sets and holds for each set. Taking $L^2(0,1)$ norms in
\eqref{heat:radii} proves \eqref{heat:mid}.
\end{proof}

\begin{lemma}\label[lemma]{heat:volume-lemma}
\resultbookmark{Lemma}{Volume near translates}
Suppose \eqref{heat:support} holds. Let $x_i\in K$, $v_i\in \mathcal{D}(x_i)$
and let $F_i\subset B_1(x_i)$ be finitely many disjoint measurable sets.
For $t\ge1$ and $R_0=2^k t$, $k\ge1$ an integer, let
\begin{equation}\label{heat:error}
 \varepsilon=C\big(\sqrt{a/t}+\eta\log(2R_0/t)+b^2R_0\big).
\end{equation}
For a sufficiently large absolute $C$,
\begin{equation}\label{heat:volume}
 \Big|\bigcup_i B_{\varepsilon t}(x_i+tv_i)\Big|
 \ge \tfrac12(1-t/R_0)^n\sum_i|F_i|.
\end{equation}
\end{lemma}

\begin{proof}
By inner approximation take $F_i$ compact with $m_i=|F_i|>0$.
Let $F=\bigcup_iF_i$ and $Y_i(r)=x_i+rv_i$. We halve $r$ from
$R_0$ to $t$. Each step of \Cref{heat:midpoint} requires a
new partition of $F$ with targets $Y_i(r)$. We first bound its
second moments about the original centers $x_i$. For this we
need a lower bound on the cost of sending a point far from $x_i$
to $Y_i(r)$.

For $y\in F\cup K$ choose $x'\in K$ within distance one of $y$. Use \eqref{heat:support}
with $\rho\le|y-x_i|+1$ and apply Young's inequality to obtain, for $r\ge1$,
\begin{equation}\label{heat:distance}
 |y-Y_i(r)|^2\ge r^2+\tfrac12|y-x_i|^2
   -C(ra+r^2\eta^2+r^4b^4).
\end{equation}
Let $E_i$ minimize \eqref{heat:cost} with $z_i=Y_i(r)$ and
$|E_i|=m_i$. Comparison with the partition $F_i$ bounds its
cost by $(r+1)^2|F|$. Integrating \eqref{heat:distance} over $E_i$
and summing gives
\begin{equation}\label{heat:step}
 \frac1{|F|}\sum_i m_i M(E_i,x_i)^2
 \lesssim ra+r^2\eta^2+r^4b^4 .
\end{equation}

Starting with $G_i=\{Y_i(R_0)\}$, construct disjoint sets $G_i$
at each scale $r$ and measure their spread by $d_r\ge0$, where
\begin{equation}\label{heat:moment}
 q_r=(1-r/R_0)^n,\qquad |G_i|=q_r m_i,\qquad
 d_r^2=\frac1{|F|}\sum_i m_i M(G_i,Y_i(r))^2 .
\end{equation}
Apply \Cref{heat:midpoint} to $F$ and $\bigcup_iG_i$ with $z_i=Y_i(r)$.
Repartitioning the latter can only decrease $d_r$ by
\eqref{heat:rms} and \eqref{heat:cost}. The sets $L_i$ in
\eqref{heat:mid} serve as the new $G_i$ at $r/2$ since
\[
 (x_i+Y_i(r))/2=Y_i(r/2),\qquad
 (1+q_r^{1/n})/2=q_{r/2}^{1/n}.
\]
The triangle inequality in \eqref{heat:mid}, with weights
$m_i/|F|$, and \eqref{heat:step} give
\begin{equation}\label{heat:sum}
 \frac{d_{r/2}}{r/2}\le\frac{d_r}{r}
       +C\big(\sqrt{a/r}+\eta+b^2r\big).
\end{equation}
The first and last errors form geometric sums dominated by the
smallest and largest radii, respectively. Only $\eta$ incurs a
factor of $k$. Since $d_{R_0}=0$, summing \eqref{heat:sum} over $r=2^jt$,
$1\le j\le k$, yields $d_t/t\le\varepsilon/2$ for $C$ large
in \eqref{heat:error}. By \eqref{heat:rms} and \eqref{heat:moment},
\[
 \sum_i|G_i\setminus B_{\varepsilon t}(Y_i(t))|
 \le q_t|F|\,\frac{d_t^2}{\varepsilon^2t^2}
 \le\tfrac14 q_t|F|.
\]
Disjointness gives \eqref{heat:volume}.
\end{proof}

\subsubsection{Heat kernel estimates}

For $s,r>0$ and bounded measurable $f$ on $\R^n$ use the heat operators
\begin{equation}\label{heat:def}
 P_s f(z)=e^{s^2\Delta/2}f(z)
 =(2\pi s^2)^{-n/2}\int_{\R^n} e^{-|y-z|^2/(2s^2)}f(y)\dd y,
 \qquad P_sP_r=P_{\sqrt{s^2+r^2}} .
\end{equation}
For $h,z\in\R^n$ and nonempty measurable $F,G\subset\R^n$
with $D=\dist(F,G)$ we use
\begin{align}
 (P_s\ind_F(z+h))^2 &\le e^{|h|^2/s^2}P_s\ind_F(z),\label{heat:shift}\\
 P_s\ind_F(z)P_s\ind_G(z)&\le e^{-D^2/(4s^2)},\label{heat:sep}\\
 \int_F P_s\ind_G\dd y &\le e^{-D^2/(4s^2)}\sqrt{|F||G|}
 \quad (|F|,|G|<\infty).\label{heat:dg}
\end{align}
Completing the square and applying Cauchy--Schwarz in
\eqref{heat:def} gives \eqref{heat:shift}. Let $p$ be the kernel
in \eqref{heat:def} with $s,z$ fixed. For $x\in F$, $y\in G$,
\[
 \sqrt{p(x)p(y)}
 =e^{-|x-y|^2/(8s^2)}p\Big(\frac{x+y}{2}\Big)
 \le e^{-D^2/(8s^2)}p\Big(\frac{x+y}{2}\Big).
\]
Apply the Pr\'ekopa--Leindler inequality
\cite[Theorem~7.1]{Gardner} with weight $1/2$ to
$p\ind_F$, $p\ind_G$ and $e^{-D^2/(8s^2)}p$. Squaring gives
\eqref{heat:sep}. For
$f_1=P_{s/\sqrt2}\ind_F$ and $f_2=P_{s/\sqrt2}\ind_G$, the
semigroup identity in \eqref{heat:def} and \eqref{heat:sep} give
\[
 \int_F P_s\ind_G\dd y=\int f_1f_2
 \le \|f_1f_2\|_\infty^{1/2}\|f_1\|_1^{1/2}\|f_2\|_1^{1/2}
 \le e^{-D^2/(4s^2)}\sqrt{|F||G|},
\]
which proves \eqref{heat:dg}.

\subsubsection{Counting directions}\label{sec:counting}

For $y\in A$ let $\pi(y)$ be a nearest point of $K$, breaking ties in
a fixed order. We first show that for most $y$, every admissible
translate has small heat kernel integral over a thick neighborhood of $K$.

For a translation of length $t$ and Gaussian width $s$, put
$H=t/s$. A gap comparable to $t$ gives exponential decay in
$H^2$ by \eqref{heat:dg}, so we can allow volume factors of
size $e^{o(H^2)}$.

\begin{lemma}\label[lemma]{heat:bad-lemma}
\resultbookmark{Lemma}{Heat kernel bound at translated points}
Assume \eqref{heat:support}. Allow all data to vary along a sequence
with $H\to\infty$, $t=sH\to\infty$. Suppose $R_0=2^kt$ for some
integer $k\ge1$ and
\begin{equation}\label{heat:params}
 \frac at+\eta\log(2R_0)+b^2R_0=o(1),\qquad
 \frac{nt}{R_0}+\log\frac{|K_t|}{|A|}=o(H^2).
\end{equation}
For fixed $0<\delta<1$ let $G=K_{(1-\delta)t}$ and $c_\delta=\delta^2/100$.
Eventually, for all $y\in A$ outside a set of volume at most
$e^{-c_\delta H^2}|A|$,
\begin{equation}\label{heat:bad}
 P_s\ind_G(y+tv)\le e^{-c_\delta H^2}\qquad (v\in \mathcal{D}(\pi(y))).
\end{equation}
\end{lemma}

\begin{proof}
Let $F$ be the exceptional set in \eqref{heat:bad}. To avoid summing
over directions, choose just one violating translation per cell.
By \eqref{heat:def}, $F$ is relatively open in each cell of $\pi$.
For each $x_i\in K$ with $|F_i|>0$, where
$F_i=F\cap\pi^{-1}(x_i)$, choose
\begin{equation}\label{heat:violation}
 y_i\in F_i,\qquad v_i\in\mathcal D(x_i),\qquad
 P_s\ind_G(y_i+tv_i)>e^{-c_\delta H^2}.
\end{equation}
If $|F|=0$ we are done. Otherwise apply \Cref{heat:volume-lemma}
to these $F_i$. By \eqref{heat:params} we have $\varepsilon=o(1)$
in \eqref{heat:error}. For the union $\Omega$ in \eqref{heat:volume},
\begin{equation}\label{heat:exception}
 |\Omega|\ge e^{-o(H^2)}|F|,\qquad
 \dist(\Omega,G)\ge\delta t/2 .
\end{equation}
Indeed, $nt/R_0=o(H^2)$ controls the volume loss and
\eqref{heat:distance} gives
\[
 \dist(x_i+tv_i,K)^2\ge t^2-C(ta+t^2\eta^2+t^4b^4)=(1-o(1))t^2 .
\]
Each point of $\Omega$ lies within $1+\varepsilon t=o(t)$ of some
$y_i+tv_i$. Apply \eqref{heat:shift} to \eqref{heat:violation}
and \eqref{heat:dg} to the sets in \eqref{heat:exception} to get
\begin{equation}\label{heat:badmass}
 e^{-(2c_\delta+o(1))H^2}|\Omega|
 \le\int_\Omega P_s\ind_G\dd y
 \le e^{-\delta^2H^2/16}\sqrt{|\Omega||G|}.
\end{equation}
By \eqref{heat:params}, $|G|\le |K_t|\le e^{o(H^2)}|A|$.
Thus \eqref{heat:exception}--\eqref{heat:badmass} imply
\[
 |F|\le e^{(4c_\delta-\delta^2/8+o(1))H^2}|A|
 \le e^{-c_\delta H^2}|A| . \qedhere
\]
\end{proof}

We now turn this drop in heat mass into a count. The argument
only needs the drop at one common point $z$, so it will also
apply to directions drawn from several centers.

\Needspace*{3\baselineskip}
\begin{lemma}\label[lemma]{heat:count-lemma}
\resultbookmark{Lemma}{Counting separated directions}
Let $0<\varepsilon<1$, $0<\delta\le\varepsilon^2/16$,
$t>16/\varepsilon^2$ and $G=K_{(1-\delta)t}$.
For $s>0$ and $z\in\R^n$ with $P_s\ind_A(z)\ge m>0$,
every $\varepsilon$-separated $V\subset S^{n-1}$ satisfies
\begin{equation}\label{heat:count}
 P_s\ind_G(z+tv)\le m/2\quad(v\in V)
 \quad\Longrightarrow\quad
 \#V\le 4m^{-2}e^{t^2/(4s^2)} .
\end{equation}
\end{lemma}

\begin{proof}
Translate both sets halfway so the two heat integrals are evaluated
at the same point. For $v\in V$ let
\begin{equation}\label{heat:half}
 F_v=(A+tv/2)\setminus(G-tv/2).
\end{equation}
These sets are disjoint. Indeed, if $y\in F_v\cap F_{v'}$ with
$v\ne v'$, then $y+tv/2\notin G$ and $y-tv'/2\in K_1$. Hence
\begin{equation}\label{heat:disjoint}
 (1-\delta)t\le\dist(y+tv/2,K)
 \le 1+t|v+v'|/2\le1+t(1-\varepsilon^2/8),
\end{equation}
contrary to the bounds on $t,\delta$. By \eqref{heat:def},
\eqref{heat:half} and the hypothesis in \eqref{heat:count},
\[
 P_s\ind_{F_v}(z+tv/2)
 \ge P_s\ind_A(z)-P_s\ind_G(z+tv)\ge m/2 .
\]
Translate back by \eqref{heat:shift} and use disjointness
from \eqref{heat:disjoint} to obtain
\[
 \tfrac14 m^2 e^{-t^2/(4s^2)}\#V
 \le\sum_{v\in V}P_s\ind_{F_v}(z)\le1 . \qedhere
\]
\end{proof}

\subsection{The local bound}

Write $n$ for the dimension of the manifold and use $d\ge n$ as
a large parameter, so the argument also covers small $n$. In
Sections~\ref{sec:prelim} and~\ref{proof:growth} the dimension is
now $n$, so $\Cyl=\R\times S^{n-1}$ and $\beta=(n-2)/2$ in
\eqref{cyl:coords}.

Let $u$ be a continuous real weak solution of \eqref{rs:local} on a
domain in $\R^n$. To keep the doubling index from increasing when
we shrink a ball and move its center, take the following suprema
over interior balls, with the convention of \eqref{cap:def}.
\begin{equation}\label{rec:indices}
 S_x(t)=\sup_{B_t(x)}|u|,\qquad
 \Jmax_s(x)=\sup_{0<t\le d^8s}\log_2\frac{S_x(2t)}{S_x(t)},\qquad
 N(b,s)=\sup_{|x-b|\le100\sqrt d\,s}\Jmax_s(x).
\end{equation}
For $0<\varepsilon_0\le 1/(2d)$ call $(b,s)$ admissible if
$v(y)=u(b+sy)$ is defined on $B_{d^{12}}$ and the rescaled
coefficients in \eqref{rec:inherit}, denoted by $A,B$, satisfy
\begin{equation}\label{rs:adm}
 \begin{gathered}
 \Div(A\nabla v)=Bv,\qquad A=A^T,\qquad B\in \mathcal{K}_n\cap L^{n/2},\\
 \|A-I\|_{W^{1,\infty}}+\|B\|_{n/2}+\kappa_B(2d^{12})
 \le\varepsilon_0 \qquad\text{on }B_{d^{12}} .
 \end{gathered}
\end{equation}
By \eqref{rec:inherit}, admissibility passes to $(b',s')$ whenever
$B_{d^{12}s'}(b')\subset B_{d^{12}s}(b)$.

To select a ball before knowing that the nodal measure is finite,
use the normalized volume of the $\delta$-neighborhood of $Z_u$.
For $\delta>0$ let
\begin{equation}\label{defF}
 \mathfrak m_\delta(b,s)
 =\frac{|(Z_u)_\delta\cap B_s(b)|}{\delta s^{n-1}}
 \le |B_1|\,\frac{s}{\delta}.
\end{equation}
Under $x=b+sy$ the tube width becomes $\delta/s$. Keeping the
whole rescaled domain preserves the ratio in \eqref{defF}.

\begin{lemma}\label[lemma]{rec}
\resultbookmark{Lemma}{Local bound for nodal tubes}
For all sufficiently large $d$ and $2\le n\le d$ one can choose
$\varepsilon_0,C_{d,n}>0$ so that every admissible pair $(b,s)$
with $N(b,s)<\infty$ satisfies, for an absolute $C$,
\begin{equation}\label{rs:rec}
 \mathfrak m_\delta(b,s)\le C_{d,n}(1+N(b,s))^{C\Phi(d)}
 \qquad(\delta>0).
\end{equation}
\end{lemma}

\subsection{Concentration where the doubling index is large}

A fractional drop $\xi$ in the doubling index should save a large
power of $d$ in \eqref{rs:rec}. The corresponding error in logarithmic
growth over a range of powers of $d$ is $O(\xi\log d)$. We need it
smaller than the variation $ET^2$ of a quadratic penalty over an
interval of log radii of length $T$. Let $M>1$, $\ell=\log d\ge M^4$,
and choose
\begin{equation}\label{basic}
 E=M^{-2}(\ell/d)^{2/3},\qquad T=\ell/M,\qquad
 \xi=ET^2/(M\ell)=M^{-3}E\ell .
\end{equation}
Thus $dE^{3/2}/\ell=M^{-3}$, as needed to control the volume loss
in \eqref{heat:params}. Fix $J=100$ to specify the range of radii.
By \eqref{bounds} and \eqref{basic} the exponent
\begin{equation}\label{rec:iter}
 p_*=\frac{1000J\ell}{\xi}=1000JM^5\Phi(d)
\end{equation}
has the required order for fixed $M$.

Suppose \Cref{rec} fails. We may take $M\to\infty$ and for each $M$
choose arbitrarily large $d$ and some $2\le n\le d$ for which
\eqref{rs:rec} fails with exponent $p_*$ in \eqref{rec:iter}.
We first pass to a limiting growth law at fixed $M,d,n$.
Only after this step will we let $M,d$ tend to infinity.
For the first limit take counterexamples with
\[
 \varepsilon_0\downarrow0,\qquad
 \frac{\mathfrak m_\delta(b,s)}{(1+N(b,s))^{p_*}}\to\infty .
\]

\topic{Choosing a ball}
Rescale to $(0,1)$. If the ratio above more than doubles on a pair
$(b,r)$ with $|b|\le2$ and $0<r\le1/2$, rescale that pair to $(0,1)$
and repeat. By \eqref{rec:indices} and \eqref{rs:adm} each new pair
is admissible with no larger doubling index, since
$2+d^{12}/2\le d^{12}$ and $2+50\sqrt d\le100\sqrt d$.
In the original coordinates $\delta$ stays fixed and each radius
is at most half the preceding one, so \eqref{defF} forces the process to stop.

Denote the resulting solutions, coefficients and tube widths by
$u_i,A^{(i)},B^{(i)},\delta_i$. Use $S_{x,i},\Jmax_{s,i},N_i(b,r)$
for \eqref{rec:indices} applied to $u_i$ and let $N_i=N_i(0,1)$.
Normalize the tube volume to have mass one,
\begin{equation}\label{prior:measures}
 m_i=\mathfrak m_{\delta_i}(0,1),\qquad
 \dd\nu_i=\frac{\ind_{(Z_{u_i})_{\delta_i}\cap B_1}}{\delta_i m_i}\dd x.
\end{equation}
Since $m_i\to\infty$, \eqref{defF} gives $\delta_i\to0$.
By the stopping rule, \eqref{defF} and \eqref{prior:measures},
\begin{equation}\label{rec:choice}
 \nu_i(B_r(b))\le 2r^{n-1}
 \left(\frac{1+N_i(b,r)}{1+N_i}\right)^{p_*}
 \le 2r^{n-1}\qquad (|b|\le2,\ 0<r\le1/2).
\end{equation}

\topic{Excluding a bounded doubling index}
Suppose $N_i$ is bounded along a subsequence. Normalize
$\sup_{B_1}|u_i|=1$, so $\sup_{B_4}|u_i|\le 2^{2N_i}$ by
\eqref{rec:indices}. By \eqref{rec:inherit}, \eqref{rs:adm} and
\eqref{rs:regular} at scale two there are $A^{(i)}$-harmonic
functions $h_i$ on $B_3$ with
\begin{equation}\label{tube:approx}
 \|u_i-h_i\|_{L^\infty(B_3)}
 +\operatorname{Lip}_{Z_{u_i}\cap B_2}h_i=o(1).
\end{equation}
By \eqref{tube:approx}, \eqref{rs:adm} and the interior estimate
\cite[Corollary~8.36, (8.91)]{GT}, the $h_i$ are bounded in
$C^{1,1/2}(\overline B_2)$. Since $A^{(i)}\to I$, a subsequence
converges in $C^1(\overline B_2)$ to a harmonic $h$ with $\sup_{B_1}|h|=1$.

The singular zeros of $h$ in $\overline B_1$ lie in a countable
union of smooth submanifolds of codimension two
\cite[Lemma~1.1]{Han}. Indeed, by analyticity each has finite
order $m\ge2$. Some derivative of order $m-2$ has a nonzero
trace-free Hessian there, hence of rank at least two. Two of
its first derivatives have independent gradients and vanish at
all zeros of order $m$. Apply the implicit function theorem and
take a countable cover for each $m$.

The singular set is therefore $\HH^{n-1}$-null and is compact by
continuity of $h$ and $\nabla h$. Cover it by finitely many
balls centered there with radii $r_j<1/2$ satisfying $\sum_j r_j^{n-1}<1/4$.
By \eqref{rec:choice} their union has $\nu_i$-mass at most $1/2$.

Cover the rest of $\overline B_1$ by finitely many boxes whose
doubles lie in $B_2$ and on whose doubles either $|h|\ge c>0$
or, after rotation, $\partial_n h_i\ge c>0$ for large $i$.
In the first case the box misses the tube by \eqref{tube:approx}.
In the second, for zeros $a,b$ of $u_i$ in the doubled box, write
$a',b'$ for the first $n-1$ coordinates. By \eqref{tube:approx},
\begin{equation}\label{tube:graph}
 c|a_n-b_n|\le |h_i(a)-h_i(b)|+C|a'-b'|
 \le o(1)|a-b|+C|a'-b'|.
\end{equation}
Two points on a vertical fiber of the tube in the box are within
$\delta_i$ of such zeros with $|a'-b'|\le2\delta_i$. Thus each
fiber has length $O(\delta_i)$ by \eqref{tube:graph}. By Fubini
and \eqref{prior:measures} the boxes have total mass $O(1/m_i)$,
so
\[
 1=\nu_i(B_1)\le\tfrac12+O(1/m_i).
\]
This contradicts $m_i\to\infty$. Hence $N_i\to\infty$.

\topic{Finding the centers}
For $N_i\ge1$ the gain from a drop in \eqref{rec:choice} is
\begin{equation}\label{tube:gain}
 N_i(b,r)\le(1-\xi)N_i
 \quad\Longrightarrow\quad
 \nu_i(B_r(b))\le 2r^{n-1}(1-\xi/2)^{p_*}
 \le 2r^{n-1}d^{-500J}
\end{equation}
by \eqref{rec:iter}. At radius $r_0=d^{-3J}$ the gain dominates
the factor $1/r_0$ from averaging over centers. Indeed, each
point is counted with weight $|B_1|r_0^n$, canceling all but
one power of $r_0$ in the mass bound. To locate the remaining
mass let $X_i$ be a maximal $r_0$-separated subset of
\begin{equation}\label{prior:centers}
 \big\{x\in\overline B_{1+(1+100\sqrt d)r_0}:
          \Jmax_{r_0,i}(x)>(1-\xi)N_i\big\}.
\end{equation}
We claim that these centers satisfy
\begin{equation}\label{prior:tube}
 |(X_i)_r|\ge \tfrac18 r|B_1|
 \qquad (Ed^{-J}\le r\le Ed^{-1}).
\end{equation}

Indeed, let $\alpha=(3+100\sqrt d)r_0$. For
$y\in B_1\setminus(X_i)_\alpha$ and $b\in B_{r_0}(y)$,
\eqref{rec:indices} and maximality in \eqref{prior:centers} give
\[
 \dist(b,X_i)>(1+100\sqrt d)r_0
 \quad\Longrightarrow\quad N_i(b,r_0)\le(1-\xi)N_i .
\]
Integrating \eqref{tube:gain} over
such $b\in B_{1+r_0}$ gives by Fubini
\begin{equation}\label{tube:outside}
 |B_1|r_0^n\,\nu_i(B_1\setminus(X_i)_\alpha)
 \le 2|B_1|(1+r_0)^n d^{-500J}r_0^{n-1}.
\end{equation}
Dividing \eqref{tube:outside} by $|B_1|r_0^n$ gives
$\nu_i((X_i)_\alpha)\ge1/2$. Since $2\alpha<r$ in
\eqref{prior:tube} by \eqref{basic}, Fubini and \eqref{rec:choice} give
\begin{equation}\label{tube:inside}
 \tfrac12 |B_1|(r/2)^n
 \le \int_{(X_i)_r}\nu_i(B_{r/2}(b))\dd b
 \le 2(r/2)^{n-1}|(X_i)_r|.
\end{equation}
Dividing in \eqref{tube:inside} proves \eqref{prior:tube}.

\subsection{Growth at the selected centers}
Keep $M,d,n$ fixed. The separation in the construction of
\eqref{prior:centers} bounds the cardinalities of $X_i$.
Pass to a subsequence of constant cardinality along which the
points converge to a finite set $X$. The lower bound in
\eqref{prior:tube} passes to $X$ since the boundary of each
positive-radius neighborhood is contained in finitely many spheres.

To compare growth at different centers, normalize on one large
ball and divide logarithms by $N_i$. A power law of degree $N_i$
then has slope one in log radius. Since maximizing points may
move, for $y\in B_{3d^6}$ let
\begin{equation}\label{rs:hypo}
 U_i(y)=\frac1{N_i}\log\frac{|u_i(y)|}{S_{0,i}(d^6)},\qquad
 U(y)=\lim_{\epsilon\downarrow0}\limsup_i\sup_{B_\epsilon(y)}U_i .
\end{equation}
At radii $d^6$ and $2d^6$, \eqref{rec:indices} gives $U_i\le2\log2$
on $B_{3d^6}$. Thus $U$ is upper semicontinuous, possibly $-\infty$.
By \eqref{rs:hypo}, $\limsup_i U_i(y_i)\le U(y)$ whenever $y_i\to y$,
with equality along some subsequence for a suitable $y_i\to y$.

In \eqref{prior:centers} the cutoff $r_0$ is fixed, but the radii
in the supremum in \eqref{rec:indices} can tend to zero. We need
growth estimates on the same interval for every $x\in X$.

\begin{lemma}\label[lemma]{convprof}
\resultbookmark{Lemma}{Growth at the selected centers}
For $x\in X$ and $d^{-2J}\le r\le d^2$,
\begin{equation}\label{rs:inc}
 \max_{\overline B_r(x)}U
 =\log(r/d^6)+O(d^{-6}+\xi\ell)=\log(r/d^6)+o(ET^2).
\end{equation}
The last error refers to $M,d\to\infty$ in \eqref{basic}.
\end{lemma}

\begin{proof}
Take $x_i\in X_i$ tending to $x$ and use \eqref{q:def} centered
at $x_i$, with $S(t)=S_{x_i,i}(t)$. We use \eqref{rs:3} twice.
With a slope just below $N_i$, the rapid growth on a small ball
excludes the inner endpoint. With a slope just above $N_i$, the
bound on doubling excludes the outer endpoint. Accordingly, round
$(1-2\xi)N_i$ down and $(1+2\xi)N_i$ up to
half-integers $m_-,m_+$. By \eqref{prior:centers} and
\eqref{rec:indices}, for some $t_i\le d^8r_0$,
\begin{equation}\label{rs:gaps}
 \begin{aligned}
 Q_{m_-}(2t_i)-Q_{m_-}(t_i)&>\xi N_i\log2,\\
 Q_{m_+}(5d^6)-Q_{m_+}(10d^6)&\ge2\xi N_i\log2 .
 \end{aligned}
\end{equation}
We can use \eqref{rs:3} up to radius $10d^6$ with error $o(N_i)$
as $i\to\infty$. Indeed, dilation about $x_i$ by $100d^6$ adds
only a constant to $Q_m$. By \eqref{rec:inherit} and \eqref{rs:adm}
the coefficient errors tend to zero, so we may take $B_0=0$, $L=1$
in \eqref{local:split} and any fixed $\varepsilon>0$ in
\Cref{rs:3ball} for large $i$.

For $d^{-2J}\le r\le 2d^2$, \eqref{rs:gaps} excludes the left
endpoint of $[t_i,d^6-2]$ for $m_-$ and the right endpoint of
$[r,10d^6]$ for $m_+$ in \eqref{rs:3}. Consequently
\[
 Q_{m_-}(r)\le Q_{m_-}(d^6-2)+o(N_i),\qquad
 Q_{m_+}(d^6+2)\le Q_{m_+}(r)+o(N_i).
\]
Since $|x_i|\le2$, \eqref{rec:indices} gives
\[
 S(d^6-2)\le S_{0,i}(d^6)\le S(d^6+2).
\]
Substitution in \eqref{q:def} yields
\begin{equation}\label{rs:slopes}
 \frac{m_+}{N_i}\log\frac r{d^6+2}-o(1)
 \le\frac1{N_i}\log\frac{S(r)}{S_{0,i}(d^6)}
 \le\frac{m_-}{N_i}\log\frac r{d^6-2}+o(1).
\end{equation}
In the lower bound of \eqref{rs:slopes} pass to a limit of maximizers.
In the upper bound use $r+\epsilon$ and let $\epsilon\downarrow0$.
By \eqref{rs:hypo} this gives \eqref{rs:inc}, since
$\xi\ell=ET^2/M$ by \eqref{basic}.
\end{proof}

\subsection{A two-plane test at a maximum}
The estimate \eqref{rs:inc} in \Cref{convprof} applies only at centers $x\in X$.
To vary the center and the direction, we test at a maximum of
$U+f$ for smooth $f$. A strict peak would give an exponential
gap in $e^{N_i f}|u_i|$ between a sequence approaching the peak
and a surrounding annulus. We identify when a Carleman estimate
would preclude such a gap.
Fix a pole $c$ away from the maximum. Use \eqref{cyl:coords}
with $r=|y-c|$ and take all derivatives in the product metric
of Section~\ref{sec:mult}, unchanged by reversing the sign of
the logarithmic radius.

\begin{lemma}\label[lemma]{rs:contact}
\resultbookmark{Lemma}{Limiting comparison}
Suppose $f$ is smooth and $U+f$ has a finite local maximum
at $z\in B_{3d^6}$ with $df(z)\ne0$. At $z$, for $e=\nabla f/|df|$,
\begin{equation}\label{e:limitcomparison}
 \min_{\substack{V\perp e\\ |V|=1}}
 \{\nabla^2 f[e,e]+\nabla^2 f[V,V]\}\le0 .
\end{equation}
\end{lemma}

\begin{proof}
If \eqref{e:limitcomparison} fails, subtract a small multiple
of the squared distance to $z$ from $f$. The maximum becomes strict
and the minimum stays positive. This leaves room to satisfy both
lower bounds in \eqref{cyl:positive}. With $H=\nabla^2f(z)$ choose
\begin{equation}\label{contact:alpha}
 -\min_{V\perp e,\ |V|=1}H[V,V]<\sigma_0<H[e,e],\qquad
 \alpha=\Delta_{\Cyl}f(z)+2\sigma_0 .
\end{equation}
For $\mathsf A=I$ at $z$, \eqref{cyl:operator}, \eqref{cyl:quant}
and \eqref{contact:alpha} give
\[
 \sigma=\sigma_0,\quad \mathcal H_Y=H,\quad
 YQ-2\sigma Q=2Q(H[e,e]-\sigma_0)>0,\quad
 (H+\sigma_0 I)|_{e^\perp}>0 .
\]
Adding $C Y\otimes Y$ to $H+\sigma_0 I$ makes it positive definite.
Write $\mathsf A_i,D_i$ for the coefficients in \eqref{cyl:pull}
associated with $A^{(i)},B^{(i)}$. Since $\mathsf A_i\to I$ locally in
$W^{1,\infty}$ by \eqref{rs:adm}, \eqref{cyl:positive} holds
with $\omega=1$ on a fixed neighborhood of $z$ for large $i$.

Take a cutoff $\chi$ supported there and equal to one near $z$.
Choose a compact $K$ in this neighborhood with $z\notin K$ and
$\supp d\chi\subset\operatorname{int}K$. On this patch $r$ is bounded
above and away from zero. Thus \eqref{kato} and \eqref{rs:adm} give
\begin{equation}\label{contact:pot}
 \|r^2B^{(i)}\|_{n/2}+\kappa_{r^2B^{(i)}}(1)=o(1).
\end{equation}
Indeed, the kernels are comparable near the diagonal, also for
$n=2$, and bounded away from it. Take Carleman parameter $N_i$, $W=-r^2B^{(i)}$
and $v=r^\beta e^{N_i f}\chi u_i$. By \eqref{contact:pot} and
\eqref{mix:weights}, \eqref{mix:small} holds and
$|D_i-W|\le C\le\delta a^2$ for large $i$. Absorbing this bounded
term in \eqref{mix:goal} and using \eqref{cyl:pull} and
\eqref{loc:Pcomm} gives in Euclidean coordinates
\begin{equation}\label{contact:car}
 N_i^{3/2}\|e^{N_i f}\chi u_i\|_2
 \le C\|e^{N_i f}(|u_i|+|\nabla u_i|)\|_{L^2(\supp d\chi)} .
\end{equation}
By \eqref{rs:hypo} choose $z_i\to z$ along a subsequence with
$U_i(z_i)\to U(z)$. On balls of radius $1/N_i$ the weight $e^{N_i f}$
varies by a bounded factor. Use \eqref{rs:point} at $z_i$ and
\eqref{rs:cacc} on a bounded-overlap cover of $\supp d\chi$ by such balls with
doubles in $K$. Substitution in \eqref{contact:car} gives
\begin{equation}\label{contact:peak}
 e^{N_i f(z_i)}|u_i(z_i)|
 \le C N_i^{n/2+1}\max_K e^{N_i f}|u_i| .
\end{equation}
The polynomial loss in \eqref{contact:peak} disappears on taking
logarithms and dividing by $N_i$. Subtracting the common normalization
in \eqref{rs:hypo} and using compactness of $K$ gives
\[
 U(z)+f(z)\le\limsup_i\max_K(U_i+f)\le\max_K(U+f),
\]
contradicting strictness.
\end{proof}

\subsection{A scale with slow volume growth}

After taking the limit in \eqref{rs:hypo}, let $M,d\to\infty$
as in \eqref{basic}. Thus $E=d^{-2/3+o(1)}$ and
$\ell^j=o(e^T)$ for every fixed $j>0$. The remaining local
estimates have absolute constants.

To use \eqref{heat:params} we need an upper bound on the growth
of tube volumes. We choose an exponent between the linear growth
in \eqref{prior:tube} and the quadratic decay expected from two
projections. Take $w$ maximizing $|X_r|/r^{5/4}$ on
$[Ed^{-J},Ed^{-1}]$. By \eqref{prior:centers}, $|X_r|\le2|B_1|$
on this interval. Comparing with the smallest radius in
\eqref{prior:tube} gives
\[
 \tfrac18(Ed^{-J})^{-1/4}\le\frac{|X_w|}{w^{5/4}|B_1|}
 \le2w^{-5/4},
 \qquad w\le Ed^{-3}
\]
by \eqref{basic}. Thus even $d^2w$ lies in the interval.
Measure displacements in units of $w$ and comparison radii in
units of $R=w/E$. A shift of size $w$ then changes a distance
of size $R$ by a relative amount $O(E)$. Maximality gives
\begin{equation}\label{geo:scale}
 \begin{gathered}
 w=ER,\qquad d^{-J}\le R\le d^{-1},\qquad K=X/w,\qquad A=K_1,\\
 |K_r|\le r^{5/4}|A|\qquad (1\le r\le d^2).
 \end{gathered}
\end{equation}

\subsection{Projection estimates}

Fix $x\in X$. Moving toward a maximum reduces the radius needed to
reach it, so \eqref{rs:inc} limits the projection of $x'-x$ in
that direction. To control both signs of the mean projection
later, we place the pole halfway between $x$ and a local average.
Their displacements from the pole are then opposite. We allow
all such averages since the section is still to be chosen.
Let $\operatorname{conv}$
denote the convex hull and take
\begin{equation}\label{geo:centers}
 c\in\mathcal C_x
 =\tfrac12\bigl(x+\operatorname{conv}
 (X\cap\overline B_{wd^{0.005}}(x))\bigr).
\end{equation}
At radius $Re^t$, subtract the leading term $\log(R/d^6)+t$ in
\eqref{rs:inc} and divide by $E$ to detect displacements of size
$w$. The error is then $o(T^2)$, so subtracting $(t-T)^2$ in
these units will localize the maximum near $T$.
For $-0.1\ell\le t\le2\ell$ and $v\in S^{n-1}$ let
\begin{equation}\label{geo:penalty}
 \phi(t)=\log(R/d^6)+t+E(t-T)^2,\qquad
 D_c(t,v)=\frac{U(c+Re^t v)-\phi(t)}{E}.
\end{equation}
We allow an error of $4$ in the maximum so that we can vary the
direction. Let
\begin{equation}\label{geo:marks}
 m(c)=\max_{t,v}D_c(t,v),\qquad
 (t,v)\text{ is a contact at }c\ \iff\ D_c(t,v)\ge m(c)-4.
\end{equation}
Choose $y_*$ maximizing $U$ on $\overline B_{Re^T}(x)$.
Comparing radii $Re^T$ and $Re^T/2$ in \eqref{rs:inc}, then
using \eqref{geo:scale} and \eqref{geo:centers}, gives
\begin{equation}\label{geo:peak}
 Re^T/2<|y_*-x|\le Re^T,\qquad \log(|y_*-c|/R)=T+O(1).
\end{equation}
Thus $m(c)$ is finite and attained by upper semicontinuity.

\subsubsection{A scalar test}
For $x'\in X$ write $h$ for its distance from $c$ in units of
$w$, so $p=he^{-t}$ measures that distance in units of $we^t$.
Let $\zeta$ be the cosine of the angle between $v$ and $x'-c$.
The squared distance to the test point then satisfies
\begin{equation}\label{geo:coordinates}
 h=\frac{|x'-c|}{w},\quad p=he^{-t},\quad
 \zeta=v^T\frac{x'-c}{|x'-c|},\quad
 \frac{|c+Re^tv-x'|^2}{R^2e^{2t}}=1-2Ep\zeta+E^2p^2,
\end{equation}
with $\zeta=0$ if $x'=c$. The last identity uses \eqref{geo:scale}.
For $\zeta\ge Ep$, the distance ratio squared is at most $1-Ep\zeta$.
For $0<\zeta<Ep$ the quadratic term may cancel the linear gain.
We use the test \eqref{e:limitcomparison} in \Cref{rs:contact} to extend the estimate from
$\zeta=Ep$ into this region.

Let $g_{\mathbb S}$ and $\nabla_{\mathbb S}$ denote the round metric
and connection on $S^{n-1}$. Since $\nabla^2_{\mathbb S}\zeta=-\zeta g_{\mathbb S}$,
for smooth $\Psi(t,\zeta)$ and $L=\partial_t^2-\zeta\partial_\zeta$
the trace of the cylinder Hessian on a radial two-plane with unit
angular direction $V$ equals
\begin{equation}\label{geo:radtrace}
 L\Psi+\Psi_{\zeta\zeta}(V\zeta)^2.
\end{equation}
We seek a convex function of $\zeta$ with $L\Psi=0$ that scales
like $p\zeta$ at $\zeta=Ep$ in \eqref{geo:coordinates}.
For $\Psi=e^{kt}\zeta^\alpha$ the two requirements give
\[
 \alpha=k^2,\qquad k-\alpha=-2,\qquad
 (k,\alpha)\in\{(-1,1),(2,4)\}.
\]
These are the linear and quartic tests. For either monomial
$Z=Be^{kt}\zeta^{k^2}$ with $B>0$ and $\zeta>0$, we have $LZ=0$
but $L\log Z=-k^2$. Subtracting a multiple of $\log Z$ gives
a positive contribution to offset the quadratic penalty.
We make the function and its first derivative vanish at the
threshold by setting
\begin{equation}\label{geo:log}
 P(z)=
 \begin{cases}
 0,&z\le8,\\
 z-8-8\log(z/8),&z>8 .
 \end{cases}
\end{equation}

The two-plane in \eqref{e:limitcomparison} contains the gradient
of the test function and need not contain the radial direction.
For the quartic we add a term to control the resulting error.

\begin{lemma}\label[lemma]{geo:test}
\resultbookmark{Lemma}{A scalar test on the cylinder}
For $\zeta>0$, $B>0$ and $k\in\{-1,2\}$ let $C_{-1}=0$ and $C_2>0$. Define
\begin{equation}\label{geo:barrier}
 Z=Be^{kt}\zeta^{k^2},\qquad
 \Psi=P(Z)+C_k E Z^2/\zeta^2 .
\end{equation}
For a sufficiently large absolute $C_2$ and sufficiently small
$\epsilon>0$, $D_c+\Psi$ has no finite interior local maximum where
$Z>8$ and
\begin{equation}\label{geo:testsmall}
 EZ^2/\zeta^2\le\epsilon\quad(k=-1),\qquad
 EZ/\zeta^2\le\epsilon\quad(k=2).
\end{equation}
\end{lemma}

\begin{proof}
On $Z>8$, \eqref{geo:radtrace}--\eqref{geo:barrier} give
\begin{equation}\label{geo:bartrace}
 \Psi_{\zeta\zeta}\ge0,\qquad
 L\Psi=8k^2+2(k^2+1)C_k E Z^2/\zeta^2.
\end{equation}
The plane in \eqref{e:limitcomparison} contains $\nabla f$ for
$f=-\phi+E\Psi$, so we must control its deviation from the radial
direction. For $C_2\epsilon\le1$, \eqref{geo:barrier} and
\eqref{geo:testsmall} give
\begin{equation}\label{geo:barder}
 |\Psi_t|+|\Psi_{tt}|+\zeta(|\Psi_\zeta|+|\Psi_{t\zeta}|)
 \le C Z
\end{equation}
with $C$ independent of $C_2$. Since $\phi'=1+o(1)$ by
\eqref{basic} and \eqref{geo:penalty}, \eqref{geo:testsmall}
gives $|f_t|\ge1/2$. For the orthogonal projection $\Pi$ onto any
two-plane containing $\nabla f$, \eqref{geo:barder} gives
$|(I-\Pi)\partial_t|\le C EZ/\zeta$.
Dropping the nonnegative term $\Psi_{\zeta\zeta}\,d\zeta\otimes d\zeta$
in the angular Hessian yields
\begin{equation}\label{geo:tilt}
 \begin{aligned}
 E^{-1}\tr(\Pi\nabla^2 f)
 &\ge |\Pi\partial_t|^2(\Psi_{tt}-2)
 -(2-|\Pi\partial_t|^2)\zeta\Psi_\zeta
 -2|(I-\Pi)\partial_t|\,|\Psi_{t\zeta}|\\
 &\ge L\Psi-2-C E Z^2/\zeta^2 .
 \end{aligned}
\end{equation}
For $k=-1$ the error in \eqref{geo:tilt} is $O(\epsilon)$ by
\eqref{geo:testsmall}. For $k=2$ choose $C_2$ large so that
the second term in \eqref{geo:bartrace} absorbs the error.
In either case the trace is positive. Since $U+f=E(D_c+\Psi)$
by \eqref{geo:penalty}, \eqref{e:limitcomparison} excludes a finite local maximum.
\end{proof}

\subsubsection{Nearby centers}
For $|x'-x|\le wd^{0.03}$ the quadratic error in
\eqref{geo:coordinates} is $o(E)$. We can therefore test the
largest of the linear projections directly.

\begin{lemma}\label[lemma]{geo:nearlemma}
\resultbookmark{Lemma}{Nearby centers}
Every contact $(t,v)$ at $c\in\mathcal C_x$ satisfies
\begin{equation}\label{geo:time}
 |m(c)|=o(T^2),\qquad T/2\le t\le3T/2,
\end{equation}
and
\begin{equation}\label{geo:near}
 v^T(x'-c)\le Cwe^t
 \qquad(x'\in X,\ |x'-x|\le wd^{0.03}).
\end{equation}
\end{lemma}

\begin{proof}
Write $y=c+Re^tv$. To use the strongest bound from \eqref{rs:inc}
take the largest projection over the centers in \eqref{geo:near},
\begin{equation}\label{geo:Q}
 Q=\max_{x'}p\zeta=\max_{x'}e^{-t}v^T(x'-c)/w\ge0 .
\end{equation}
The sign follows from \eqref{geo:centers}. By \eqref{basic} and
\eqref{geo:coordinates}, $p\lesssim d^{0.13}$ and $Ep^2=o(1)$.
Thus
\begin{equation}\label{geo:linear}
 \log |y-x'|=\log R+t-Ep\zeta+o(E),
\end{equation}
also for $x'=c$. These radii lie in the range of \eqref{rs:inc} by
\eqref{geo:scale}. Applying \eqref{rs:inc} at a maximizing $x'$
and using \eqref{geo:penalty} gives
\begin{equation}\label{geo:drop}
 D_c+Q\le o(T^2)-(t-T)^2 .
\end{equation}
At $y_*$ we have $t=T+O(1)$ by \eqref{geo:peak}.
Using \eqref{rs:inc} and \eqref{geo:linear} with $x'=x$ gives
\[
 D_c+Q\ge D_c+e^{-t}v^T(x-c)/w\ge-o(T^2).
\]
The error $o(T^2)$ in \eqref{geo:drop} can still be much larger
than the constant bound we need for $Q$. We can remove it by
showing that adding $P(Q)$ does not raise the maximum of $D_c$.
Maximize $D_c+P(Q)$. By \eqref{basic}, \eqref{geo:log} and \eqref{geo:Q},
\[
 0\le Q-P(Q)\lesssim1+\log(1+Q)=O(\ell)=o(T^2).
\]
Thus \eqref{geo:drop} places the maximum in the interior.
If $Q>8$ there, fix $x'$ attaining \eqref{geo:Q}. Monotonicity
of $P$ gives a local maximum of $D_c+P(p\zeta)$, contradicting
\Cref{geo:test} with $k=-1$, $B=h$ since $Ep^2=o(1)$.
Hence $Q\le8$ at the maximum, so by \eqref{geo:log},
\[
 \max(D_c+P(Q))=\max D_c=m(c)\ge-o(T^2).
\]
Now \eqref{geo:drop} gives \eqref{geo:time}. At contacts,
\eqref{geo:marks} gives $P(Q)\le4$, hence $Q\lesssim1$ by
\eqref{geo:log}. This proves \eqref{geo:near} by \eqref{geo:Q}.
\end{proof}

\subsubsection{All centers}
The quartic test in \eqref{geo:barrier} lowers the power of the
displacement in the quadratic error of \eqref{geo:coordinates} to $3/2$.

\begin{lemma}\label[lemma]{geo:projlemma}
\resultbookmark{Lemma}{Projection bound}
Let $(t,v)$ be a contact at $c\in\mathcal C_x$. For $x'\in X$
and $\rho=|x'-x|/w$,
\begin{equation}\label{geo:proj}
 v^T\frac{x'-x}{w}\le C\bigl(e^t+d^{-0.01}\rho+
 E^{3/4}e^{-t/2}\rho^{3/2}\bigr).
\end{equation}
\end{lemma}

\begin{proof}
For $\rho\le d^{0.03}$ apply \eqref{geo:near} of \Cref{geo:nearlemma} to $x'$ and, by
convexity, to $2c-x$ using \eqref{geo:centers}. Adding proves
\eqref{geo:proj}. For $\rho>d^{0.03}$, \eqref{geo:centers}
and \eqref{geo:coordinates} give
\[
 |c-x|/w\le d^{0.005}\le d^{-0.01}\rho,\qquad h\approx\rho .
\]
Thus it suffices to prove
\begin{equation}\label{geo:far}
 \zeta\lesssim d^{-0.01}+E^{3/4}\sqrt p.
\end{equation}
We may assume $\zeta>0$ and $h\le d^{1.1}$, since otherwise
\eqref{geo:far} follows from \eqref{basic} and \eqref{geo:time}.

At $\zeta=Ep$, \eqref{geo:coordinates} gives
$e^{2t}\zeta^4=E^3h^2p\zeta$. To keep the quartic in
\eqref{geo:barrier} below a small multiple of $p\zeta$ there,
choose $k=2$ and, for a large absolute $K_0$, let
\begin{equation}\label{geo:quartic}
 B=(K_0 E^{3/2}h+d^{-0.02})^{-2},\qquad Z=Be^{2t}\zeta^4.
\end{equation}
The cutoff $d^{-0.02}$ limits $B$ when $h$ is small. With this
choice, a bound $Z\lesssim1$ at contacts gives \eqref{geo:far}
by taking fourth roots. It remains to get this bound from the
two-plane test and the direct comparison on $\zeta=Ep$.
On $0<\zeta\le Ep$ we have
\begin{equation}\label{geo:quarticbound}
 \frac{Z}{p\zeta}\le\frac{EZ}{\zeta^2}
 \le BE^3h^2\le K_0^{-2}.
\end{equation}
Where also $Z\ge8$ we have $t\ge-0.02\ell$ by \eqref{geo:quartic}
and $Ep^2\ge8$ by \eqref{geo:quarticbound}, hence $t<1.1\ell$.
This compact region misses both time endpoints. By \Cref{geo:test},
a finite maximum of $D_c+\Psi$ there must lie on $Z=8$ or $\zeta=Ep$.
On $Z=8$, \eqref{geo:barrier} and \eqref{geo:quarticbound} give
$\Psi\le8C_2/K_0^2\le1$.

For $\zeta\ge Ep$ and $Z\ge8$ let $r=Re^t$ and $r'=|c+rv-x'|$.
By \eqref{geo:coordinates},
\[
 (r'/r)^2\le1-Ep\zeta,\qquad
 \log\max(r'/r,1/2)\le-Ep\zeta/2.
\]
By \eqref{geo:scale}, $\max(r',r/2)$ lies in the range of \eqref{rs:inc}.
Applying it at $x'$ and using \eqref{geo:penalty} gives
\begin{equation}\label{geo:face}
 D_c\le o(T^2)-(t-T)^2-\tfrac12p\zeta .
\end{equation}
For $t\le2T$, \eqref{geo:quartic}, $Z\ge8$ and
$h\gtrsim d^{0.03}$ give
\[
 p\zeta\gtrsim hd^{-0.01}e^{-3t/2}
 \gtrsim d^{0.02}e^{-3T},\qquad p\zeta/T^2\to\infty
\]
by \eqref{basic}. For $t>2T$ the penalty is at least $T^2$.
Hence \eqref{geo:face} and \eqref{geo:time} exclude contacts in
this region. On $\zeta=Ep$ they give $D_c+\Psi<m(c)$ since
$\Psi\le2Z\le2p\zeta/K_0^2$ by \eqref{geo:quarticbound}.
The two boundary bounds yield $D_c+\Psi\le m(c)+1$ on
$0<\zeta\le Ep$, $Z\ge8$. Thus at contacts with $\zeta>0$,
either $Z<8$ or $P(Z)\le5$ by \eqref{geo:marks}.
Now \eqref{geo:log}, \eqref{geo:quartic} and \eqref{geo:time} give
\[
 Z\lesssim1,\qquad
 \zeta\lesssim e^{-t/2}(E^{3/4}\sqrt h+d^{-0.01}),
\]
which is \eqref{geo:far} by \eqref{geo:coordinates}.
\end{proof}

\subsubsection{Two transverse directions}
The error allowed in \eqref{geo:marks} lets us penalize alignment
with a first maximizing direction.
\begin{lemma}\label[lemma]{geo:anglelemma}
\resultbookmark{Lemma}{Two transverse directions}
At every $c\in\mathcal C_x$ there are two contacts $(t_i,v_i)$ with
\begin{equation}\label{geo:angle}
 |v_1^Tv_2|\le1/2.
\end{equation}
\end{lemma}

\begin{proof}
Maximize $D_c$ at $(t_1,v_1)$ and $D_c-4|v^Tv_1|$ at $(t_2,v_2)$.
Both pairs satisfy \eqref{geo:marks}, hence are interior by
\eqref{geo:time}. If $|v_1^Tv_2|>1/2$, the test function
$f=-\phi-4E|v^Tv_1|$ is smooth near the second maximum.
At $(t_2,v_2)$ we have $|f_t|=1+o(1)$ and by \eqref{geo:penalty}
\begin{equation}\label{geo:anglehess}
 \nabla^2f=-2E\,dt^2+4E|v_1^Tv_2|g_{\mathbb S}.
\end{equation}
By \eqref{geo:anglehess} the trace on every two-plane is at least
$4E|v_1^Tv_2|-2E>0$, contradicting \eqref{e:limitcomparison}.
\end{proof}

\subsection{Contact directions close to one subspace}

The pair in \Cref{geo:anglelemma} depends on the pole $c$,
which in turn depends on the centers to be compared. We therefore
approximate the directions for \emph{all} poles in \eqref{geo:centers}
at once. First group contacts of comparable radius so that the
coefficients in \eqref{geo:proj} are comparable. For $x\in K$
and $j\in\mathbb Z$ let
\begin{equation}\label{geo:classes}
 \mathcal{D}_j(x)=\{v:(t,v)\text{ is a contact at some }c\in\mathcal C_{wx}
             \text{ for some }t\in[j,j+1)\},\qquad
 \mathcal{D}(x)=\bigcup_j\mathcal{D}_j(x).
\end{equation}
By \eqref{geo:marks} and \eqref{geo:time}, only
$T/2-1\le j\le3T/2$ occur. For each such $j$, apply
\eqref{geo:proj} of \Cref{geo:projlemma} to $wx,wx'\in X$.
This gives \eqref{heat:support} for $\mathcal{D}_j$ with
\begin{equation}\label{geo:ab}
 a=C e^j,\qquad b=C E^{3/4}e^{-j/2},\qquad
 \eta=C d^{-0.01},\qquad ab^2=C^3 E^{3/2}.
\end{equation}

\subsubsection{Two applications of the heat kernel bound}
At each center we need a short list, so we take $H^2=o(\ell)$
in \eqref{heat:count} to bound its length by $d^{o(1)}$. To
compare lists from different centers we can afford a larger count
if we test all directions at one point. We find this point by
averaging twice at a larger width $\sigma$.
By \eqref{heat:def} the combined width is
$\sqrt2\sigma$. Write $r=sH$ for the translation length in
\eqref{heat:params}. For each class in \eqref{geo:classes} choose
\begin{equation}\label{geo:heat-scales}
 \begin{gathered}
 H_*^2=\ell/\sqrt M,\qquad s_*=Ma/H_*,\qquad
 \sigma=e^{100T},\\
 (s,H,r)=(s_*,H_*,Ma)\quad\text{or}\quad
 (\sqrt2\sigma,\sqrt2\sigma,2\sigma^2).
 \end{gathered}
\end{equation}
We need $nr/H^2$ much smaller than $R_0$ and $b^2R_0=o(1)$
in \eqref{heat:params}. At the smaller scale these requirements
compete. Increasing $R_0$ reduces the volume loss but enlarges
the error $b^2R_0$. Since $r=Ma$ there, the product $ab^2$ in
\eqref{geo:ab} is what matters. Take a dyadic multiple $R_0$ of $r$ in
$[M^2da/\ell,2M^2da/\ell]$. This is possible since
$r,a=d^{o(1)}$ by \eqref{basic}, \eqref{geo:time} and
\eqref{geo:ab}--\eqref{geo:heat-scales}. These choices give
\begin{equation}\label{geo:errors}
 \begin{gathered}
 \frac ar\le\frac1M,\qquad
 \eta\log(2R_0)=o(1),\qquad
 b^2R_0\lesssim M^2\frac{dE^{3/2}}{\ell}=\frac1M,\\
 \frac{nr}{R_0H^2}\le
 \begin{cases}
 M^{-1/2},&s=s_*,\\
 \ell/(M^2a),&s=\sqrt2\sigma .
 \end{cases}
 \end{gathered}
\end{equation}
The last line tends to zero since $a\gtrsim e^{T/2}$.
By \eqref{geo:scale} and \eqref{geo:heat-scales},
\[
 \log(|K_r|/|A|)\le\tfrac54\log r\lesssim\log\sigma=o(H_*^2).
\]
Together with \eqref{geo:errors} this verifies \eqref{heat:params}
of \Cref{heat:bad-lemma}. The power $2/3$ in \eqref{basic} comes
from bounding $b^2R_0$ in \eqref{geo:errors}.

For $y\in A$ let $\pi(y)$ be the nearest point of $K$ chosen
as in Section~\ref{sec:counting}. Fix $\varepsilon=1/200$ and
$\delta=\varepsilon^2/16$. By \eqref{heat:bad}, outside a set of
volume $o(|A|)$ in $A$ we have for every class and both scales
in \eqref{geo:heat-scales},
\begin{equation}\label{geo:good}
 P_s\ind_{K_{(1-\delta)r}}(y+rv)\le e^{-c_\delta H^2}
       \qquad(v\in \mathcal{D}_j(\pi(y))) .
\end{equation}
Indeed \eqref{geo:errors} holds along every sequence of classes,
and the sum of exceptional volumes is $O(\ell e^{-c_\delta H_*^2}|A|)=o(|A|)$
by \eqref{geo:time} and \eqref{geo:heat-scales}.

\subsubsection{A finite set of directions at each center}
For \eqref{heat:count} in \Cref{heat:count-lemma} we need $P_{s_*}\ind_A$ bounded below
on most of $A$. We first confine the heat integral to a set
of volume at most $\sigma^{3/2}|A|$. By \eqref{geo:scale} take
$L=\sigma^{6/5}$. For $0<s\le2\sigma$,
\begin{equation}\label{geo:leak}
 \int_{\R^n\setminus K_L}P_s\ind_A\dd z
 \le \bigl(d^{5/4} e^{-(L-1)^2/(16\sigma^2)}
              +4n\sigma^2/(d^2-1)^2\bigr)|A|
 \le d^{-2}|A|.
\end{equation}
On $K_{d^2}\setminus K_L$ use \eqref{heat:dg} and \eqref{geo:scale}.
For $y\in A$ the complement of $K_{d^2}$ is at distance at least
$d^2-1$ from $y$. The second moment of the kernel in \eqref{heat:def}
is $ns^2$, giving the second term in \eqref{geo:leak}.

For each class let
\begin{equation}\label{geo:smallheat}
 m=\sigma^{-5},\qquad F=\{y\in A:P_{s_*}\ind_A(y)<m\}.
\end{equation}
If $|F|>2d^{-2}|A|$,
at least half the integral of $P_{s_*/\sqrt2}\ind_F$ lies in
$K_L$ by \eqref{geo:leak}. Cauchy--Schwarz and \eqref{heat:def} give
\begin{equation}\label{geo:low}
 \tfrac14 |F|^2
 \le |K_L|\|P_{s_*/\sqrt2}\ind_F\|_2^2
 = |K_L|\int_F P_{s_*}\ind_F\dd y
 \le \sigma^{3/2} |A|m|F|.
\end{equation}
Here $s_*<\sigma$ by \eqref{geo:ab}--\eqref{geo:heat-scales}
and $|K_L|\le\sigma^{3/2}|A|$ by \eqref{geo:scale}.
Thus \eqref{geo:smallheat}--\eqref{geo:low} yield
\[
 |F|\le(2d^{-2}+4\sigma^{-7/2})|A|.
\]
Removing these sets for all $O(\ell)$ classes and the exceptions to
\eqref{geo:good} leaves a set $A_0$ of volume $(1-o(1))|A|$.

For each $x\in\pi(A_0)$ take a maximal $\varepsilon$-separated
subset of each $\mathcal{D}_j(x)$ and denote their union by $V(x)$.
Since $e^{-c_\delta H_*^2}<m/2$ by \eqref{geo:heat-scales},
\eqref{geo:good} lets us apply \eqref{heat:count} at any
$y\in A_0$ with $\pi(y)=x$. Summing over classes yields
\begin{equation}\label{geo:few}
 \mathcal{D}(x)\subset\bigcup_{v\in V(x)}\overline B_\varepsilon(v),\qquad
 \# V(x)\lesssim \ell m^{-2} e^{H_*^2/4}=d^{o(1)}.
\end{equation}

\subsubsection{A common subspace}
To apply \eqref{heat:count} to directions from different centers,
we need their translated heat integrals to be small at one point $z$.
For $r=2\sigma^2$ as in \eqref{geo:heat-scales} and $z\in\R^n$ let
\begin{equation}\label{geo:uz}
 U_z=\{y\in A_0:P_\sigma\ind_{K_{(1-\delta)r}}(z+rv)\le m/2
                    \text{ for all } v\in V(\pi(y))\}.
\end{equation}
The sets are measurable since the cells and directions are finite
in number. For $y\in A_0$, if $y\notin U_z$, at least one of
the integrals in \eqref{geo:uz} exceeds $m/2$. Averaging in $z$
by \eqref{heat:def} and using \eqref{geo:good} and \eqref{geo:few} gives
\begin{equation}\label{geo:shared}
 P_\sigma\ind_{\{z:y\notin U_z\}}(y)
 \le \frac2m\sum_{v\in V(\pi(y))}
 P_{\sqrt2\sigma}\ind_{K_{(1-\delta)r}}(y+rv)
 \le \frac{2\# V(\pi(y))}{m}e^{-2c_\delta\sigma^2}=o(1).
\end{equation}
Integrating \eqref{geo:shared} over $A_0$, Fubini and \eqref{geo:leak} give
\begin{equation}\label{geo:fubini}
 \int_{K_L} P_\sigma\ind_{U_z}(z)\dd z\ge(1-o(1))|A|.
\end{equation}

Since $|K_L|\le\sigma^{3/2}|A|$ by \eqref{geo:scale},
\eqref{geo:fubini} gives $z$ with $P_\sigma\ind_{U_z}(z)\ge\tfrac12\sigma^{-3/2}$.
Let $\mathcal U=U_z$ and $\mu(B)=P_\sigma\ind_B(z)$.
As $\mu(A)\ge\mu(\mathcal U)>m$, \eqref{geo:uz} and \eqref{heat:count}
bound any $\varepsilon$-separated subset of $\bigcup_{y\in\mathcal U}V(\pi(y))$
by $4m^{-2}e^{\sigma^2}$ in cardinality. The span of this many
directions could be too large. Instead we record which of them
are needed to approximate each short list. For each $y$, replace
the elements of $V(\pi(y))$ by nearest elements of one maximal
such subset, breaking ties in a fixed order. By \eqref{geo:few}
the number of possible lists is at most
\[
 (1+4m^{-2}e^{\sigma^2})^{d^{o(1)}}=\exp(d^{o(1)}).
\]
Choose a list occurring on a subset $\mathcal V$ of $\mathcal U$
of largest $\mu$-measure, and let $S$ be its span. The two
approximations each cost at most $\varepsilon$. Thus
\begin{equation}\label{geo:space}
 \begin{gathered}
 \mu(\mathcal U)\ge\tfrac12\sigma^{-3/2},\qquad
 \mu(\mathcal V)\ge\exp(-d^{o(1)}),\qquad \dim S\le d^{o(1)},\\
 \dist(v,S)\le2\varepsilon\qquad
 (y\in\mathcal V,\ v\in \mathcal{D}(\pi(y))).
 \end{gathered}
\end{equation}

\Needspace*{3\baselineskip}
\subsection{Two projections on one section}

\begin{proof}[Conclusion of the proof of \Cref{rec}]
By \eqref{geo:space} we control directions on $\mathcal V$,
but need the larger mass of $\mathcal U$. We seek a section
of $\mathcal U$ parallel to $S$ near one point of $\mathcal V$.
Only this one point will supply the two directions. The other
points of the section supply the displacements to be projected.
Let $\Pi$ project orthogonally onto $S$, let $D_0=d^{0.001}$ and
restrict both sets to $|\Pi(y-z)|\le D_0$, obtaining
$\mathcal U_0,\mathcal V_0$. Integrating
$e^{|\Pi(y-z)|^2/(4\sigma^2)}$ against $\mu$ using \eqref{heat:def} gives
\begin{equation}\label{geo:tail}
 \mu\{|\Pi(y-z)|>D_0\}\le 2^{\dim S/2}e^{-D_0^2/(4\sigma^2)}
 =o(\mu(\mathcal V)).
\end{equation}
Let $F$ be the union of affine planes parallel to $S$ at distance
at least $D_0$ from $\mathcal V_0$. By \eqref{heat:sep},
\eqref{geo:space} and \eqref{geo:tail},
\[
 \mu(F)\le e^{-D_0^2/(4\sigma^2)}/\mu(\mathcal V_0)=o(\sigma^{-2}),
 \qquad \mu(\mathcal U_0\setminus F)\ge\tfrac14\sigma^{-3/2}.
\]
Let $\mu_S$ be the centered heat kernel measure on $S$ of width
$\sigma$. Factoring \eqref{heat:def} over $S$ and $S^\perp$ gives
$b\in S^\perp$ such that
\begin{equation}\label{geo:section}
 B=\{a\in S:z+b+a\in\mathcal U_0\},\qquad
 \mu_S(B)\ge\tfrac14\sigma^{-3/2},\qquad
 \dist(z+b+S,\mathcal V_0)<D_0 .
\end{equation}
Fix $y\in\mathcal V_0$ within $D_0$ of this plane. By the
restriction in \eqref{geo:tail}, $|z+b+a-y|\le3D_0$ for $a\in B$.

The bound \eqref{geo:near} is one-sided. To control both signs on
average, place the pole halfway between the reference center and
the mean of the centers on the section. For $a\in B$ write
$y'=z+b+a$ and let
\begin{equation}\label{geo:mean}
 x=w\pi(y),\qquad x_a=w\pi(y'),\qquad
 \langle f\rangle_B=\frac{1}{\mu_S(B)}\int_B f\dd\mu_S,\qquad
 c=\tfrac12(x+\langle x_a\rangle_B).
\end{equation}
By \eqref{geo:scale} and \eqref{geo:section}--\eqref{geo:mean},
\[
 |x_a-x|/w\le |y'-y|+2\le 3D_0+2\le d^{0.005}.
\]
Hence $c\in\mathcal C_x$ by \eqref{geo:centers}. Take the contacts $(t_i,v_i)$ at $c$ from
\eqref{geo:angle}. For either $v=v_i$ let $f(a)=v^T(x_a-x)/w$.
Apply \eqref{geo:near} to $x_a$ and $x$. By \eqref{geo:time}
and \eqref{geo:mean}, with $r_1=C e^{3T/2}$,
\begin{equation}\label{geo:onesided}
 f-\tfrac12\langle f\rangle_B\le r_1,\qquad
 -\tfrac12\langle f\rangle_B\le r_1 .
\end{equation}
Averaging the first inequality in \eqref{geo:onesided} and
using the second gives
\[
 |\langle f\rangle_B|\le2r_1,\qquad f\le2r_1,\qquad
 \langle|f|\rangle_B=2\langle f_+\rangle_B-\langle f\rangle_B\le6r_1.
\]
By \eqref{geo:mean}, $|f-v^T(y'-y)|\le2$. Chebyshev's inequality
for the two directions shows that a subset of $B$ of measure at
least $\mu_S(B)/2$ satisfies
\begin{equation}\label{geo:slabs}
 |v_i^T(z+b+a-y)|\le 32r_1,\qquad i=1,2.
\end{equation}

By \eqref{geo:classes} and \eqref{geo:space}, $|(I-\Pi)v_i|\le
2\varepsilon$. Hence \eqref{geo:angle} gives
\begin{equation}\label{geo:area}
 |\Pi v_1|^2|\Pi v_2|^2-(v_1^T\Pi v_2)^2
 \ge(1-4\varepsilon^2)^2-(1/2+4\varepsilon^2)^2>1/2 .
\end{equation}
Integrate first in the plane spanned by $\Pi v_1,\Pi v_2$.
By \eqref{geo:area} the Jacobian of the two projections on this
plane is bounded below, so the strips in \eqref{geo:slabs} cut out
area $O(r_1^2)$ there. The two-dimensional kernel in \eqref{heat:def}
is bounded by $(2\pi\sigma^2)^{-1}$. Hence \eqref{geo:section},
\eqref{geo:onesided} and $\sigma=e^{100T}$ in \eqref{geo:heat-scales} give
\begin{equation}\label{geo:contradiction}
 \tfrac18\sigma^{-3/2}\le\tfrac12\mu_S(B)
 \lesssim r_1^2/\sigma^2\lesssim\sigma^{-1.97}.
\end{equation}
Since $\sigma\to\infty$, \eqref{geo:contradiction} is impossible. This proves \eqref{rs:rec}.
\end{proof}

\Needspace*{3\baselineskip}
\subsection{The global bound}
\begin{proof}[Proof of \Cref{geom:main}]
Take $d=\max(n,d_0)$ with $d_0$ the threshold in \Cref{rec}.
Then $\Phi(d)\lesssim\Phi(n)$ by \eqref{bounds}. In coordinates
centered at an arbitrary point with $g(0)=I$, take
$L=C_{g,V,\delta_0}\Lambda$ as in \eqref{lambda:def} and \eqref{local:split}. To make
the unit ball admissible after rescaling, let $\rho=c_g/L$ with
$B_{d^{12}\rho}$ in the chart and $2d^{12}\rho\le1/L$.
By \eqref{rs:local}--\eqref{rec:inherit} on $B_{d^{12}}$,
\begin{equation}\label{geo:rescale}
 \|A_\rho-I\|_{W^{1,\infty}}\le C_g\rho,\qquad
 \|\widehat B_\rho\|_{n/2}+\kappa_{\widehat B_\rho}(2d^{12})
 \le C_g(\rho L)^2+\delta_0 .
\end{equation}
Choose $\delta_0,c_g$ small enough in \eqref{geo:rescale} for
\eqref{rs:adm}. The metric comparison and \eqref{cap:def} give
\begin{equation}\label{geo:metric}
 B_g(x,t/C_g)\subset B_t(x)\subset B_g(x,C_gt),\qquad
 N(0,\rho)\le\lceil\log_2(2C_g^2)\rceil\mathcal N(u)<\infty,
\end{equation}
using \eqref{rec:indices} and \Cref{lin:main}.

For $0<\delta<\rho/2$ take a maximal $2\delta$-separated set
$Y\subset Z_u\cap B_{\rho/2}$. Its $\delta$-balls are disjoint
in $(Z_u)_\delta\cap B_\rho$. By \eqref{defF}, \eqref{rs:rec} and \eqref{geo:metric},
\[
 \#Y\,\delta^{n-1}
 \le |B_1|^{-1}\rho^{n-1}\mathfrak m_\delta(0,\rho)
 \lesssim_g \rho^{n-1}(1+\mathcal N(u))^{C\Phi(n)}.
\]
The closed $2\delta$-balls cover $Z_u\cap B_{\rho/2}$.
Letting $\delta\downarrow0$ yields
\begin{equation}\label{geo:hausdorff}
 \HH_g^{n-1}(Z_u\cap B_{\rho/2})
 \le C_g\rho^{n-1}(1+\mathcal N(u))^{C\Phi(n)}.
\end{equation}
Cover $\Man$ by $O_g(\rho^{-n})$ such balls. Summing
\eqref{geo:hausdorff} and using $\rho^{-1}\lesssim_{g,V}\Lambda$
proves \eqref{geom:bound}.
\end{proof}

\section{Proof of Proposition~\ref*{tr:main}. From local oscillation to one metric}\label{proof:transfer}

Use $n=d-1$ and \eqref{tr:operator}--\eqref{tr:mass}.
To obtain one metric for arbitrarily large frequencies, we prove
density at each frequency threshold and apply Baire's theorem.
For openness we will also need the zero set to be regular and the
eigenvalue to be simple, so that the area bound survives small
changes in the coefficients.
Fix a smooth pair $(a,\rho)$ as in \Cref{tr:main}, equal to $(1,1)$
on $t<b$ for some $2/3<b<3/4$. We approximate it in $C^m$ for
any fixed integer $m\ge1$, taking $k\to\infty$ through the values
in \eqref{tr:operator} admitting \eqref{tr:collarh}--\eqref{tr:mass}.
The order $M$ of the local expansion will depend on $m$. In bounds
by $k^C$, the exponent $C$ is independent of $M$ but the threshold
for $k$ may depend on $M$. Unless indicated otherwise, $D^j$ denotes
differentiation in fixed charts on $S^n$.

\subsection{Local solutions}
To correct the equation at zeros of a real linear combination,
we must keep its value and differential from vanishing together.
Inspired by \cite[Proposition~4.3]{power}, we construct a vector of local
solutions whose normalization has injective differential. The phase
controls one direction and the component ratios control the others.

\begin{lemma}\label[lemma]{tr:packets}
\resultbookmark{Lemma}{Local solutions}
For each $z$ with $t(z)\ge2/3$ there is a smooth map
$W_z:S^n\to\mathbb C^n$ supported in $B_g(z,2r_zK_z^{-2/5})$ with
$|W_z(z)|\gtrsim e^{kh(z)}$ and
\begin{equation}\label{tr:errors}
 \begin{aligned}
 |D^jW_z|&\le k^Ce^{kh} &&(0\le j\le m+2),\\
 |D^j(\mathcal L+k^2)W_z|&\le k^{C-M/10}e^{kh} &&(0\le j\le m+1).
 \end{aligned}
\end{equation}
Where $W_z\ne0$, the map $\Psi=W_z/|W_z|$ satisfies
\begin{equation}\label{tr:immersion}
 |D\Psi\,\xi|\gtrsim|\xi|\quad(\xi\in\R^n),\qquad
 |D\Psi|\gtrsim kQ_z .
\end{equation}
\end{lemma}

\begin{proof}
In the coordinates $y$ of \eqref{tr:scales} write $K=K_z$ and
rotate so that $v=e_n$ in \eqref{tr:matrix}. Let $p=\nabla H_z(0)$,
$q=p+iv$ and write primes for the first $n-1$ coordinates.
To localize the plane wave in \eqref{tr:plane} we add a quadratic
term to its phase. Its Hessian must annihilate $q$ to cancel the
linear error in the equation. Since $p_n=0$, we have $q=(p',i)$.
The linear forms $y'+ip'y_n$ vanish on $q$, so a sum of their
squares has the required Hessian. Take
\begin{equation}\label{tr:phase}
 Z(y)=y'+ip'y_n,\qquad
 \phi(y)=q^Ty-\tfrac L2 Z(y)^TZ(y).
\end{equation}
The products are complex bilinear. By \eqref{tr:scales},
\eqref{tr:matrix} and \eqref{tr:phase}, $q^Tq=-Q_z^{-2}$ and
$Z(q)=0$, hence $D^2\phi\,q=0$. Since
\[
 D^2\Real\phi=L((1+|p|^2)vv^T-I)\le L(2vv^T-I),
\]
\eqref{tr:scalecond}--\eqref{tr:matrix} give
\begin{equation}\label{tr:gap}
 \Real\phi(y)\le H_z(y)-c'|y|^2\qquad(|y|\le c_0).
\end{equation}

In these normal coordinates the pullback $\mathcal L_z$ of
$r_z^2\mathcal L$ has principal matrix $I+O(|y|^2)$ by
\eqref{tr:operator}. Summing over $1\le i,j\le n$ and writing
$\phi_i=\partial_{y_i}\phi$, we have by \eqref{tr:phase}
\begin{equation}\label{tr:eikonal}
 \mathcal L_z=g_z^{ij}\partial_{ij}+b_z^i\partial_i,\qquad
 g_z^{ij}\phi_i\phi_j+Q_z^{-2}=O(|y|^2).
\end{equation}
To cut off the wave at radius $s$ we need $Ks^2\to\infty$
in \eqref{tr:gap}. Varying the amplitude on this scale gives
a transport term of size $K/s$, which must dominate the error
$O(K^2s^2)$ in \eqref{tr:eikonal}. Thus we also need $Ks^3\to0$.
Take $s=K^{-2/5}$ and $\epsilon=K^{-1/5}$, so $Ks^2=1/\epsilon$
and $Ks^3=\epsilon$.
Set $y=\epsilon^2Y$ and let $\partial_Y$ be the column of $Y$
derivatives. Evaluating coefficients at $\epsilon^2Y$ gives
\begin{equation}\label{tr:conjugate}
\begin{aligned}
 \frac{\epsilon^2}{2K}e^{-K\phi}(\mathcal L_z+K^2Q_z^{-2})e^{K\phi}
 &=g_z^{ij}\phi_i\partial_{Y_j}
 +\frac{g_z^{ij}\phi_i\phi_j+Q_z^{-2}}{2\epsilon^3}
 +\frac{\epsilon^2}{2}\mathcal L_z\phi\\
 &\quad+\frac{\epsilon^3}{2}g_z^{ij}\partial_{Y_iY_j}
 +\frac{\epsilon^5}{2}b_z^i\partial_{Y_i}
 =q^T\partial_Y+O(\epsilon).
\end{aligned}
\end{equation}
The coefficients in \eqref{tr:eikonal} have bounded derivatives
of every fixed order. Taylor expansion at $y=0$ with $z,r_z,Q_z$
fixed gives polynomial coefficients in $Y$ through order $M$ in
$\epsilon$, with remainder $O(\epsilon^{M+1})$ in $C^{m+1}(B_2)$.

The same linear forms serve a second purpose. Since $\Real Z(Y)=Y'$
and $Z(q)=0$, they recover the first $n-1$ coordinates from the
component ratios while solving the leading transport equation. Take
\begin{equation}\label{tr:amplitude}
 A(Y)=\sum_{l=0}^M\epsilon^l A_l(Y),\qquad
 A_0(Y)=(1,Z(Y)),\qquad q^T\partial_Y A_0=0
\end{equation}
by \eqref{tr:phase}. For $1\le l\le M$ let $-F_l$ be the coefficient
of $\epsilon^l$ in \eqref{tr:conjugate} applied to
$\sum_{j<l}\epsilon^j A_j$. To cancel it, integrate the polynomial
$F_l$ along $q$ from the hyperplane $Y_n=0$. Set
\begin{equation}\label{tr:transport}
 A_l(Y)=\int_0^{Y_n/i}F_l(Y-sq)\dd s,\qquad q^T\partial_Y A_l=F_l .
\end{equation}
Indeed $q_n=i$, so the endpoint $Y-(Y_n/i)q$ of the
polynomial primitive stays fixed along $q$. For a nonnegative smooth cutoff $\chi$ supported in
$B_2$ and equal to one on $B_1$, let
\begin{equation}\label{tr:local}
 W_z=e^{kh(z)+K\phi(y)}A(Y)\chi(Y).
\end{equation}
By \eqref{tr:amplitude}--\eqref{tr:transport}, applying
\eqref{tr:conjugate} to $A$ gives $O(\epsilon^{M+1})$ in $C^{m+1}(B_2)$.
On $\supp d\chi$, $|Y|\ge1$, so \eqref{tr:gap} gives
\[
 K(H_z-\Real\phi)\ge cK|y|^2\ge cK\epsilon^4=c/\epsilon .
\]
Each original derivative costs at most $CK/r_z$.
Thus \eqref{tr:scales}, \eqref{tr:conjugate} and \eqref{tr:local} give
\begin{equation}\label{tr:remainder}
 |D^j(\mathcal L+k^2)W_z|
 \lesssim_{M,m}\frac{K}{r_z^2\epsilon^2}
 \Big(\frac K{r_z}\Big)^j(\epsilon^{M+1}+e^{-c/\epsilon})e^{kh}
 \quad (0\le j\le m+1).
\end{equation}
Since $r_z^{-1}\le k^C$ and $\sqrt k\lesssim K\lesssim k$
by \eqref{tr:scalecond}--\eqref{tr:localfreq}, \eqref{tr:local} and \eqref{tr:remainder}
give \eqref{tr:errors}.

By \eqref{tr:amplitude}--\eqref{tr:transport}, $A=A_0+O_{C^{m+2}}(\epsilon)$.
This gives the value bound at $z$. Write $\Psi=(\Psi_0,\Psi_\perp)$
with first component $\Psi_0$.
Where $\chi>0$ we have $|\Psi_0|\gtrsim1$.
The linear part of $K\Imag\phi$ is $\epsilon^{-3}Y_n$. Thus
multiplying a local argument of $\Psi_0$ by $\epsilon^3$ recovers
the remaining coordinate to leading order. By \eqref{tr:phase}
and \eqref{tr:local},
\begin{equation}\label{tr:ratios}
 D_Y\left(\Real\frac{\Psi_\perp}{\Psi_0},
                 \epsilon^3\arg\Psi_0\right)=I+O(\epsilon).
\end{equation}
Indeed, by \eqref{tr:phase} and \eqref{tr:amplitude},
\[
 \Psi_\perp/\Psi_0=Z(Y)+O_{C^1}(\epsilon),\qquad
 \epsilon^3d_Y\arg\Psi_0=\epsilon^3K\,d_Y\Imag\phi+O(\epsilon^4)
 =\dd Y_n+O(\epsilon^2).
\]
The chain rule in \eqref{tr:ratios} gives $|D_Y\Psi\,\xi|\gtrsim|\xi|$
and its last row gives $|D_Y\Psi|\gtrsim\epsilon^{-3}$.
Rescaling by $(r_z\epsilon^2)^{-1}$ gives \eqref{tr:immersion}
since $\epsilon^{-5}/r_z=kQ_z$ by \eqref{tr:scales}.
\end{proof}

\subsection{A real linear combination with a large regular zero set}
With $t$ as in \eqref{tr:collar}, let $\omega=X_1+iX_2$ on $t<b$. The vector
\begin{equation}\label{tr:round}
 W_*=\omega^{N-1}(\omega,X_3,\ldots,X_{n+1}),\qquad
 h_*=k^{-1}\log |W_*|=\frac{N-1}{2k}\log(1-t)
\end{equation}
consists of degree $N$ spherical harmonics, since the polynomials
are homogeneous and harmonic. For $\xi\in T_XS^n$, differentiating
its normalization gives
\begin{equation}\label{tr:rounddiff}
 |d(W_*/|W_*|)[\xi]|^2=|\xi|_0^2+
 ((N-1)^2+2(N-1)|\omega|^2)|d\arg\omega[\xi]|^2 .
\end{equation}
We need $|W_*|$ to dominate $e^{kh}$ on the collar and to be
exponentially smaller where we cut it off. Choose $2/3<t_c<t_+<b$
and add a constant to $h$ and its supports so that $h=h_*$ at $t_c$.
By \eqref{tr:collarh} and \eqref{tr:round}, $(h-h_*)'\ge c>0$
on $t\le b$ for large $N$. Thus
\begin{equation}\label{tr:overlap}
 h_*\ge h\quad(t\le t_c),\qquad h_*\le h-c'\quad(t_+\le t\le b).
\end{equation}

We need one component of size $\gtrsim e^{kh}$ at each point.
By \eqref{tr:errors} and $\operatorname{Lip}(h)\le k^C$,
$\operatorname{Lip}(e^{-kh}W_z)\le k^C$ independently of $M$.
Choose $l>C+1$ and take a maximal $k^{-l}$-separated set of centers
in $\{t\ge t_c\}$. For each point there, \Cref{tr:packets} gives
$|W_z|\gtrsim e^{kh}$ at the nearest center and hence at the point.

Choose a smooth cutoff $\beta(t)\ge0$ equal to one on $t\le t_+$
and zero on $t\ge b$. Collect the real and imaginary parts of
$\beta W_*$ and the selected $W_z$ into $W\in\R^{N_W}$ with
$N_W\lesssim k^{ln}$. Then
\begin{equation}\label{tr:envelope}
 \begin{gathered}
 |W|\gtrsim e^{kh},\qquad |D^jW|\le k^C|W|\quad(0\le j\le m+2),\\
 |D^j(\mathcal L+k^2)W|\le k^{C-M/10}|W|\quad(0\le j\le m+1).
 \end{gathered}
\end{equation}
Indeed \eqref{tr:overlap} gives the lower bound also on $t\le t_c$.
By \eqref{tr:round}, $|D^jW_*|\lesssim_j k^j|W_*|$ on $t\le b$.
On $\supp d\beta$, \eqref{tr:overlap} gives
$|W_*|\le e^{-c'k}e^{kh}$, so \eqref{tr:errors} gives the two
derivative bounds. Only $W_*$ occurs on $t\le2/3$ for large $k$
by \eqref{tr:scalecond} and the support condition in \Cref{tr:packets}.

Normalization preserves the derivative bounds from below.
Let $\Xi=W/|W|$ and index the real blocks $W_j$ by the centers
and the collar. For $W_j\ne0$ let $\Psi_j=W_j/|W_j|$.
Differentiating $(|W_j|/|W|)\Psi_j$ and using $\Psi_j^TD\Psi_j=0$ gives
\begin{equation}\label{tr:blocks}
 (D\Xi)^TD\Xi\ge\sum_{W_j\ne0}\frac{|W_j|^2}{|W|^2}(D\Psi_j)^TD\Psi_j
 \gtrsim I,\qquad |D\Xi(x)|\gtrsim k r_x^{\delta-1}\quad(x\in\Omega).
\end{equation}
The matrix bound follows from \eqref{tr:immersion} and
\eqref{tr:rounddiff}. For $x\in\Omega$ only centers $z\in\Omega'$
with $|x-z|=o(r_z)$ contribute. Then $r_z\approx r_x$ by
\eqref{tr:mass}, so taking traces gives the second estimate by
\eqref{tr:scalecond} and \eqref{tr:immersion}.

\begin{lemma}\label[lemma]{tr:real}
\resultbookmark{Lemma}{A regular zero set}
For some unit $w\in\R^{N_W}$ the function $u=w^TW$ satisfies
\begin{equation}\label{tr:realbounds}
 U=(u^2+|du|_0^2)^{1/2}\ge k^{-C}|W|,\qquad
 \HH_{g_0}^{n-1}(Z_u)\gtrsim k^{1+2\gamma}.
\end{equation}
\end{lemma}

\begin{proof}
Since $|W|>0$, the zeros of $w^TW$ are the points where $\Xi$
meets $w^\perp$. We first count these crossings on average, then
exclude the $w$ for which the value and differential can be small
simultaneously. By \eqref{tr:mass} and \eqref{tr:blocks}, some
coordinate $i$ satisfies
\begin{equation}\label{tr:direction}
 \int_\Omega|\partial_i\Xi|\dd x\gtrsim k^{1+2\gamma},\qquad
 \Theta=\partial_i\Xi/|\partial_i\Xi|\quad\text{on }\Omega'.
\end{equation}
For $w\in\R^{N_W}$ let $f_w=w^T\Xi$. Its sign jumps by two
across a regular zero. To count these jumps without cancellation,
test $\partial_i\operatorname{sgn}(f_w)$ against a bounded function
with the sign of $\partial_i f_w=|\partial_i\Xi|w^T\Theta$.
Fix $0\le\chi\in C_c^\infty(\Omega')$ equal to one on $\Omega$ and let
\begin{equation}\label{tr:test}
 J(w)=-\int_{\Omega'}\operatorname{sgn}(f_w)
            \partial_i\big(\chi\arctan(w^T\Theta)\big)\dd x .
\end{equation}
If $0$ is a regular value of $f_w$, integration by parts in
\eqref{tr:test} on the two sign regions gives, in chart coordinates,
\begin{equation}\label{tr:area}
 J(w)=2\int_{Z_{f_w}\cap\Omega'}\chi\arctan(w^T\Theta)
       \frac{\partial_i f_w}{|\nabla f_w|}\dd\HH^{n-1}
 \lesssim\HH_{g_0}^{n-1}(Z_{f_w}).
\end{equation}
Average over $w$ using the Gaussian measures
\begin{equation}\label{tr:gauss}
 \dd\gamma_j(w)=(2\pi)^{-j/2}e^{-|w|^2/2}\dd w
 \quad(w\in\R^j),\qquad \int |w|^2\dd\gamma_j=j.
\end{equation}
At fixed $x$, the vectors $\Xi,\Theta$ are orthonormal by
\eqref{tr:direction}. Thus $(s,r)=(w^T\Xi,w^T\Theta)$ has measure
$\gamma_2$. Reflection across $\Xi^\perp$ reverses $s$ and preserves
$r$. The term with $\partial_i\chi$ therefore has mean zero.
In the remaining term only the component of $\partial_i\Theta$
along $\Xi$ contributes. Differentiating $\Xi^T\Theta=0$ gives
$\Xi^T\partial_i\Theta=-|\partial_i\Xi|$ by \eqref{tr:direction}, so
\begin{equation}\label{tr:average}
 \int J(w)\dd\gamma_{N_W}(w)
 =\int_{\R^2}\frac{|s|}{1+r^2}\dd\gamma_2(s,r)
   \int_{\Omega'}\chi|\partial_i\Xi|\dd x\gtrsim k^{1+2\gamma}.
\end{equation}

To correct the equation we need a quantitative lower bound on
$|(f_w,df_w)|$ on $S^n$, with $df_w$ measured in $g_0$.
By \eqref{tr:envelope}--\eqref{tr:blocks} and \eqref{tr:direction},
\begin{equation}\label{tr:moment}
 \|\Xi\|_{C^2}+\|\Theta\|_{C^1}\le k^C,\qquad
 \int J^2\dd\gamma_{N_W}\lesssim k^C(1+N_W)\le k^{C'}
\end{equation}
using \eqref{tr:test} and \eqref{tr:gauss}.
In a round orthonormal frame at a point, the rows of
$w\mapsto(f_w,df_w)$ have Gram matrix
$\operatorname{diag}(1,(d\Xi)^Td\Xi)\gtrsim I$ by \eqref{tr:blocks}.
Thus the density of this $(n+1)$-tuple is bounded, giving
\[
 \gamma_{N_W}\{w:|(f_w,df_w)(x)|<2\epsilon\}
 \lesssim\epsilon^{n+1}\qquad(0<\epsilon<1).
\]
For $|w|\le k^{C_0}$ the pair has Lipschitz constant at most $k^{C_1}$
in fixed charts by \eqref{tr:moment}, with $C_1$ depending on $C_0$.
A net of mesh $\epsilon k^{-C_1}$ costs $O(k^{nC_1}\epsilon^{-n})$
points, leaving one power of $\epsilon$. Hence
\begin{equation}\label{tr:small}
 \gamma_{N_W}\big\{|w|>k^{C_0}\ \text{or}\ \inf_{S^n}|(f_w,df_w)|<\epsilon\big\}
 \lesssim N_W k^{-2C_0}+k^{nC_1}\epsilon .
\end{equation}
Choose $C_0$ large, then $\epsilon=k^{-H}$ with $H$ large,
both independently of $M$.
By \eqref{tr:moment} and Cauchy--Schwarz the set in \eqref{tr:small} contributes $o(1)$
to \eqref{tr:average}. For some remaining $w$, $J(w)\gtrsim k^{1+2\gamma}$.
For $u=w^TW=|W|f_w$, \eqref{tr:area} gives the area bound.
By \eqref{tr:envelope} and the choice in \eqref{tr:small},
\[
 k^{-H}\le |f_w|+|df_w|_0
 \le (1+\|d\log |W|\|_\infty)(|u|+|du|_0)/|W|
 \le k^C U/|W| .
\]
Dividing $w$ by $|w|\le k^{C_0}$ preserves the zeros and only
changes the exponent $C$ in \eqref{tr:realbounds}.
\end{proof}

\Needspace*{3\baselineskip}
\subsection{Correction and simplicity}
\begin{lemma}\label[lemma]{tr:correction}
\resultbookmark{Lemma}{Correction and simplicity}
For $M$ sufficiently large there are smooth positive pairs equal
to $(1,1)$ on $t\le2/3$ and converging to $(a,\rho)$ in $C^m$ for
which $u$ in \Cref{tr:real} is an eigenfunction of $-\mathcal L$
with simple eigenvalue $k^2$.
\end{lemma}

\begin{proof}
Write $R=\rho(\mathcal L+k^2)u$ for the residual in \eqref{tr:operator}.
For a smooth function $F$, changing $a$ by $-uF$ adds
$-F|du|_0^2-u\Div_0(F\nabla_0u)$ to $R$.
The second term is a multiple of $u$, so we can cancel it by
changing $\rho$. To obtain the remaining term $-Fu^2$ as well,
use the scalar case of \cite[(5.18)]{power}. Set $F=R/U^2$,
well defined even at zeros by \eqref{tr:realbounds}, and let
\begin{equation}\label{tr:coeff}
 a_0=a-uF,\qquad k^2(\rho_0-\rho)=\Div_0(F\nabla_0u)-uF.
\end{equation}
The terms containing $\Div_0(F\nabla_0u)$ cancel, giving
\[
 \Div_0(a_0\nabla_0u)+k^2\rho_0u=R-F(|du|_0^2+u^2)=0.
\]
By \eqref{tr:round}, $R=0$ on $t\le2/3$. By \eqref{tr:envelope}
and \eqref{tr:realbounds},
\begin{equation}\label{tr:quotient}
 \|(Fu,F\,du)\|_{C^{m+1}}\le k^{C-M/10}.
\end{equation}
Indeed, $(Fu,F\,du)$ is homogeneous of degree zero in $(R,u,du)$.
Before differentiating at $x$, divide all three by $U(x)$.
The denominator at $x$ is one and every term contains a normalized
derivative of $R$. Thus \eqref{tr:coeff}--\eqref{tr:quotient}
give $C^m$ convergence for $M>10(C+1)$.

To make $k^2$ simple, choose a ball $B\Subset\{t>2/3,\ u\ne0\}$
and a nonzero $0\le\chi\in C_c^\infty(B)$. For $\tau\ge0$ set
\begin{equation}\label{tr:simple}
 a_\tau=a_0+\tau\chi,\qquad
 k^2(\rho_\tau-\rho_0)=-\tau\,\Div_0(\chi\nabla_0u)/u
\end{equation}
with the quotient extended by zero outside $B$. This preserves the
equation for $u$ but increases the quadratic form on other
eigenfunctions. For $v\in H^1(S^n)$ let
\begin{equation}\label{tr:formdef}
 \mathcal Q_\tau(v)=\int_{S^n}(a_\tau|dv|_0^2-k^2\rho_\tau v^2)\dd V_0 .
\end{equation}
Substituting \eqref{tr:simple} into \eqref{tr:formdef} and integrating
by parts gives
\begin{equation}\label{tr:form}
 \mathcal Q_\tau(v)-\mathcal Q_0(v)
 =\tau\int_B\chi u^2|d(v/u)|_0^2\dd V_0 .
\end{equation}
If $v$ lies in the kernel of the operator of $\mathcal Q_0$
and the integral vanishes, $v=cu$ on a ball where $\chi>0$.
Since $v-cu$ solves the same smooth elliptic equation on the connected
sphere, unique continuation \cite[Theorem~17.2.6]{Hormander} gives
$v=cu$ everywhere. For small $\tau>0$,
$\mathcal Q_\tau$ stays negative definite on the negative spectral
subspace of $\mathcal Q_0$. On its orthogonal complement
\eqref{tr:form} gives nonnegativity with equality only on $\R u$.
Min--max gives simplicity. Take $\tau$ so small that the changes
in \eqref{tr:simple} are below $1/k$ in $C^m$.
\end{proof}

\begin{proof}[Proof of \Cref{tr:main}]
The admissible pairs in \eqref{tr:operator} form an open subset
of the closed affine space of smooth pairs equal to $(1,1)$ on
$t\le2/3$. Hence they form a Baire space. Pairs constant on a
larger collar are dense by cutting off $a-1,\rho-1$ near $t=2/3$,
where both vanish to infinite order.

For each integer $j\ge1$ consider pairs for which $-\mathcal L$
has a simple eigenvalue $\lambda^2$ with $\lambda>j$ and a real
eigenfunction $u$ satisfying
\begin{equation}\label{tr:open}
 du\ne0\quad\text{on }Z_u,\qquad
 \HH_{g_0}^{n-1}(Z_u)>\lambda^{1+\gamma}.
\end{equation}
This set is open. Under smooth convergence of the coefficients,
min--max preserves the gap at a simple eigenvalue and elliptic
estimates give $C^1$ convergence of normalized eigenfunctions up to
sign. The implicit function theorem then gives $C^1$ convergence
of the compact regular zero sets and hence convergence of their areas.
It is dense by \Cref{tr:correction} and \eqref{tr:realbounds},
since $m$ was arbitrary and $k^{1+2\gamma}/k^{1+\gamma}\to\infty$.

Choose a pair in the intersection and take $G$ from \eqref{tr:lift}.
By \eqref{tr:liftid} each eigenfunction in
\eqref{tr:open} lifts to an eigenfunction on $S^n\times S^1$
of the same frequency. By \eqref{tr:open},
\[
 \HH_G^n(Z_u\times S^1)\approx_G\HH_{g_0}^{n-1}(Z_u)>\lambda^{1+\gamma}.
\]
This gives \eqref{tr:conclusion}.
\end{proof}

\section{Proof of Proposition~\ref*{p:height}. Construction of the heights}\label{proof:height}

\subsection{The scales and the coverings}
For $0<\delta<1$ the distance $s$ to a Euclidean plane of codimension
two gives a model for \eqref{tr:matrix}. At $s>0$ complete $e=\nabla s$
to an orthonormal basis $e,v$ of the normal plane. Then
\begin{equation}\label{ht:model}
 \nabla(s^\delta/\delta)=s^{\delta-1}e,\qquad
 s^{2-\delta}D^2(s^\delta/\delta)=vv^T-(1-\delta)ee^T .
\end{equation}
The positive curvature exceeds the magnitude of the negative
one by $\delta$ in these units. For $l>0$ the tube $\{s<l\}$ in
a bounded set has volume $O(l^2)$, too small for \eqref{tr:mass}.
To keep the radius small on a larger set, we use coverings by balls that leave most of the volume
uncovered when the radii decrease slightly. Two orthogonal coordinate subspaces provide the two normals in
\eqref{ht:model}.

With $n=d-1$, reserve $X_1,X_2$ for \eqref{tr:collar}--\eqref{tr:collarh}.
To balance shell thickness and curvature, let $C_*$ be a large
absolute constant and choose
\begin{equation}\label{ht:dimension}
 m=\lfloor(d-3)/2\rfloor,\qquad R=m/\log m,\qquad
 \mu=R^{-2/3},\qquad \delta=C_*\mu\le1/4 .
\end{equation}
For $d$ large
in terms of $C_*$ split $X_3,\ldots,X_{2m+2}$ into two blocks
$x=(x_1,x_2)\in(\R^m)^2$. The estimates are independent of the
number of scales.

\begin{lemma}\label[lemma]{ht:cover}
\resultbookmark{Lemma}{A periodic covering}
There is an $8R$-periodic set in $\R^m$, finite per cell, whose
balls of radius $R$ cover $\R^m$ and whose balls of radius $R-8$
cover at most $1/100$ of each cell.
\end{lemma}

\begin{proof}
Shrinking a ball from radius $R$ to $R-8$ multiplies its volume
by at most $m^{-8}$. We can therefore afford a covering whose
total ball volume is $O(m^2)$ times the cell volume.
On the torus of side $8R$ take a net of mesh $R/(2m)$ and size
$e^{O(m\log m)}$. Let $\omega_m$ be the unit ball volume in $\R^m$. Averaging in the
center gives a ball of radius $R(1-1/m)$ containing at least the
fraction $\omega_m(1-1/m)^m/8^m$ of the remaining net points.
After $\lceil m^2 8^m/\omega_m\rceil$ steps at most
$e^{O(m\log m)-cm^2}<1$ points remain. Enlarging the balls to
radius $R$ covers the torus. At radius $R-8$ the covered fraction
is at most $2m^2(1-8/R)^m\le2m^{-6}$ by \eqref{ht:dimension}.
\end{proof}

We need thin shells at each of $J$ scales, with $J\ge1$ an integer.
For $1\le l\le J$ let
\begin{equation}\label{ht:levels}
 t_l=2^{1-l},\qquad R_l=(R-8)\mu t_l .
\end{equation}
For $i=1,2$ let $\mathcal C_{il}$ be an arbitrary translate of the
centers in \Cref{ht:cover} dilated by $\mu t_l$. We measure penetration
into the smaller balls by a quadratic function with unit gradient on
the boundary. For $q=(q_1,q_2)\in(\R^m)^2$ and $c\in\mathcal C_{il}$ let
\begin{equation}\label{ht:balls}
 W_{ilc}(q)=\frac{R_l^2-|q_i-c|^2}{2R_l},\qquad
 n_{ilc}(q)=\nabla_{q_i}W_{ilc}(q)=\frac{c-q_i}{R_l}.
\end{equation}

\subsection{A variational formula for the radius}
We want the radius to be small outside all the smaller balls.
Distance to their common exterior suggests a formula in which
each choice of weights gives a lower bound. Varying the weights
smoothly from a maximizing choice will give a lower support.

Here $x$ and $q$ range over $(\R^m)^2$. For affine $W$ with
$|\nabla W|=1$, the squared distance to
$\{W\le0\}$ is
\[
 W(x)_+^2=\max_{b\ge0}\min_q\{|x-q|^2+2b W(q)\}.
\]
Indeed, the inner minimum is $2bW(x)-b^2$, so the maximizing
weight is the distance itself.
We replace the single half-space constraint by all the ball
constraints $W_{ilc}(q)\le0$. To vary the two normals together,
assign weights
$\beta=(\beta_{ilc})\ge0$ of finite support to the balls in
\eqref{ht:balls}. Sums over $i,l,c$ use the ranges just given.
Write $b_{il}$ for the weight in one block at one level and $S_l$
for the total at level $l$ and finer levels. The total weight
with a lower cutoff gives a length $T$. We also record the loss
of convexity $\kappa_i$ in each block. Thus
\begin{equation}\label{ht:weights}
 b_{il}=\sum_c\beta_{ilc},\quad
 S_l=\sum_i\sum_{p=l}^J b_{ip},\quad T=t_J+S_1,\quad
 \kappa_i=\sum_l b_{il}/R_l,\quad \kappa=\kappa_1+\kappa_2.
\end{equation}
By \eqref{ht:balls}--\eqref{ht:weights},
\[
 |x-q|^2+2\sum_{i,l,c}\beta_{ilc}W_{ilc}(q)
 =\sum_i(1-\kappa_i)|q_i|^2+\text{affine terms in }q.
\]
To keep both coefficients positive, penalize the cumulative weights.
A quartic penalty controls $\kappa$ and cancels in the radial second
variation. For a large absolute constant $H$ let
\begin{equation}\label{ht:quartic}
 P=H\sum_l S_l^4/R_l^2,\qquad
 \partial_{\beta_{ilc}}P=4H\sum_{p=1}^l S_p^3/R_p^2 .
\end{equation}

At the finest occupied scale this derivative includes every
nonzero summand. For $T\le1$ we need positive weights in both
subspaces at a scale comparable to $T$. Choose $A$ large in terms
of $H$. For $1\le j\le J$ let
\begin{equation}\label{ht:penalty}
 \mathcal P_j(\beta)=P+\mu\bigg(100T^2+(T-t_j)^2+
 \frac{t_j^2}{16}\sum_{i=1}^2 e^{-A b_{ij}/t_j}\bigg).
\end{equation}
The square $(T-t_j)^2$ selects the scale. At $b_{ij}=0$ the
corresponding exponential term has value $\mu t_j^2/16$ and
derivative $-A\mu t_j/16$, favoring $b_{ij}>0$. Fix $H,A$ before
$C_*$ in \eqref{ht:dimension}. Even with positive weights, normals
within a block may cancel. To rule out a vanishing gradient at
small radii we also maximize over a small translation
$w=(w_1,w_2)\in(\R^m)^2$.
For $\kappa\le1/4$ define $F_j$ and the nonnegative radius $r$ by
\begin{equation}\label{ht:radius}
 \begin{aligned}
 F_j(x,\beta)&=t_J^2+\min_q\bigg\{|x-q|^2+
      2\sum_{i,l,c}\beta_{ilc}W_{ilc}(q)\bigg\}-\mathcal P_j(\beta),\\
 r(x)^2&=\sup_{\substack{1\le j\le J,\ |w|\le\mu^2t_j\\
                         \beta\ge0,\ \kappa\le1/4}}
                 F_j(x+w,\beta).
 \end{aligned}
\end{equation}
Taking $\beta=0$ and $j=J$ gives $r^2\ge t_J^2/2$ for large $d$.

For fixed admissible $j,w,\beta$, the minimizer $q$ in
\eqref{ht:radius} is unique since $1-\kappa_i\ge3/4$.
Write $n_{ilc}=n_{ilc}(q)$ as in \eqref{ht:balls}. For any
finitely supported array $\nu=(\nu_1,\nu_2)$ let
\begin{equation}\label{ht:map}
 (\mathsf N\nu)_i=\mathsf N_i\nu_i=\sum_{l,c}\nu_{ilc}n_{ilc}.
\end{equation}
Stationarity in $q$ and differentiation in $x$ give
\begin{equation}\label{ht:normal}
 \zeta=x+w-q=\mathsf N\beta=\tfrac12\nabla_x F_j(x+w,\beta).
\end{equation}

\begin{lemma}\label[lemma]{ht:max}
\resultbookmark{Lemma}{The maximizing scale and weights}
The supremum in \eqref{ht:radius} is attained. At every maximum,
\begin{equation}\label{ht:chosen}
 \kappa\le1/8,\qquad t_j\le2T,\qquad
 T\le1\ \Longrightarrow\ t_j\ge T/3 .
\end{equation}
If $T\le1$, for each $i=1,2$ there is a center at scale $j$
with $\beta_{ijc}\gtrsim_d T$ and $|n_{ijc}(q)|\ge1/2$.
\end{lemma}

\begin{proof}
First restrict to finitely many centers, so the parameter set is compact.
We bound the distance from $x$ to every center with positive weight.
At a maximum, decreasing a positive weight in
\eqref{ht:penalty}--\eqref{ht:radius} gives
\begin{equation}\label{ht:station}
 W_{ilc}(q)\ge\tfrac12\partial_{\beta_{ilc}}\mathcal P_j
 =\tfrac12\partial_{\beta_{ilc}}P+\mu(101T-t_j)
 -\frac{A\mu t_j}{32}\ind_{\{l=j\}}e^{-A b_{ij}/t_j}.
\end{equation}
For each positive weight this gives $W_{ilc}(q)\ge-C_A\mu t_j$.
By \eqref{ht:balls}, \eqref{ht:weights} and \eqref{ht:normal},
\begin{equation}\label{ht:active}
 \begin{aligned}
 |c-q_i|^2&\le R_l^2+C_A\mu t_j R_l,\qquad T\le t_J+R_1/4,\\
 |\zeta|^2&\le S_1\sum_{i,l,c}\beta_{ilc}|n_{ilc}|^2
 \le S_1(S_1+C_A\mu t_j\kappa).
 \end{aligned}
\end{equation}
Hence $|c-x_i|\le C_A(1+R_1)$ independently of the finite collection.
Only finitely many centers meet this bound locally, proving attainment.

For $T\le1$, \eqref{ht:levels} and $T\ge t_J$ give $p$ with
$T/2\le t_p\le T$. We want to compare the penalties at levels
$j$ and $p$ with $\beta$ fixed. The translation allowed at level
$j$ may be too large at level $p$, so we first remove it.
Completing the square in \eqref{ht:radius}
and using \eqref{ht:active} gives
\[
 F_j(x+w,\beta)-F_j(x,\beta)
 =2\zeta^Tw+\sum_i\frac{\kappa_i|w_i|^2}{1-\kappa_i}
 \le C_A\mu^2(T^2+t_j^2).
\]
Since $F_j(x+w,\beta)\ge F_p(x,\beta)$, \eqref{ht:penalty} gives
\[
 (T-t_j)^2\le(T-t_p)^2+t_p^2/8+C_A\mu(T^2+t_j^2)
 \le3T^2/8+C_A\mu(T^2+t_j^2).
\]
This gives the scale bounds in \eqref{ht:chosen} for small $\mu$.
For $T>1$ we have $t_j\le1$.

We next show that the constraint $\kappa\le1/4$ is inactive.
Since $t_j\le2T$ and $R-8\ge A$, \eqref{ht:balls} and
\eqref{ht:station} give $|n_{ilc}|\le2$ and
$\partial_{\beta_{ilc}}P\le2R_l$ at positive weights. If $l_*$ is
the largest occupied index, H\"older's inequality,
\eqref{ht:levels} and \eqref{ht:quartic} give
\begin{equation}\label{ht:rho}
 \kappa^3\le\bigg(\sum_{l\le l_*}\frac{S_l}{R_l}\bigg)^3
 \le\bigg(\sum_{l\le l_*}\frac{S_l^3}{R_l^2}\bigg)
     \bigg(\sum_{l\le l_*} R_l^{-1/2}\bigg)^2\lesssim H^{-1}.
\end{equation}
Taking $H$ large gives $\kappa\le1/8$, also clear if all weights
vanish. Thus \eqref{ht:station} holds with equality at positive
weights and with the reverse inequality at every center.

Suppose $T\le1$. By \eqref{ht:dimension}, \eqref{ht:levels},
\eqref{ht:quartic} and \eqref{ht:chosen},
\begin{equation}\label{ht:ratio}
 \frac{T^2}{R_j^2}\lesssim (R\mu)^{-2}=\mu,\qquad
 \partial_{\beta_{ijc}}P\lesssim H T^3/R_j^2\lesssim H\mu T.
\end{equation}
In each subspace \Cref{ht:cover} gives a center $c$ with $|q_i-c|\le R\mu t_j$,
so $W_{ijc}(q)\ge-9\mu t_j$ by \eqref{ht:balls}.
If $A b_{ij}\le t_j$, the reverse of \eqref{ht:station} and
\eqref{ht:ratio} would imply
\[
 \frac{A\mu t_j}{32e}\le9\mu t_j+C(1+H)\mu T
 \lesssim (1+H)\mu t_j
\]
by \eqref{ht:chosen}, contradicting the choice of $A$.
Thus $b_{ij}>t_j/A$. Only $O_d(1)$ centers
lie within $2R_j$ of $q_i$, so one has $\beta_{ijc}\gtrsim_d T$.
Equality in \eqref{ht:station} gives $|W_{ijc}(q)|\lesssim_A\mu t_j$
there, whence $|n_{ijc}|\ge1/2$ by \eqref{ht:balls}.
\end{proof}

\subsection{Radial and tangential variations}
To recover the two curvatures in \eqref{ht:model}, vary all
weights proportionally to $\beta$ and the two weights selected
in \Cref{ht:max} independently. At a maximum in \eqref{ht:radius}
let $r=r(x)$ and evaluate all weight derivatives at $\beta$. By
\eqref{ht:penalty} the penalty has nonnegative second variation
\begin{equation}\label{ht:second}
 \mathcal A=\tfrac12D_\beta^2\mathcal P_j(\beta)\ge0.
\end{equation}
With the normals fixed at $q$, varying the weights proportionally
moves their weighted sum along $\zeta$ by \eqref{ht:normal}.
When $T\le1$ the two selected weights also allow motion
perpendicular to $\zeta$.
We need a strict radial bound to absorb the mixed term. We claim
\begin{equation}\label{ht:bounds}
 r^2\lesssim T^2,\qquad
 2(r^2-|\zeta|^2)-\mathcal A[\beta,\beta]\gtrsim t_J^2+\mu T^2 .
\end{equation}
If $T\le1$ and $\eta$ is supported on the two entries from
\Cref{ht:max}, then
\begin{equation}\label{ht:tangent}
 \mathcal A[\eta,\eta]\lesssim\mu|\eta|^2,\qquad
 |\mathcal A[\beta,\eta]|\lesssim\mu T|\eta|.
\end{equation}

Multiplying the equalities in \eqref{ht:station} by $2\beta_{ilc}$
and summing in \eqref{ht:radius} gives
\begin{equation}\label{ht:balance}
 r^2=t_J^2+|\zeta|^2+D\mathcal P_j[\beta]-\mathcal P_j .
\end{equation}
Here $|\zeta|\le2S_1$ by \eqref{ht:normal} and the bound on
$|n_{ilc}|$ in the proof of \Cref{ht:max}. By
\eqref{ht:quartic} and \eqref{ht:rho},
\[
 P\le H S_1^2\Big(\sum_l S_l/R_l\Big)^2\lesssim S_1^2 .
\]
Thus \eqref{ht:penalty}
gives the upper bound in \eqref{ht:bounds}.

The quartic terms in \eqref{ht:balance} and \eqref{ht:second}
cancel in the second estimate of \eqref{ht:bounds} since
\[
 2(DP[\beta]-P)-\tfrac12D^2P[\beta,\beta]=2(4-1)P-6P=0.
\]
For the exponentials in \eqref{ht:penalty}, let $\phi(y)=e^{-y}$.
Then for $y\ge0$,
\[
 2(y\phi'-\phi)-\tfrac12y^2\phi''
 =-2(1+y/2)^2e^{-y}\ge-2.
\]
Thus the two exponentials together cost at most $\mu t_j^2/4$.
For a square $(S_1+b)^2$ with $b$ constant, the same combination
of radial derivatives gives $S_1^2-2b^2$. To bound the constant
terms, use \eqref{ht:weights} and \eqref{ht:chosen} to get
\[
 2(t_J-t_j)^2+t_j^2/4\le9T^2\le18(t_J^2+S_1^2).
\]
Thus \eqref{ht:balance} gives
\[
 \begin{aligned}
 2(r^2-|\zeta|^2)-\mathcal A[\beta,\beta]
 &\ge 2t_J^2+\mu\big(101S_1^2-200t_J^2-2(t_J-t_j)^2-t_j^2/4\big)\\
 &\ge t_J^2+80\mu S_1^2 .
 \end{aligned}
\]
For \eqref{ht:tangent}, \eqref{ht:quartic} and \eqref{ht:ratio} give
\[
 \begin{aligned}
 D^2P[\eta,\eta]&\lesssim H|\eta|^2\sum_{l\le j}S_l^2/R_l^2
 \lesssim\mu|\eta|^2,\\
 |D^2P[\beta,\eta]|&=3|DP[\eta]|\lesssim\mu T|\eta|.
 \end{aligned}
\]
By \eqref{ht:penalty} and \eqref{ht:second},
\[
 0\le \mathcal A[\nu,\nu]-\tfrac12 D^2P[\nu,\nu]
 \le C_A\mu\Big(\sum_{i,l,c}|\nu_{ilc}|\Big)^2.
\]
Apply this to $\eta$ and $\beta$ and use Cauchy--Schwarz for
the mixed term to obtain \eqref{ht:tangent}.

\subsection{The gradient and curvature of a lower support}
By \eqref{ht:normal} and \eqref{ht:bounds}, $r$ is $1$-Lipschitz.
Indeed, the maximum in \eqref{ht:radius} is locally over a compact
set of parameters and $r\ge t_J/\sqrt2$, so $r$ is locally Lipschitz.
On each line its derivative where it exists equals that of any
maximizing branch, whose gradient $\zeta/r$ has norm at most one.

\begin{lemma}\label[lemma]{ht:branch}
\resultbookmark{Lemma}{Lower supports of the height}
At each $x$ there is a smooth lower support $U_x\le r^\delta/\delta$
near $x$ with equality at $x$. With $r=r(x)$ it satisfies
\begin{equation}\label{ht:jets}
 |D^pU_x|\lesssim_d r^{\delta-p}\quad\text{on }B_{c_dr}(x),
 \qquad 1\le p\le3 .
\end{equation}
If $r\le c\sqrt\mu$, some unit $v\perp dU_x(x)$ satisfies
\begin{equation}\label{ht:matrix}
 |dU_x(x)|\gtrsim_d r^{\delta-1},\qquad
 r^{2-\delta}D^2U_x(x)\ge
 (1-\delta/4)(2vv^T-I)+(\delta/8)I .
\end{equation}
\end{lemma}

\begin{proof}
A feasible variation of the maximizing weights gives a lower support
by \eqref{ht:radius}. We choose it to reduce the loss from varying
$q$. Fix a maximum and let $y=(y_1,y_2)$ be a displacement.
For a small change $\nu$ supported on the positive weights, use
\eqref{ht:map} to complete the square at the old minimizer $q$. This gives
\begin{equation}\label{ht:square}
\begin{aligned}
 F_j(x+w+y,\beta+\nu)
 &=r^2+2\zeta^Ty+|y|^2
   -\sum_i\frac{|y_i-\mathsf N_i\nu_i|^2}{1-\kappa_i(\beta+\nu)}\\
 &\quad-\big(\mathcal P_j(\beta+\nu)-\mathcal P_j(\beta)
                       -D\mathcal P_j[\nu]\big).
\end{aligned}
\end{equation}
Indeed, the terms in the displacement $u_i$ of $q_i$ are
\[
 (1-\kappa_i(\beta+\nu))|u_i|^2-2u_i^T(y_i-\mathsf N_i\nu_i).
\]
The linear terms in $\nu$ cancel by \eqref{ht:station}.
Thus matching $\mathsf N\nu$ to part of $y$ reduces the sum of
squares, at the cost of the second variation of the penalty.
This is the tradeoff measured by \eqref{ht:bounds} and
\eqref{ht:tangent}.

Assume first $r\le c\sqrt\mu$, so $T\le1$ by \eqref{ht:bounds}.
The two normals in \Cref{ht:max} are orthogonal and have length
at least $1/2$. Their span therefore contains a unit vector
perpendicular to $w$, obtained with coefficients of norm at most
two. Choose $\eta$ on these two entries so that
\begin{equation}\label{ht:orth}
 v=\mathsf N\eta,\qquad |v|=1,\qquad v^Tw=0,\qquad |\eta|\le2 .
\end{equation}
To show $\zeta\ne0$, move $w$ with initial velocity $v$ and the
weights with velocity $\eta$. By \eqref{ht:orth} this eliminates the
quadratic loss in the sum of squares in \eqref{ht:square}.
To stay in the ball of radius $L=\mu^2t_j$, take
\begin{equation}\label{ht:circle}
 w(s)=w\cos(s/L)+Lv\sin(s/L),\qquad \beta(s)=\beta+s\eta .
\end{equation}
By \eqref{ht:orth}, $|w(s)|\le L$. Both signs of small $s$ are
admissible by \eqref{ht:chosen}. Substitute \eqref{ht:circle}
in \eqref{ht:square} with
$y=w(s)-w$ and $\nu=s\eta$. Since $w'(0)=\mathsf N\eta$ and
$w''(0)=-w/L^2$, the first two derivatives at the maximum give
\begin{equation}\label{ht:displacement}
 \zeta^Tv=0,\qquad 0\ge1-\zeta^Tw/L^2-\mathcal A[\eta,\eta].
\end{equation}
Consequently $|\zeta|\ge L/2\gtrsim\mu^2r$ by \eqref{ht:tangent},
\eqref{ht:chosen} and \eqref{ht:bounds}.

Now keep $w$ fixed and let $e=\zeta/r$. For $r\le c\sqrt\mu$,
use $\mathsf N\beta=re$ and $\mathsf N\eta=v$ from
\eqref{ht:normal} and \eqref{ht:orth} to cancel the $v$ component
of $y$ and reduce its radial component in \eqref{ht:square}. Let
\begin{equation}\label{ht:trial}
 \nu(y)=\frac{e^Ty}{r}\beta+(v^Ty)\eta,\qquad
 U_x(x+y)=\frac1\delta F_j(x+w+y,\beta+\nu(y))^{\delta/2}.
\end{equation}
For $r>c\sqrt\mu$ use \eqref{ht:trial} with $\nu=0$.

To check \eqref{ht:jets} write
$y=rY$. Each positive weight changes by an affine factor
$1+O_d(|Y|)$, since the two selected weights are
$\gtrsim_d T\gtrsim_d r$ by \Cref{ht:max} and \eqref{ht:bounds}.
Thus the variation is feasible for $|Y|\le c_d$ by \eqref{ht:chosen}.
Each nonzero $S_l$ in \eqref{ht:weights} has the same relative bound,
so the $C^3_Y$ norm of the quartic sum is $O_d(P)$.
For $\nu\ne0$ we have $t_j\approx T$, so the remaining terms of
\eqref{ht:penalty} have $C^3_Y$ norm $O_d(\mu T^2)$.
Both bounds are $O_d(r^2)$ by \eqref{ht:bounds}, since
$\mathcal A[\beta,\beta]\ge6P$ by \eqref{ht:quartic}--\eqref{ht:penalty}
and \eqref{ht:second}. For $r\le c\sqrt\mu$, \eqref{ht:trial} gives
\[
 \mathsf N\nu(y)=(e^Ty)e+(v^Ty)v .
\]
Thus \eqref{ht:square} divided by $r^2$ has bounded $C^3_Y$ norm
and value one at zero. Decreasing $c_d$ proves \eqref{ht:jets}.
The lower support property follows from \eqref{ht:radius}, and
$dU_x(x)=r^{\delta-1}e$ by \eqref{ht:square}. This proves the
gradient bound by \eqref{ht:displacement}.

For $r\le c\sqrt\mu$ let $|\xi|=1$, $a=e^T\xi$, $b=v^T\xi$.
The strict gain in \eqref{ht:bounds} absorbs the factor $T/r$
in the mixed term without a separate bound on this ratio.
By \eqref{ht:trial}, \eqref{ht:tangent} and Young's inequality,
\[
 \begin{aligned}
 \mathcal A[\nu(\xi),\nu(\xi)]
 &\le 2(1-|e|^2)a^2-c\mu(Ta/r)^2
              +C\mu(T/r)|ab|+C\mu b^2\\
 &\le 2(1-|e|^2)a^2+C\mu b^2 .
 \end{aligned}
\]
Differentiating \eqref{ht:trial} using \eqref{ht:square} and
\eqref{ht:chosen} gives
\begin{equation}\label{ht:quadratic}
 \begin{aligned}
 r^{2-\delta}D^2U_x(x)[\xi,\xi]
 &\ge1-\tfrac87|\xi-ae-bv|^2-2(1-|e|^2)a^2-(2-\delta)a^2-C\mu\\
 &=-1+2b^2+\tfrac67|\xi-ae-bv|^2+\delta a^2-C\mu\\
 &\ge(1-\delta/4)(2b^2-1)+\delta/4-C\mu .
 \end{aligned}
\end{equation}
Here $e^Tv=0$ by \eqref{ht:displacement} and
\[
 1-b^2\le2|\xi-ae-bv|^2+2a^2.
\]
Choose $C_*$ in \eqref{ht:dimension} so that $C\mu\le\delta/8$
in \eqref{ht:quadratic}. This proves \eqref{ht:matrix}.
\end{proof}

\Needspace*{3\baselineskip}
\subsection{Volume and the height on the sphere}
\begin{proof}[Proof of \Cref{p:height}]
First choose the scales and translations to obtain \eqref{tr:mass}.
On $S^n$ identify each point $X$ with $(X_1,\ldots,X_n)$ in the
chart $X_{n+1}>0$. Here $|X|$ denotes the norm of these $n$
coordinates. With $x=(X_3,\ldots,X_{2m+2})$, extend $r$ and $U_x$
from \Cref{ht:branch} constantly in the unused coordinates, writing
$r(X)=r(x)$ and $U_X$ for the extended support. Extend $v$ by zero
in those directions. The Hessian inequality
in \eqref{ht:matrix} persists, since its right side is negative
on the unused directions. Choose concentric balls
$\Omega\Subset\Omega'$ about the pole in a small chart ball
contained in $\{t>7/8\}$.

For $k$ in \eqref{tr:operator}, match \eqref{ht:levels} to the
minimum radius in \eqref{tr:scalecond} by taking
\begin{equation}\label{ht:depth}
 J=\left\lfloor\frac{\log k}{2\delta\log2}\right\rfloor,
 \qquad t_J=2^{1-J}\approx k^{-1/(2\delta)} .
\end{equation}
Starting with $\Omega$, translate each of the $2J$ coverings
in turn. Averaging over a period cell and using \Cref{ht:cover}
retains at least $0.99$ of the current volume outside the balls
of radius $R_l$. Thus all $W_{ilc}$ in \eqref{ht:balls} are
nonpositive on a subset of measure at least $0.99^{2J}|\Omega|$.
There, the trial point $q=x$ in \eqref{ht:radius} gives
\[
 F_j(x+w,\beta)\le t_J^2+\mu^4 t_j^2
   -\mu\big(100T^2+(T-t_j)^2\big)\le t_J^2
\]
by \eqref{ht:penalty}, since $t_j^2\le2(T-t_j)^2+2T^2$.
Hence $r\le t_J$ on this set.
As $0.99^2\,2^{1-\delta}\ge2^{1/2}$, \eqref{ht:depth} gives
\begin{equation}\label{ht:mass}
 \int_\Omega r(X)^{\delta-1}\dd X
 \gtrsim_d 0.99^{2J}2^{J(1-\delta)}
 \ge2^{J/2}\gtrsim_d k^{1/(4\delta)} .
\end{equation}

A maximum inherits a lower support from either branch attaining it.
To retain these supports on $\Omega'$ and satisfy \eqref{tr:collarh},
choose a smooth radial function $\psi$ zero near $\overline{\Omega'}$
and constant larger than $\sup_{J,X}r(X)^\delta/\delta$ near the
chart boundary and beyond. The supremum is finite by \eqref{ht:bounds}
and \eqref{ht:active}. For fixed $0<\alpha<1/4$ and small
$\varepsilon>0$ set
\begin{equation}\label{ht:glue}
 h_0=-\alpha t,\qquad
 h=h_0+\varepsilon\max\{r^\delta/\delta,\psi\},
\end{equation}
using only $\psi$ outside the chart ball. For small $c_{d,g}>0$
choose a maximizing branch in \eqref{ht:glue} at each $X$ and set
\begin{equation}\label{ht:support}
 (h_X,r_X)=
 \begin{cases}
 (h_0+\varepsilon U_X,c_{d,g}r(X)) &\text{on the first branch},\\
 (h_0+\varepsilon\psi,c_{d,g}) &\text{on the second}.
 \end{cases}
\end{equation}
The first branch occurs only in a compact subset of the chart.
Thus \eqref{ht:jets} and the positive injectivity radius of $g$
allow $c_{d,g}$ small enough for \eqref{tr:scales}.
As $r$ is $1$-Lipschitz and
$r\ge t_J/\sqrt2$, \eqref{ht:depth} gives $r_X\gtrsim k^{-1/(2\delta)}$
and $\operatorname{Lip}(h)\le k^C$. Only the first branch occurs
on $\Omega'$. Thus \eqref{ht:support}, \eqref{ht:mass} and
\eqref{tr:gamma} give \eqref{tr:mass}.

Write $r=r(X)$ on the first branch and use $Q_X,H_X$ from
\eqref{tr:scales} with $z=X$. To verify \eqref{tr:matrix}, first consider the curvature supplied by
$h_0$. For $t\ge2/3$ in \eqref{tr:collar}, let
\begin{equation}\label{ht:omega}
 \omega=\frac{(-X_2,X_1,0,\ldots,0)}{\sqrt{1-t}}\quad (t<1),
 \qquad \omega=e_1\quad(t=1).
\end{equation}
This direction annihilates $dh_0$, $d\psi$ and, where defined,
$dU_X$. In a round orthonormal frame, with $dX_i^2=dX_i\otimes dX_i$,
\begin{equation}\label{ht:round}
 \nabla_0^2h_0=2\alpha\big(dX_1^2+dX_2^2-(1-t)g_0\big)
 \ge\alpha(2\omega\omega^T-I)+(\alpha/3)I.
\end{equation}
This lower bound with a smaller positive margin holds for the
smooth branch in a $g$-orthonormal frame, with $\omega$ normalized
in $g$, by taking $g$ close to $g_0$ in $C^1$ and then
$\varepsilon$ small. By \eqref{ht:jets} the same holds on the
first branch for $r\ge c\sqrt\mu$.

For smaller $r$ on the first branch, $v$ in \eqref{ht:matrix}
also lies in $\ker dh_X$ by \eqref{ht:support}. Let
$\sigma=\varepsilon r^{\delta-2}$ and $L=1-\delta/4$. Choose
the stronger of the two directions $v$ and $\omega$ in
\eqref{ht:matrix} and \eqref{ht:omega} by setting
\[
 (M,u)=
 \begin{cases}
  (\alpha,\omega)&\alpha\ge L\sigma,\\
  (L\sigma,v)&\alpha<L\sigma.
 \end{cases}
\]
Since $h_0=\alpha(X_1^2+X_2^2-1)$ in the chart,
\eqref{ht:matrix} and \eqref{ht:support} give
\begin{equation}\label{ht:chart}
 \begin{aligned}
 D^2h_X&\ge2\alpha\omega\omega^T+2L\sigma vv^T
                   -L\sigma I+(\delta\sigma/8)I\\
 &\ge M(2uu^T-I)+c\delta(\alpha+\sigma)I.
 \end{aligned}
\end{equation}
Indeed, after retaining $2Muu^T$ the scalar margin is at least
$M-L\sigma+\delta\sigma/8$, which controls $\delta(\alpha+\sigma)$
in both cases.
By \eqref{ht:jets}, $|dh_X|\lesssim_d\alpha|X|+\sigma r$ and
$\|D^2h_X\|_{\op}\lesssim_d\alpha+\sigma$.
Write $\Gamma_g$ for the Christoffel symbols.
Passing to the covariant Hessian in a $g$-orthonormal frame
and normalizing $u$ in $g$ introduce an error bounded by
\[
 C_d\big(|g-I|(\alpha+\sigma)+|\Gamma_g|(\alpha|X|+\sigma r)\big).
\]
Since $g_0(0)=I$, $\Gamma_{g_0}(0)=0$ and $r<1$, this is absorbed
by the margin in \eqref{ht:chart} by choosing the chart ball and
the $C^1$ neighborhood sufficiently small before fixing $\psi$
and $\varepsilon$.

Finally we normalize as in \eqref{tr:scales}. Since $dh_0$ and $dU_X$
have disjoint coordinate supports, \eqref{ht:jets},
\eqref{ht:matrix} and \eqref{ht:support} give
\begin{equation}\label{ht:normalization}
 \begin{gathered}
 Q_X\approx_d
 \begin{cases}
 1+\varepsilon r^{\delta-1}&\text{on the first branch},\\
 1&\text{on the smooth branch}
 \end{cases}
 \ \approx_{d,g} r_X^{\delta-1},\\
 D^2H_X(0)=\frac{r_X}{Q_X}\nabla_g^2 h_X(X).
 \end{gathered}
\end{equation}
For small $r$ the coefficient and
margin in \eqref{ht:chart} after this scaling are comparable to
one, since
\[
 \frac{\varepsilon}{1+\varepsilon}
 \le \frac{\alpha r+\varepsilon r^{\delta-1}}
          {1+\varepsilon r^{\delta-1}}\le1\qquad(0<r\le1).
\]
Elsewhere \eqref{ht:round} and \eqref{ht:normalization}
give \eqref{tr:matrix}. For $1\le p\le3$, the coordinate changes
have bounded derivatives for each fixed pair. On the first branch,
\eqref{ht:jets} and \eqref{ht:normalization} give
\[
 \|D^pH_X\|_\infty\lesssim_{d,g}
 \frac{r_X^{p-1}r^{\delta-p}}{Q_X}\lesssim_{d,g}1.
\]
On the smooth branch use \eqref{ht:support} and smoothness.
This proves \eqref{tr:scalecond}, since $H_X(0)=0$.
Finally \eqref{ht:dimension} gives $\delta\approx\Phi(d)^{-1}$.
\end{proof}


\begin{thebibliography}{HeW}

\bibitem[BSS]{BSS}
M. D. Blair, Y. Sire and C. D. Sogge,
\emph{Quasimode, eigenfunction and spectral projection bounds for
Schr\"odinger operators on manifolds with critically singular potentials},
J. Geom. Anal. \textbf{31} (2021), 6624--6661.

\bibitem[Br]{Br}
J. Br\"uning,
\emph{\"Uber Knoten von Eigenfunktionen des Laplace--Beltrami-Operators},
Math. Z. \textbf{158} (1978), 15--21.

\bibitem[CFG]{CFG}
F. Chiarenza, E. Fabes and N. Garofalo,
\emph{Harnack's inequality for Schr\"odinger operators and the
continuity of solutions},
Proc. Amer. Math. Soc. \textbf{98} (1986), 415--425.

\bibitem[CM]{CM}
T. H. Colding and W. P. Minicozzi II,
\emph{Lower bounds for nodal sets of eigenfunctions},
Comm. Math. Phys. \textbf{306} (2011), 777--784.

\bibitem[DF1]{DF}
H. Donnelly and C. Fefferman,
\emph{Nodal sets of eigenfunctions
on Riemannian manifolds},
Invent. Math. \textbf{93} (1988), 161--183.

\bibitem[DF2]{DFs}
H. Donnelly and C. Fefferman,
\emph{Nodal sets for
eigenfunctions of the Laplacian on surfaces},
J. Amer. Math. Soc. \textbf{3} (1990), 333--353.

\bibitem[Do]{Do}
R.-T. Dong, \emph{Nodal sets of eigenfunctions on Riemann surfaces},
J. Differential Geom. \textbf{36} (1992), 493--506.

\bibitem[Ga]{Gardner}
R. J. Gardner, \emph{The Brunn--Minkowski inequality},
Bull. Amer. Math. Soc. (N.S.) \textbf{39} (2002), 355--405.

\bibitem[GT]{GT}
D. Gilbarg and N. S. Trudinger,
\emph{Elliptic Partial
Differential Equations of Second Order}, Classics in Mathematics,
Springer, Berlin, 2001.

\bibitem[Ha]{Han}
Q. Han, \emph{The structure and measure of singular sets of solutions
to elliptic equations}, RIMS K\^oky\^uroku \textbf{1405} (2004), 100--116.

\bibitem[HS]{HS}
R. Hardt and L. Simon,
\emph{Nodal sets for
solutions of elliptic equations},
J. Differential Geom. \textbf{30} (1989), 505--522.

\bibitem[He]{He}
H. Hezari,
\emph{Upper bounds on the size of nodal
sets for Gevrey and quasianalytic Riemannian manifolds},
Comm. Math. Phys. \textbf{404} (2023), 1341--1359.

\bibitem[HeS]{HeS}
H. Hezari and C. D. Sogge,
\emph{A natural lower bound for the size of nodal sets},
Anal. PDE \textbf{5} (2012), 1133--1137.

\bibitem[HeW]{HeW}
H. Hezari and Z. Wang,
\emph{Lower bounds for volumes of nodal sets: an improvement of a result
of Sogge--Zelditch}, in \emph{Spectral Geometry}, Proc. Sympos. Pure
Math. \textbf{84}, Amer. Math. Soc., Providence, RI, 2012, 229--235.

\bibitem[H\"o]{Hormander}
L. H\"ormander, \emph{The Analysis of Linear Partial Differential
Operators III. Pseudo-Differential Operators}, Classics in Mathematics,
Springer, Berlin, 2007, reprint of the 1994 edition.

\bibitem[KT]{KT}
H. Koch and D. Tataru, \emph{Carleman estimates and unique continuation
for second-order elliptic equations with nonsmooth coefficients},
Comm. Pure Appl. Math. \textbf{54} (2001), 339--360.

\bibitem[Li]{Li}
L. Li, \emph{Upper bounds for nodal sets of Laplace eigenfunctions on
Denjoy--Carleman manifolds}, preprint,
arXiv:2611.37097 (2026).

\bibitem[Lin]{Lin}
F.-H. Lin, \emph{Nodal sets of solutions of elliptic and parabolic
equations}, Comm. Pure Appl. Math. \textbf{44} (1991), 287--308.

\bibitem[LSW]{LSW}
W. Littman, G. Stampacchia and H. F. Weinberger,
\emph{Regular points for elliptic equations with discontinuous coefficients},
Ann. Scuola Norm. Sup. Pisa Cl. Sci. (3) \textbf{17} (1963), 43--77.

\bibitem[Lo1]{Logunov}
A. Logunov,
\emph{Nodal sets of Laplace eigenfunctions: polynomial upper estimates
of the Hausdorff measure},
Ann. of Math. (2) \textbf{187} (2018), 221--239.

\bibitem[Lo2]{LoLower}
A. Logunov,
\emph{Nodal sets of Laplace eigenfunctions: proof of Nadirashvili's conjecture and of the lower bound in Yau's conjecture},
Ann. of Math. (2) \textbf{187} (2018), 241--262.

\bibitem[LM1]{LMs}
A. Logunov and E. Malinnikova,
\emph{Nodal sets of Laplace eigenfunctions:
estimates of the Hausdorff measure in dimensions two and three},
in \emph{50 Years with Hardy Spaces}, Oper. Theory Adv. Appl.
\textbf{261}, Birkh\"auser, Cham, 2018, 333--344.

\bibitem[LM2]{LM}
A. Logunov and E. Malinnikova,
\emph{Review of Yau's conjecture on zero sets of Laplace eigenfunctions},
in \emph{Current Developments in Mathematics 2018}, Int. Press, Somerville, MA, 2020, 179--212.

\bibitem[MZ]{MZ}
E. Malinnikova and J. Zhu, \emph{Doubling inequalities and propagation
of smallness for Schr\"odinger equations with singular potentials},
preprint, arXiv:2609.12192 (2026).

\bibitem[Na]{Na}
N. S. Nadirashvili,
\emph{On the length of the nodal curve of an eigenfunction of the Laplace operator},
Uspekhi Mat. Nauk \textbf{43} (1988), no.~4, 219--220.

\bibitem[OA1]{surface}
OpenAI, \emph{Sharp nodal length on smooth surfaces},
preprint, September 23, 2026.

\bibitem[OA2]{threefour}
OpenAI, \emph{Smooth counterexamples to Yau's nodal upper bound in dimensions three and four},
preprint, September 23, 2026.

\bibitem[OA3]{power}
OpenAI, \emph{Power-law violations of Yau's nodal upper bound},
preprint, September 23, 2026.

\bibitem[Si]{Simon}
B. Simon, \emph{Schr\"odinger semigroups},
Bull. Amer. Math. Soc. (N.S.) \textbf{7} (1982), 447--526.

\bibitem[So]{Sogge}
C. D. Sogge, \emph{Fourier Integrals in Classical Analysis},
2nd ed., Cambridge Tracts in Mathematics \textbf{210},
Cambridge University Press, Cambridge, 2017.

\bibitem[SZ1]{SZ}
C. D. Sogge and S. Zelditch,
\emph{Lower bounds on the
Hausdorff measure of nodal sets},
Math. Res. Lett. \textbf{18} (2011), 25--37.

\bibitem[SZ2]{SZ2}
C. D. Sogge and S. Zelditch, \emph{Lower bounds on the Hausdorff measure
of nodal sets II}, Math. Res. Lett. \textbf{19} (2012), 1361--1364.

\bibitem[Stb]{Stb}
S. Steinerberger, \emph{Lower bounds on nodal sets of eigenfunctions
via the heat flow}, Comm. Partial Differential Equations
\textbf{39} (2014), 2240--2261.

\bibitem[Y1]{Yau}
S.-T. Yau, \emph{Problem section}, in \emph{Seminar on Differential Geometry},
Ann. of Math. Stud. \textbf{102}, Princeton Univ. Press, Princeton, NJ,
1982, 669--706.

\bibitem[Y2]{YauSurvey}
S.-T. Yau, \emph{Survey on partial differential equations in differential
geometry}, in \emph{Seminar on Differential Geometry},
Ann. of Math. Stud. \textbf{102}, Princeton Univ. Press, Princeton, NJ,
1982, 3--71.

\end{thebibliography}
\end{document}